\documentclass[11pt]{article}
\usepackage{xr-hyper}
\usepackage{graphicx}
\usepackage{amsfonts, amsmath, amsthm, amssymb, bbm, dsfont, enumitem, mathrsfs, hyperref, xcolor}
\usepackage[margin=1in]{geometry}
\usepackage{aliascnt}
\usepackage[capitalize,noabbrev]{cleveref}

\hypersetup{
  colorlinks   = true, 
  urlcolor     = blue, 
  linkcolor    = blue, 
  citecolor   = blue 
}

\counterwithin{equation}{section}
\theoremstyle{plain}
\newtheorem{theorem}{Theorem}
\newtheorem{lemma}{Lemma}[section]
\newaliascnt{proposition}{lemma}
\newtheorem{proposition}[proposition]{Proposition}
\aliascntresetthe{proposition}
\newaliascnt{corollary}{lemma}
\newtheorem{corollary}[corollary]{Corollary}
\aliascntresetthe{corollary}
\newaliascnt{conjecture}{lemma}
\newtheorem{conjecture}[conjecture]{Conjecture}
\aliascntresetthe{conjecture}
\newaliascnt{question}{lemma}
\newtheorem{question}[question]{Question}
\aliascntresetthe{question}
\newaliascnt{claim}{lemma}
\newtheorem{claim}[claim]{Claim}
\aliascntresetthe{claim}
\newtheorem{condenv}{Condition}

\newaliascnt{definition}{lemma}
\newtheorem{definition}[definition]{Definition}
\aliascntresetthe{definition}

\theoremstyle{definition}

\crefname{condenv}{Condition}{Conditions}
\newaliascnt{example}{lemma}
\newtheorem{example}[example]{Example}
\aliascntresetthe{example}
\newaliascnt{fact}{lemma}
\newtheorem{fact}[fact]{Fact}
\aliascntresetthe{fact}
\crefname{fact}{Fact}{Facts}
\newaliascnt{problem}{lemma}
\newtheorem{problem}[problem]{Problem}
\aliascntresetthe{problem}
\crefname{problem}{Problem}{Problems}

\newtheoremstyle{myremark}
    {\topsep}
    {\topsep}
    {\rm}
    {}
    {\bf}
    {.}
    {.5em}
    {}

\theoremstyle{myremark}
\newaliascnt{remark}{lemma}
\newtheorem{remark}[remark]{Remark}
\aliascntresetthe{remark}

\def\E{\mathop{\mathbb{E}}}

\def\N{\mathbb{N}}

\def\P{\mathbb{P}}

\def\R{\mathbb{R}}

\def\Z{\mathbb{Z}}
\def\eps{\varepsilon}

\def\deg{\operatorname{deg}}
\def\0{\mathbf{0}}

\def\Unif{\operatorname{Unif}}

\def\TV{\mathrm{TV}}
\def\Binom{\operatorname{Binom}}
\def\Pois{\operatorname{Pois}}

\def\BP{\mathrm{BP}}

\def\Law{\operatorname{Law}}

\def\romIa{{(\textup{Ia})}}
\def\romIIa{{(\textup{IIa})}}
\def\romIb{{(\textup{Ib})}}
\def\romIIb{{(\textup{IIb})}}

\def\sr{\text{r}}
\def\md{\text{md}}
\def\Sol{{\sf Sol}}

\def\cuP{\mathscr{P}}

\def\opsi{\overline\psi}

\newcommand{\mc}[1]{\mathcal{#1}}

\newcommand{\mbf}[1]{\mathbf{#1}}

\newcommand{\norm}[1]{\left\lVert#1\right\rVert}
\newcommand{\abs}[1]{\left\lvert#1\right\rvert}
\newcommand{\set}[1]{\left\{#1\right\}}
\newcommand{\paren}[1]{\left(#1\right)}
\newcommand{\bracket}[1]{\left[#1\right]}
\newcommand{\1}[1]{1_{\left\{#1\right\}}}
\def\di{\,\operatorname{d}\!}

\DeclareMathOperator*{\argmax}{arg\,max}

\def\bra{\left<}
\def\ket{\right>}

\def\rI{\operatorname{I}}
\def\Ball{{\sf B}}

\ifdefined\theorem\else
\theoremstyle{plain}
\newtheorem{theorem}{Theorem}[section]
\newtheorem{lemma}[theorem]{Lemma}
\newtheorem{proposition}[theorem]{Proposition}
\newtheorem{corollary}[theorem]{Corollary}

\newtheorem{fact}[theorem]{Fact}
\crefname{fact}{Fact}{Facts}

\theoremstyle{definition}
\newtheorem{definition}[theorem]{Definition}

\crefname{problem}{Problem}{Problems}

\newtheorem{remark}{Remark}[section]
\fi

\def\ugamma{\underline{\gamma}}
\def\ogamma{\overline{\gamma}}

\newcommand{\bbR}{\mathbb{R}}
\newcommand{\cG}{\mathcal{G}}

\newcommand{\bone}{\boldsymbol{1}}
\newcommand{\vone}{\boldsymbol{1}}
\newcommand{\hmu}{\widehat{\mu}}
\newcommand{\de}{\mathsf{d}}

\newcommand{\bel}{b}
\newcommand{\npairs}{\mathcal{N}}

\title{Sampling from the antiferromagnetic Potts model via\\ 
masked diffusions and belief propagation}
\author{Brice Huang\thanks{Department of Statistics, Stanford University}
 \and Rupert Li\thanks{Department of Mathematics, Stanford University}
 \and Andrea Montanari${}^{*,\dagger}$}

\date{\today}

\begin{document}

\maketitle

\begin{abstract}
Masked diffusions provide a general scheme for sampling high-dimensional discrete distributions,
using an oracle that approximates the conditional distribution of each coordinate given previously
sampled coordinates. 
We apply this approach to the problem of sampling low-temperature configurations
of the $q$-state antiferromagnetic Potts model on the sparse random graph $G\sim \cG(N,\gamma/N)$.
We use a finite-window oracle to approximate the conditional marginals,
implemented via $O(1)$ iterations of belief propagation.
This results in an algorithm with complexity $O(N)$. 
We prove that the algorithm succeeds with high probability if $\gamma\le q(\log q -c_1)$, 
and fails for  $\gamma\ge q(\log q +c_2)$, for suitable ($q$-independent) constants $c_1,c_2$. 

Our proofs make use of general theorems from our companion paper \cite{ours-corr-decay}.
These theorems establish that failure/success of masked diffusions (for a general class of Gibbs measures on random graphs) are asymptotically equivalent to reconstruction/non-reconstruction 
in an associated tree model, in which a fraction of the vertices is unmasked 
(`pinned'). This reconstruction phase transition can also be interpreted
as divergence of a `point-to-set' correlation length.

In particular, we establish that the threshold for masked diffusion is close to, but separated from,
the  tree `reconstruction/dynamical threshold' $\gamma_{\sr}(q)=q(\log q+\log\log q+O(1))$,
which is believed to coincide with the threshold for polynomial-time sampling.
\end{abstract}

\tableofcontents

\section{Introduction}\label{section:introduction}

\subsection{Gibbs measures and graph colorings}
Sampling from complex and high-dimensional probability distributions is a 
central problem in statistical physics, statistics, and computer science.
Over the last few years, sampling has attracted renewed interest because of a range of new
questions and techniques that originated within generative artificial intelligence (AI).
A prominent class of such techniques is provided by denoising diffusions and its variants
\cite{sohl2015deep,song2019generative,ho2020denoising,song2021score,montanari2023sampling,lai2025principles}.

In this paper, we study the applicability of these techniques to sample from Gibbs measures with pairwise 
interactions. Given a graph $G=(V=[N],E)$, an  integer $q\ge 2$,
and a symmetric function $\psi:[q]\times [q]\to\bbR_{\ge 0}$,
we define a Gibbs measure over  $x=(x_1,\dots,x_N)\in[q]^N$ by
\begin{align}\label{eq:FirstGibbs}
\mu_G(x) &= \frac{1}{Z_G}\prod_{\set{u,v}\in E}\psi(x_u,x_v)\ ,  
\end{align}
 whenever $Z_G:= \sum_{x\in[q]^N}\prod_{\set{u,v}\in E}\psi(x_u,x_v)>0$.

Diffusion techniques sample from a target distribution $\mu$
by constructing a sequence of random vectors $x^{(1)}, x^{(2)}, \dots , 
x^{(T)}$ (whose coordinates $x^{(m)}_i$ can take values in a space
that extends $[q]$),
whereby each new vector $x^{(m)}$ reveals more information about a target sample $x\sim \mu$. 
In the case of `masked diffusions,' at each time step $m$, a new coordinate $x_{i(m)}$, for $i(m)\in [N]$, 
is sampled (`unmasked') using a model of the conditional distribution of $x_{i(m)}$ given previously unmasked coordinates $S(m-1):=\{i(1),\dots, i(m-1)\}$. Here `model' is used as in the machine learning or artificial intelligence literature,
as a practical approximation (e.g. implemented via a neural network) for an \emph{a priori} complex function or probability distribution.

Of course, the model for the conditional marginal $\mu_{i(m)|S(m-1)}$ must be efficiently 
computable\footnote{In AI applications, it must also be learnable from available data, but this will not
be a concern for our setting, since the distribution $\mu_G$ is given in closed form (up to the hard-to-compute 
constant $Z_G$).}. To obtain an efficient algorithm, we will replace  $\mu_{i(m)|S(m-1)}$  by a `finite-window'
approximation that depends only on previously sampled variables within a radius-$\ell$ neighborhood
of $i(m)$. For Gibbs measures $\mu_G$ on locally tree-like graphs, such a finite-window approximation
can be computed efficiently via belief propagation (BP), see \cite{ours-corr-decay,mezard_montanari}.

\begin{figure}[t!]
    \centering
    \includegraphics[width=0.51\textwidth]{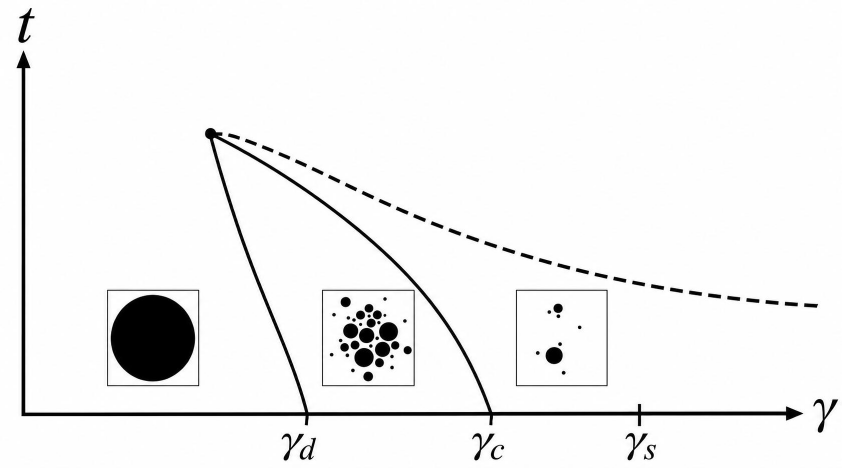}
   \caption{Cartoon of the phase diagram of the low-temperature antiferromagnetic Potts model,
   in the plane $\gamma$ (edge density), $t$ (fraction of unmasked vertices).}\label{fig:Cartoon}
\end{figure}
We will study a specific class of Gibbs measures:
the antiferromagnetic Potts model at inverse temperature $\beta\in(0,\infty)$.
This is defined as the Gibbs measure $\mu_G$ of Eq.~\eqref{eq:FirstGibbs} with $q\ge 3$ and $\psi(x,y)=e^{-\beta\1{x=y}}$. 
Samples $x\sim\mu_G$ are uniformly random conditional on the number of monochromatic edges
$U(x) = \sum_{\set{i,j}} \1{x_i=x_j}$. 
Informally, for large  $\beta=O(1)$, samples from the antiferromagnetic Potts model 
are near-proper colorings of $G$ (see \cite{sokal2000chromatic} for a review).

Sampling algorithms for proper colorings and 
antiferromagnetic Potts models have been 
studied for several decades \cite{Jerrum1995Colorings,SalasSokal1997Potts}.
Section \ref{sec:Related} will review a slice of this literature. 
For general graphs of maximum degree $\Delta$,
a fundamental threshold is given by the uniqueness of the Gibbs measure on 
the $\Delta$-regular tree, $\Delta_{\text{u}}(q)=q-1$.
Indeed, \cite{chen2026spectral,jain2026sampling} proved that (for large $q$) 
Glauber dynamics succeeds provided $\Delta<(1-\eps)\Delta_{\text{u}}(q)$.
On the other hand, it is known to fail for 
$\Delta > \Delta_{\text{u}}(q)+1$ \cite{li2026counting}.

In this paper we assume $G$ to be a sparse Erd\H{o}s--R\'enyi random graph
$G\sim\cG(N,\gamma/N)$, with $\gamma\in (0,\infty)$ independent of $N$. 
Since the maximum degree of such a graph $G$ diverges with $N$, 
the general results for bounded degree graphs do not apply for any fixed $q$ 
(as $N\to\infty$). 
On the other hand, a rich and detailed picture was put forward in 
\cite{krzakala2007gibbs,zdeborova2007phase,montanari2007solving} on the basis of non-rigorous 
arguments from statistical physics, 
implying precise predictions on the success of sampling algorithms. 
We summarize  this picture in the next subsection 
(see also Figure \ref{fig:Cartoon} for a sketch).

\begin{figure}[t!]
    \centering
    \includegraphics[width=0.31\textwidth]{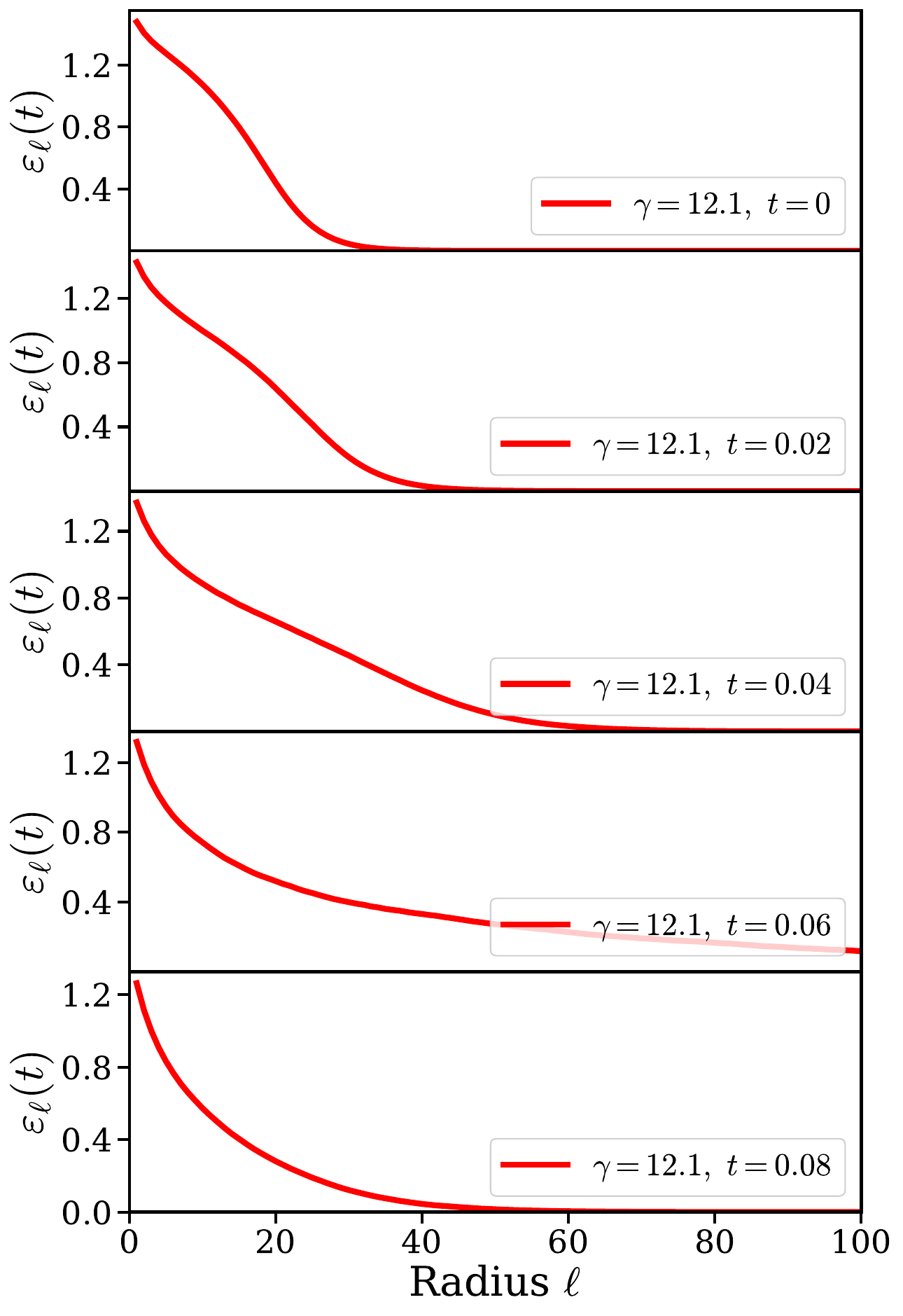}
    \includegraphics[width=0.31\textwidth]{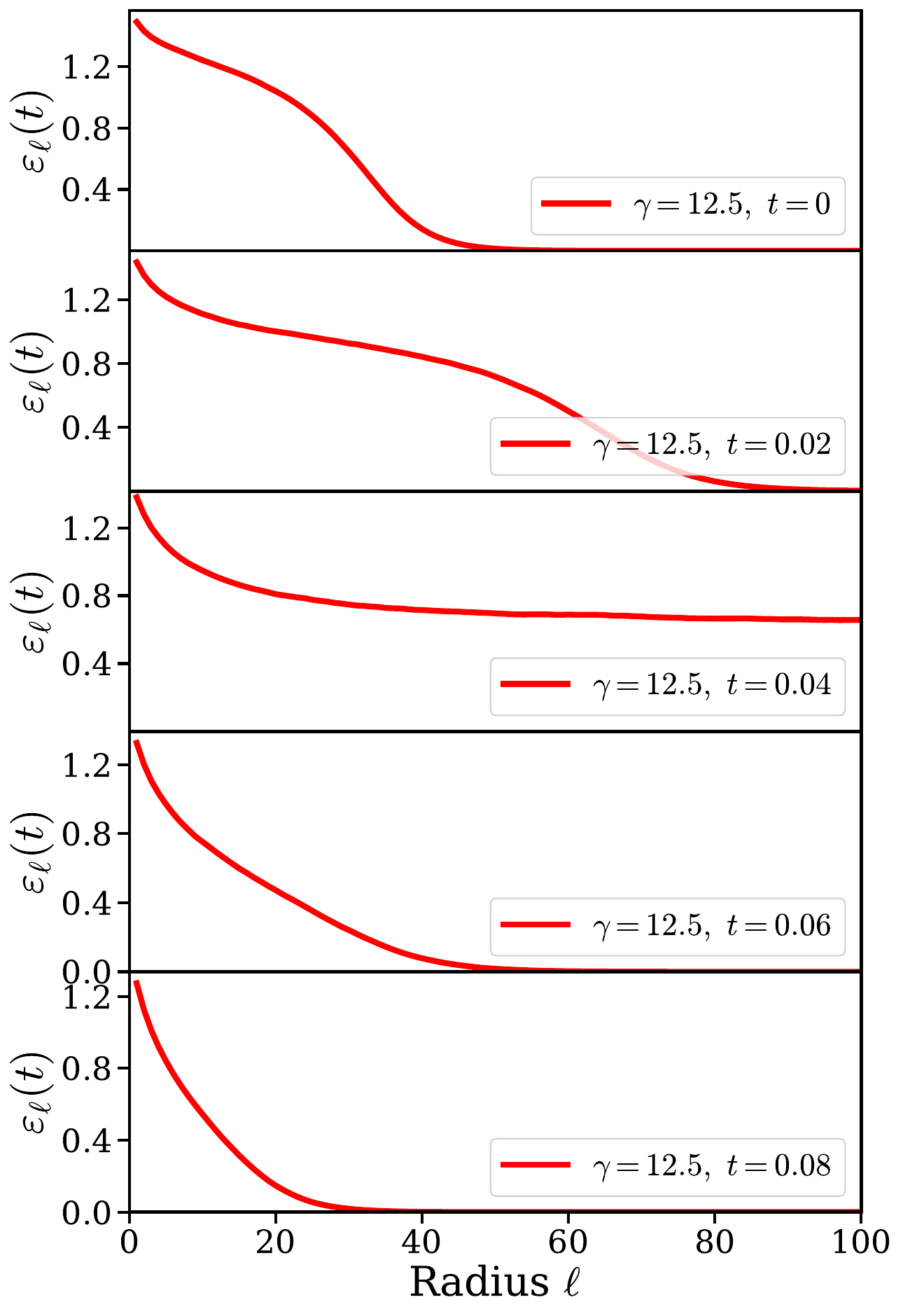}
    \includegraphics[width=0.31\textwidth]{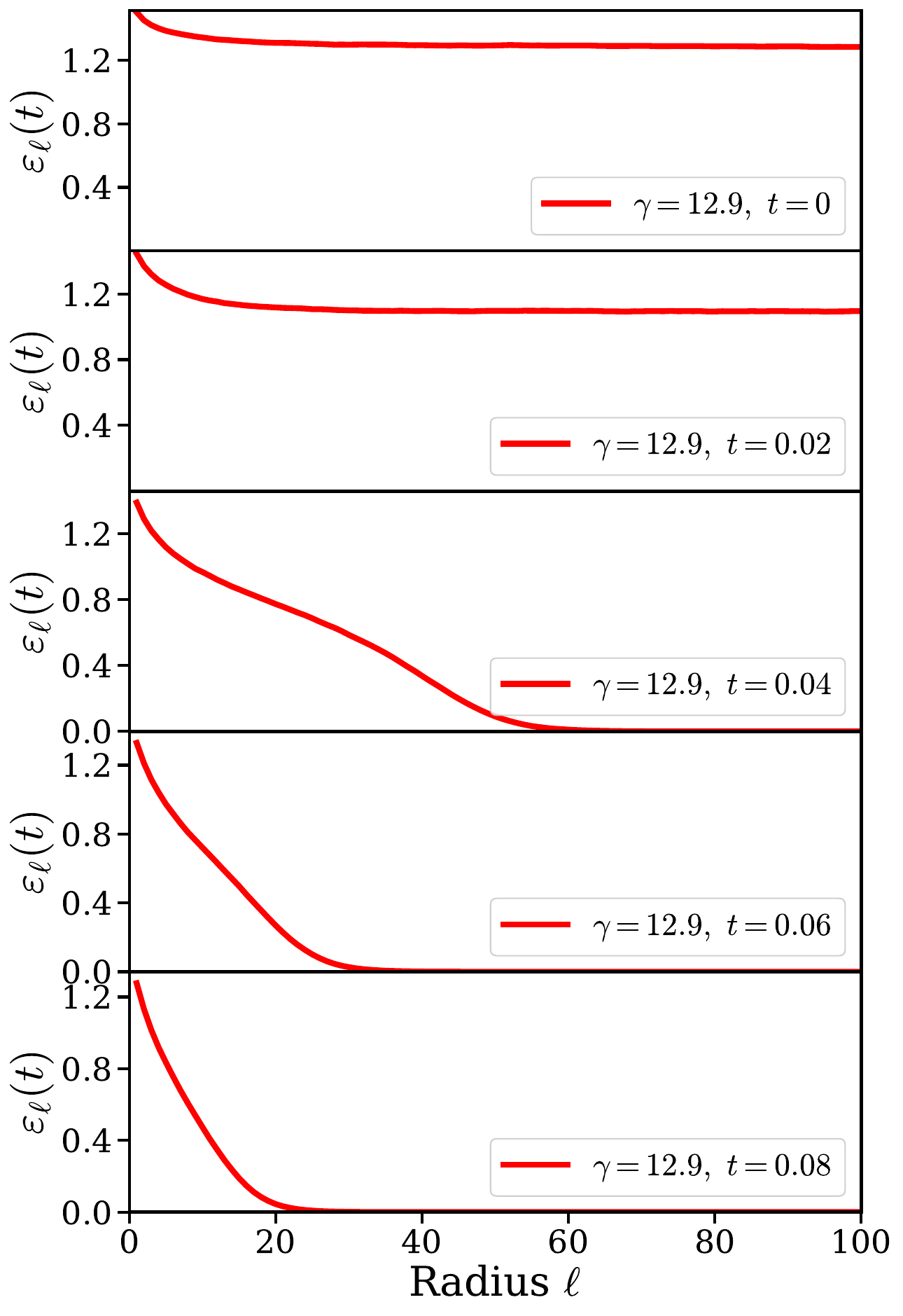}
    \caption{Point-to-set correlation function $\eps_{\ell}(t)$ for proper 
    $q=5$-colorings of $G\sim\cG(N,\gamma/N)$, in the $N\to\infty$ limit.
    For each value of $\gamma\in\{12.1,12.5,12.9\}$, we plot the function 
    $\eps_{\ell}(t)$ for several values of $t$, as determined using the algorithm 
    of \cite{mezard2006reconstruction}, with population size $M=2\cdot 10^5$.}
    \label{fig:CorrDecay}
    \end{figure}

\begin{figure}[t!]
    \centering
\begin{tabular}{cc}
\phantom{A}\hspace{-1cm}\includegraphics[width=0.52\textwidth]{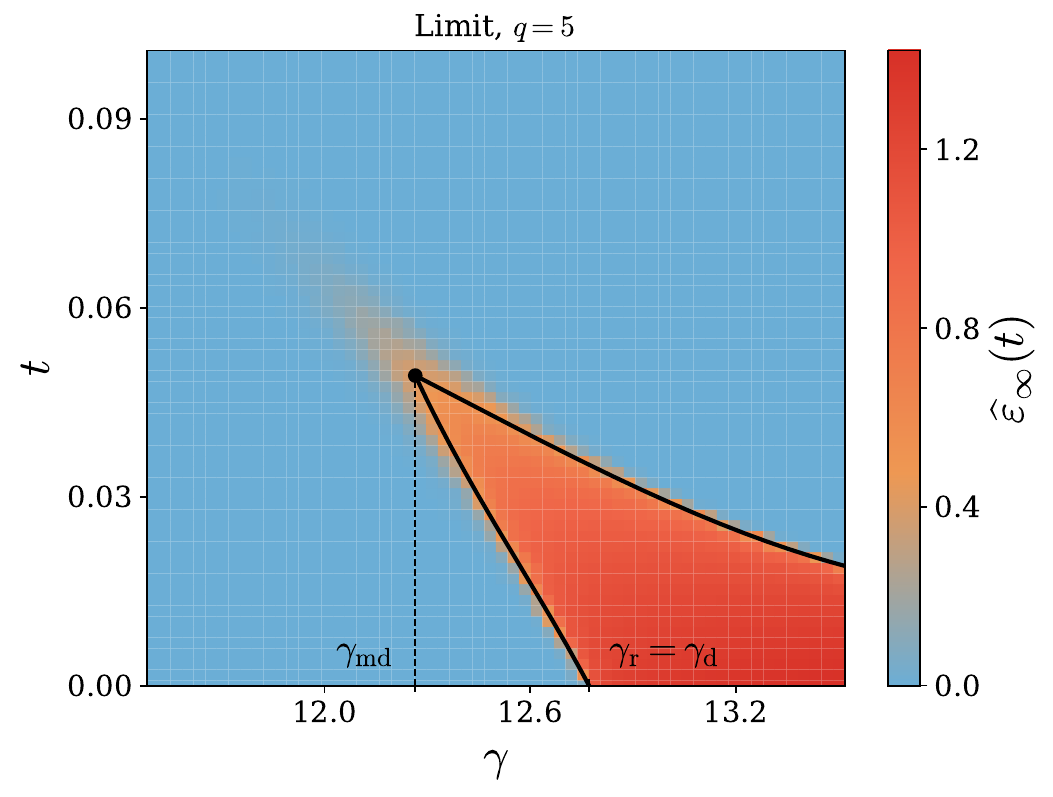}&
\phantom{A}\hspace{-1cm} \includegraphics[width=0.52\textwidth]{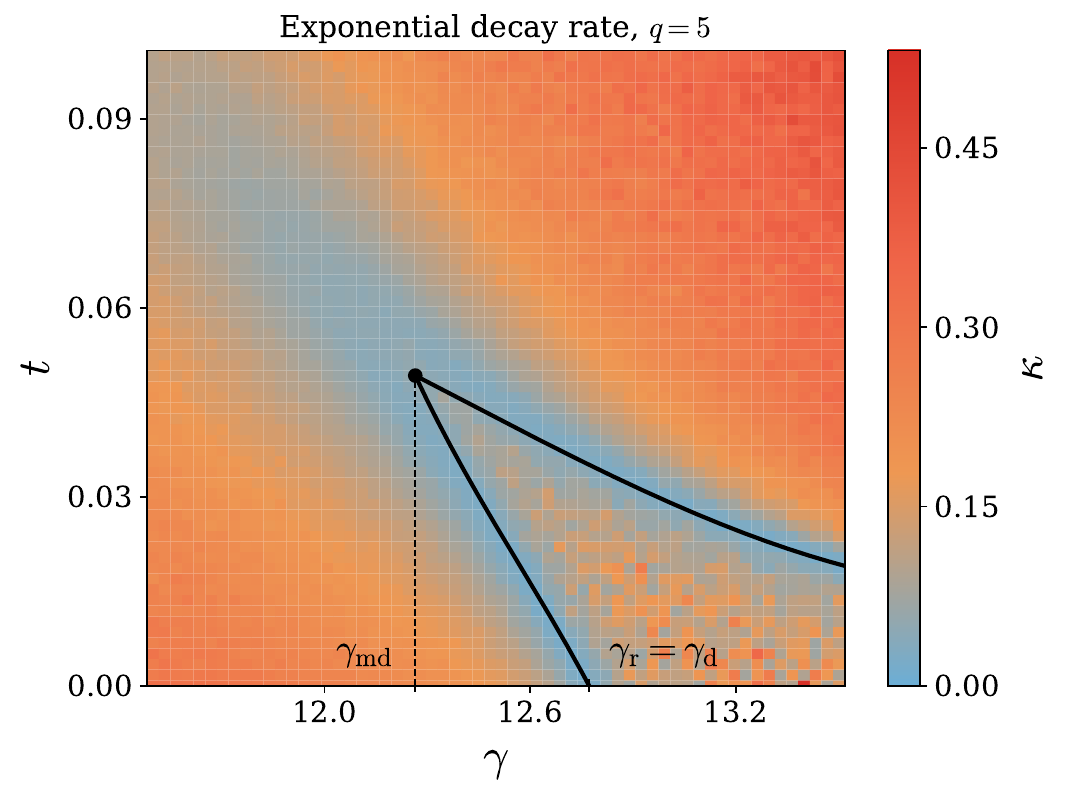}
\end{tabular}
     \caption{Phase diagram of $q=5$-proper colorings 
     in the plane $\gamma$ (edge density parameter), $t$ (fraction of unmasked vertices).
     Left plot: Heat map of the asymptotics of the point-to-set correlation function $\eps_{\ell}(t)$.
    Right plot: Exponential decay rate $\kappa(t)$ of the latter to its 
    $\ell\to\infty$ limit.  Here we use the algorithm of \cite{mezard2006reconstruction},
    with population size $M=10^5$, and estimates the $\ell\to\infty$ limit sing $\ell\le 100$. 
    Continuous lines are obtained by fitting the $\eps_{\infty}(t) = \eps_0$ threshold.}
    \label{fig:PhaseDiagram}
    \end{figure}
    
\subsection{The phase diagram from statistical physics}
\label{sec:PhaseDiagram}

For fixed $q\ge 3$, a random graph $G\sim\cG(N,\gamma/N)$ is with high probability $q$-colorable if 
$\gamma\le (1-\eps)\gamma_{\text{s}}(q)$ and not colorable if 
$\gamma\ge (1+\eps)\gamma_{\text{s}}(q)$ 
for some $\eps>0$. A characterization of the colorability threshold 
$\gamma_{\text{s}}(q)$ 
was obtained in \cite{mulet2002coloring} using the cavity method and 
subsequent upper and lower bounds confirmed
$\gamma_{\text{s}}(q) = 2q(\log q +o(\log q))$ for large $q$ \cite{achlioptas2005two}.
A proof of the existence of a colorability threshold was recently 
presented in \cite{aronow2026existence}.

For $\gamma\le (1-\eps)\gamma_{\text{s}}(q)$, the number of solutions is exponential in $N$, 
but the solution set (denoted by  $\Sol\subseteq [q]^N$)
undergoes a geometric phase transition at the so-called `shattering' or `dynamical' phase transition
at a threshold $\gamma_{\text{d}}(q)$. For $\gamma<(1-\eps)\gamma_{\text{d}}(q)$, most solutions 
lie in a single connected component (we construct a graph on vertex set $\Sol$ by declaring 
two solutions $x^1,x^2$ to be neighbors if
they differ in at most $\Delta_N$ coordinates for $\Delta_N=o(N)$ diverging slowly with $N$).
For $\gamma>(1+\eps)\gamma_{\text{d}}(q)$, the set of solutions $\Sol$ decomposes
into exponentially many well-separated components
\cite{krzakala2007gibbs,achlioptas2008algorithmic}. 

In \cite{mezard2006reconstruction,krzakala2007gibbs}, this shattering phase transition
was identified (on the basis of non-rigorous arguments from statistical physics) with both
$(i)$~The tree reconstruction threshold $\gamma_{\sr}(q)=\gamma_{\text{d}}(q)$, and
$(ii)$~The threshold at which sampling becomes intractable. 

It is useful to recall informally
the definition of the tree reconstruction threshold $\gamma_{\sr}(q)$. Let $T$ be a rooted Galton--Watson (GW) tree with $\Pois(\gamma)$ 
offspring distribution,  let $x$ be a uniformly random proper coloring of $T$, and consider 
the problem of guessing the root color given the observed generation-$\ell$ colors.
For $\gamma<\gamma_{\sr}(q)$, as $\ell\to\infty$, generation-$\ell$ colors retain no information about the root, 
and the probability of guessing correctly converges to $1/q$. For $\gamma>\gamma_{\sr}(q)$, it converges to
a value that is strictly larger than $1/q$: generation-$\ell$ colors retain non-vanishing information 
about the root.

The value of the tree reconstruction threshold $\gamma_{\sr}(q)$ can be characterized in terms of a distributional 
recursion that can be approximated numerically \cite{mezard2006reconstruction}. 
Sly \cite{sly2009reconstruction} first determined its behavior for large $q$:
\begin{align}
\gamma_{\sr}(q) = q\,\Big(\log q+\log\log q+O(1)\Big)\,.
\end{align}
We refer to \cite{galanis2026sampling} for very recent progress towards proving that 
$\gamma_{\sr}(q)$
is indeed the threshold for (polynomial-time) sampling algorithms.

It was first pointed out in \cite{montanari2007solving} that sampling using masked diffusions must
overcome an additional barrier with respect to generic sampling algorithms.
Imagine that a fraction $t$ of the coordinates has been unmasked according to their correct joint probability
distribution. 
In the subsequent steps, the algorithm has to sample from the conditional distribution 
$\mu_t(\,\cdot\,):=\mu_{V|S(t)}(\,\cdot\,|x_{S(t)})$, where we denote by $S(t)\subseteq [N]$ the random 
subset of unmasked variables. As $\gamma$ increases at fixed $t$, the random probability measure $\mu_t$ 
undergoes the shattering/reconstruction phase transition at a value $\gamma_{\sr}(t,q)$. 
If  $\gamma_{\sr}(t,q)<\gamma_{\sr}(0,q) = \gamma_{\sr}(q)$, for some interval of $t\in [0,1]$,
then there are values of $\gamma$ such that $\gamma_{\sr}(t,q)<\gamma<\gamma_{\sr}(0,q)$ for all
$t$ in that interval. A cartoon of this situation is sketched in Fig.~\ref{fig:Cartoon}.
For such a $\gamma$, to be successful, masked diffusion must be able to sample from
a measure $\mu_t$ that is in its shattered phase. 
According to the general conjecture above, this is impossible for polynomial-time algorithms,
hence leading to a fundamental separation between general sampling (which will succeed all the way up to $\gamma_{\sr}(q,0)$) and  masked diffusions (which will succeed only for $\gamma<\inf_{t\in [0,1]}\gamma_{\sr}(q,t)$).

Indeed, \cite{montanari2007solving,ricci2009cavity} (for XORSAT and $k$-SAT) and subsequently 
\cite{ghio2024sampling} (for hypergraph bicoloring) showed 
heuristically\footnote{For XORSAT, the derivation can be considered 
fully rigorous, but this is a significantly simpler example because of its high degree of symmetry,
see also \cite{bhatt2026generating}.} 
such a separation in several random constraint satisfaction problems.

Let us emphasize that the same picture described above is
expected to hold for antiferromagnetic Potts models
with $\beta<\infty$ large enough. The only change is that the threshold 
$\gamma_{\sr}(t,q)$ has to be suitably modified to 
 $\gamma_{\sr}(t,q;\beta)$ in that case.
(For economy of notation, we will often drop the argument $\beta$ in what follows.)

\subsection{Numerical illustration}
\label{sec:Numerical}

In Figures \ref{fig:CorrDecay} and \ref{fig:PhaseDiagram} 
we illustrate the general statistical physics picture by numerical 
computations carried out for the case of proper $q$-colorings
($\beta=\infty$ antiferromagnetic Potts model).
These computations were carried out within the equivalent tree Gibbs measure, and use the
numerical method of \cite{mezard2006reconstruction}.

In Figure \ref{fig:CorrDecay} we plot numerical 
results for the point-to-set correlation function $\eps_{\ell}(t)$
(see Section \ref{section:proof_outlines} for a definition)
that measures the amount of information about the root color retained 
by generation-$\ell$ colors. These results refer to proper colorings 
with $q=5$: in this case $\gamma_{\sr}(0,q) \approx 12.83$ 
\cite{zdeborova2007phase}. We observe that this function decays to
zero with $\ell$ at all $t$ for $\gamma=12.1$, while it fails to decay for
an interval of $t$ for $\gamma=12.5$.

In Figure \ref{fig:PhaseDiagram}, we report numerical calculations of the
$\ell\to\infty$ limit of the point-to-set correlation $\eps_{\ell}(t)$ and the convergence rate to that value:
\begin{align}
\eps_{\infty}(t):=\lim_{\ell\to\infty}\eps_{\ell}(t),\;\;\;\;\;\;\;
\kappa(t):=
-\lim_{\ell\to\infty}\frac{1}{\ell}\log(\eps_{\ell}(t)-\eps_{\infty}(t))\,.
\end{align}
Writing $\eps_{\infty}(t)=\eps_{\infty}(t;\gamma,q)$ to emphasize the dependence upon $\gamma,q$,
the reconstruction threshold can be defined as
\begin{align}
\gamma_{\sr}(t;q):= \inf\big\{\gamma>0:\, \eps_{\infty}(t;\gamma,q)\big\}\, .
\end{align}
We observe a non-empty interval of $t$ for which
$\gamma_{\sr}(t,q)<\gamma_{\sr}(0,q)$ strictly. Hence masked  
diffusion fails strictly below the reconstruction/dynamical threshold.

\subsection{Main results}

This paper aims at putting on firmer grounds the predictions
of \cite{montanari2007solving} in the context of the antiferromagnetic Potts model.
We define upper and lower masked diffusion thresholds\footnote{We expect $\ugamma_{\md}(q;\beta) = \ogamma_{\md}(q;\beta)$
but we do not prove it in this paper.}: 
\begin{align}
\ugamma_{\md}(q;\beta) & := \inf\big\{\gamma_{\sr}(t,q;\beta): \; t\in [0,1]\big\} \\
&= 
\inf\big\{\gamma: \; \exists t\in [0,1] \mbox{ s.t. } 
\eps_{\infty}(t;\gamma,q)>0\big\}\,,\nonumber\\
\ogamma_{\md}(q;\beta) & := \sup\big\{\gamma: \; \forall 0\le t_1<t_2\le 1 \, \exists t\in (t_1,t_2)\mbox{ s.t. }
\eps_{\infty}(t;\gamma,q)=0\;\big\}\,.
\end{align}
As shown in \cite{ours-corr-decay}, masked diffusions with BP estimates of the conditional marginals
successfully samples from the Gibbs measure for $\gamma<\ugamma_{\md}(q;\beta)$,
in the sense of achieving $o(N)$ Kullback--Leibler divergence from the target measure.
On the other hand, it fails to achieve the same goal for $\gamma>\ogamma_{\md}(q;\beta)$.

In this paper, we give quantitative estimates of the threshold for masked diffusions
for large $q$, namely
\begin{align}
(q-1+e^{-\beta})(\log q-7) \le \ugamma_{\md}(q;\beta)\le \ogamma_{\md}(q;\beta) \le (q-1+e^{-\beta})(\log q+C)\,.
\end{align}

We summarize our analysis in two theorems that establish the success and failure, respectively, of BP-based masked diffusions.
\begin{theorem}[Success]\label{theorem:Potts_nonreconstruction}
    There is an absolute constant $q_0$ such that the following holds 
    for the antiferromagnetic Potts model with $q\geq q_0$ colors at inverse 
    temperature $\beta\geq2\log\log q$, on Erd\H{o}s--R\'enyi random graphs with edge density parameter $\gamma$.
    Assume $\gamma=\paren{q-1+e^{-\beta}}D$ 
    with  $0<D\leq\log (q-1)-7$.
    Then for any $\eps>0$ there exists $\ell_0(\eps)$ such that for all $\ell\geq \ell_0(\eps)$,
    BP-based masked diffusion (with $\ell$ BP iterations)
    produces samples from $\hmu_{G,\ell}$ such that
    \begin{align}
        \limsup_{N\to\infty}\frac1N\E_G\,D(\mu_G\|\hmu_{G,\ell})\leq \eps\,.
    \end{align}
\end{theorem}

\begin{theorem}[Failure]\label{theorem:Potts_impossibility}
    There is an absolute constant $c_0$ such that the following holds for every constant
     $c\geq c_0$ and all $q\geq q_0(c)$. Consider the antiferromagnetic Potts model with $q$ colors 
     at inverse temperature $\beta\geq4\log\log q$, on Erd\H{o}s--R\'enyi random graphs with edge
      density $\gamma=\paren{q-1+e^{-\beta}}(\log q+c)$.
     Then there exists $c_*>0$ (depending on $q$, $c$, and $\beta$) such that 
     BP-based masked diffusion  (with $\ell$ BP iterations)
    produces samples from $\hmu_{G,\ell}$ such that, for any    
     $\ell\geq1$,
     \begin{align}
    \liminf_{N\to\infty}\frac1N\E_G\, D(\mu_G\|\hmu_{G,\ell}) 
    \geq c_*.
    \end{align}
\end{theorem}

Together with the concurrent results of \cite{galanis2026sampling}, these 
theorems establish a separation between the threshold 
for success of masked diffusions and the threshold for success of general sampling algorithms:
\begin{quote}
    \emph{For $(q-1+e^{-\beta})(\log q+C) \le \gamma\le (q-1+e^{-\beta})(\log q+\log\log q-C)$,
    efficient sampling is possible, but finite window masked diffusions fail.}
\end{quote}

Our proofs of Theorem \ref{theorem:Potts_nonreconstruction} and Theorem \ref{theorem:Potts_impossibility}
use in a crucial way the general results from our companion paper \cite{ours-corr-decay},
which provides
conditions under which masked diffusions succeed/fail to sample from the
Gibbs measure \eqref{eq:FirstGibbs}, for $G\sim \cG(N,\gamma/N)$.

In brief, \cite{ours-corr-decay} uses a finite-window approximation for the conditional
marginals $\mu_{i(m)|S(m-1)}$ of the Gibbs measure \eqref{eq:FirstGibbs} and assumes that
this measure satisfies a certain second moment condition. It then shows that,
if the associated tree model---with coordinates unmasked with probability $t\in[0,1]$---has 
a `point-to-set correlation decay' property (or `no reconstruction' property) at all $t\in [0,1]$, then masked 
diffusion is successful (in the sense described above). Conversely, if the tree model 
has no point-to-set correlation decay for a non-empty interval of $t$, then masked diffusions fails.

For the readers' convenience, we will restate the results of \cite{ours-corr-decay} formally
in Section \ref{sec:general_results}. We will then check that the necessary second moment condition is verified for the 
antiferromagnetic Potts model provided $\gamma\le 2(q-1)\log (q-1)$, and that the finite-window 
conditional marginals are effectively computed by BP. The bulk of the proofs of
\cref{theorem:Potts_nonreconstruction,theorem:Potts_impossibility} 
 consists in analyzing the tree reconstruction problem with partially unmasked variables.

\subsection{Organization of the paper}

After a brief overview of related work in Section \ref{sec:Related},
we provide a more detailed outline of the proofs in Section \ref{section:proof_outlines},
including a restatement of the general results from \cite{ours-corr-decay}.

In \cref{section:preliminaries}, we establish some preliminary definitions and properties
 for our setup.
In \cref{section:algorithm} we prove that the point-to-set correlation decay property holds for
$\gamma< (q-1+e^{-\beta})D$  for $D\leq\log q-7$ and all $t\in[0,1]$, thus completing the proof of
\cref{theorem:Potts_nonreconstruction}.
In \cref{section:impossibility} we prove that the point-to-set correlation decay property does not hold for
$\gamma\geq (q-1+e^{-\beta})D$ for $D=\log k+c$ with $c$ a sufficiently large constant, 
for a non-empty interval of $t\in[0,1]$,
thus completing the proof of \cref{theorem:Potts_impossibility}.
Finally, in \cref{appendix:second_moment_condition} we
 verify the second moment condition required to apply the results of \cite{ours-corr-decay},
and in \cref{sec:MatchingDefs} we relate our formulation of point-to-set correlation decay to the one used there.
In \cref{appendix:BP} we show that the BP estimates of the finite-window conditional marginals are accurate enough to transfer the results of \cite{ours-corr-decay} to BP-based masked diffusions.

\section{Further related work}
\label{sec:Related}

There is a vast literature on sampling proper colorings and antiferromagnetic Potts models.
To keep our discussion focused, we will only refer to results for the case of
Erd\H{o}s--R\'enyi random graphs $\mc G(N,\gamma/N)$, and the associated tree 
reconstruction problem. 

As mentioned above, the large-$q$ behavior of the reconstruction threshold on trees for proper coloring
was computed by Sly \cite{sly2009reconstruction}, improving upon 
\cite{bhatnagar2011reconstruction},  to give $\gamma_{\sr}(q) =\gamma_{\sr}(0,q)=q(\log q+\log\log q+O(1))$.

It is expected that Glauber dynamics should be successful in sampling from $\mu$
for $\gamma<\gamma_{\sr}(q)$ (possibly under the additional condition $\beta<\infty$).
Several groups obtained increasingly strong results towards this.
Mossel and Sly~\cite{mossel2010gibbs} showed that Glauber dynamics mixes rapidly when 
$q\geq q_0(\gamma)$ for a large but non-explicit $q_0(\gamma)$, which
 \cite{efthymiou2018sampling} later improved to $\gamma<q/\alpha$ with $\alpha\approx1.763$.
Very recently, Li and Yang~\cite{li2026rapid} improved this to $\gamma\le q-o_q(q)$, 
and Schiller~\cite{schiller2026sampling} to $\gamma\le q-q^{1/2+\eps}$.

A second line  of work designs and analyzes non-Markov chain algorithms. The freedom
to construct a tailored algorithm has normally allowed for faster progress in terms 
of achieved edge density.
Efthymiou~\cite{efthymiou2016simple} gave an algorithm that samples for $\gamma\le (1-\eps)q$.
For the antiferromagnetic Potts model on $\mc G(N,\gamma/N)$, Yin and Zhang~\cite{yin2016sampling} 
gave a non-Markov chain sampler when $\gamma<(q-4)/\{3(1-e^{-\beta})\}$.

Finally, in concurrent work, Galanis and Zhang~\cite{galanis2026sampling} provide 
an algorithm for sampling proper colorings  
for  $\gamma \le q(\log q + \log\log q + O(1))$, matching the 
reconstruction/shattering threshold $\gamma_{\sr}(q)$ up to the $O(q)$ term.

Several recent papers establish hardness results for sampling proper colorings of random graphs.
This is an obviously difficult problem, and results are scarce.
Huang, Perkins, and Potechin~\cite{huang2025hardness} showed that for the 
antiferromagnetic Ising model (the case $q=2$), stable sampling algorithms 
provably fail beyond the condensation threshold.
In our case of proper colorings, the condensation threshold was shown by 
\cite{bapst2016condensation} to be $\gamma = 2q(1+o(1))\log q$, noticeably larger than the reconstruction threshold.
Approximate counting, as opposed to sampling, is possible on random regular graphs,
essentially up to this threshold: 
Chen, Wang, and Zhang~\cite{chen2026zero} gave deterministic algorithms that approximate 
the number of proper $q$-colorings for $\gamma<(2q-1)\log q-2\log2+o_q(1)$.
This points at a large gap between approximate counting and sampling, which 
is also consistent with the statistical physics picture, since the asymptotics 
of the log-partition function $\log Z_G$ does not change at $\gamma_{\sr}(q)$ \cite{krzakala2007gibbs}.

We note that the ferromagnetic Potts model has also attracted significant attention in recent years
(see, e.g., \cite{galanis2025low,chen2026fast,blanca2026rapid}) but has significantly
different properties from the antiferromagnetic case.

Our focus is on sampling via masked diffusions. This approach was first studied
in the context of random $k$-satisfiability in \cite{montanari2007solving},
and turns out to be closely related to the idea of stochastic localization.
Stochastic localization was introduced by Eldan~\cite{eldan2013thin} as a proof 
technique and used to bound mixing times of Markov chain algorithms
\cite{chen2022localization,eldan2022spectral}.

This approach was turned into a sampling algorithm by El Alaoui, Montanari, and 
Sellke~\cite{elalaoui2022sampling,elalaoui2023sampling} (see also~\cite{huang2024sampling}),
 who focused on sampling from the Gibbs measure of Ising spin glasses. 
 Rather than revealing one coordinate of $x$ at each step, these papers reveal a noisy
 version of $x$ through a Gaussian channel.
 This approach is shown to succeed for inverse temperatures up to a suitable `stochastic localization threshold.'
 In the other direction, all stable algorithms are proven to fail beyond the shattering/dynamical threshold,
 thus mirroring the picture for models on sparse graphs presented in Section \ref{sec:PhaseDiagram}.
In \cite{huang2024sampling}, a gap is proven to exist between the 
stochastic localization threshold and the shattering threshold for spherical spin glasses.

After the heuristic analysis of \cite{montanari2007solving}, belief-propagation-guided masked diffusions 
(called there `decimation') were analyzed rigorously in \cite{coja2011belief,coja2012decimation} 
for random $k$-SAT. However, these papers only establish failure of the algorithm for 
clause density sufficiently larger than the shattering threshold.
The recent papers \cite{ghio2024sampling,bhatt2026generating} computed heuristically masked diffusion thresholds and
carried out numerical experiments
for several models on sparse random graphs.

The present paper is the first to characterize the threshold of masked diffusions 
for a Gibbs measure on sparse random graphs undergoing shattering, establishing a gap
between the masked diffusion threshold and the shattering threshold in this setting.

\section{Proof outlines and technical contributions}
\label{section:proof_outlines}

\subsection{Background: Results for general Gibbs measures}
\label{sec:general_results}

We begin by recalling the general results of \cite{ours-corr-decay},
for the Gibbs measure $\mu_G$ of Eq.~\eqref{eq:FirstGibbs}. Throughout, 
$G\sim\cG(N,\gamma/N)$ is an Erd\H{o}s--R\'enyi random graph.
Given $i\in V$, $\ell\in\N$, we denote by $\Ball(i,\ell)$ the 
set of vertices whose graph distance from $i$ is at most $\ell$ (the `ball' of radius $\ell$ centered at 
$i$). 

Now we define the window-$\ell$ masked diffusion algorithm. 
\begin{definition}[Window-$\ell$ masked diffusion]\label{definition:algorithm}
    The window-$\ell$  masked diffusion draws an ordering 
    $i(1),\dots,i(N)$ of the vertices independent of $G$ and, at each step $m\in[N]$, samples $x_{i(m)}$ according
    to its conditional marginal given the previously sampled values whose indices lie in 
    $S(m-1)\cap\Ball(i(m),\ell)$, where $S(m-1)=\{i(1),\dots,i(m-1)\}$:
    \begin{equation}\label{eq:masked_diffusion_step}
     x_{i(m)}\sim\mu_G\paren{x_{i(m)}\in\,\cdot\,\middle|x_{S(m-1)\cap \Ball(i(m),\ell)}}\, . 
    \end{equation}
    We denote by $\hmu^{\mathrm{md}}_{G,\ell}$ the law of the resulting output $x=(x_1,\dots,x_N)$
     conditional on $G$.
\end{definition}
Since the law of $G\sim\cG(N,\gamma/N)$ is invariant under relabeling of the vertices, and the relative entropy is invariant under relabeling of the coordinates, the law of $D(\mu_G\|\hmu^{\mathrm{md}}_{G,\ell})$ is the same for every such ordering.
Hence, without loss of generality, we take $i(m)=m$ for all $m\in[N]$ throughout.

Let $(T,r)$ be a $\Pois(\gamma)$ GW tree rooted at $r$, and let $\mu_T$
 be the free-boundary Potts Gibbs measure on $T$. The latter can be defined as the weak limit of the Gibbs measures on the 
 first $\ell$ generations of $T$,  denoted by $T_{\ell}$,
 as $\ell\to\infty$. Notice that its marginal on $T_{\ell}$
 is just the Gibbs measure $\mu_{T_{\ell}}$ on $T_{\ell}$. We define
\begin{equation}\label{eq:tree_KL}
    \eps_\ell(t) = \E\bracket{D\paren{\mu_T(x_r\in\,\cdot\,|x_R,x_{\partial T_{\ell}})\middle\Vert
    \mu_T(x_r\in\,\cdot\,|x_R)}},
\end{equation}
where $\partial T_{\ell}$ denotes the set of depth-$\ell$ vertices of $T$, and 
$R$ is a random subset of the vertices of $T_\ell$, whereby for each $v\neq r$, $v\in R$ independently 
with probability $t$.
The expectation is over $T$, $R$, and $x$.
We say the model $\psi$ has \emph{point-to-set correlation decay (with pinning) at density $\gamma$} 
if $\lim_{\ell\to\infty}\eps_\ell(t)=0$ for every fixed $t\in[0,1]$.

Our starting point is the following general result of \cite{ours-corr-decay}, which states that under 
a second moment (replica symmetry) assumption, formally defined in \cref{condition:second_moment}, 
point-to-set correlation decay implies that the window-$\ell$ masked diffusion 
succeeds in sampling from $\mu_G$ with vanishing relative entropy per coordinate.
\begin{theorem}[{\cite[Theorem 1]{ours-corr-decay}}]\label{theorem:general_algorithm}
    Fix $q$, $\gamma$, and $\psi$. Suppose that
    $\sum_{y\in[q]}\psi(x,y)=\opsi$ is independent of $x\in[q]$ and that $\psi$ satisfies \cref{condition:second_moment} and has point-to-set correlation decay  at density $\gamma$.
    For $\ell\in\N$, let $\hmu^{\mathrm{md}}_{G,\ell}$ denote the law, conditional on $G$, of 
    the output of the window-$\ell$ masked diffusion.
    Then for every $\eps>0$ there exists $\ell_0=\ell_0(\eps,q,\gamma,\psi)$ such that for every fixed
     $\ell\geq\ell_0$,
    \begin{align}
        \limsup_{N\to\infty}\frac{1}{N}\E_G\bracket{\1{Z_G>0}D\paren{\mu_G\middle\Vert\hmu^{\mathrm{md}}_{G,\ell}}} \leq \eps.
    \end{align}  
    In particular, if $\ell=\ell(N)\to\infty$ sufficiently slowly, then 
    $\displaystyle\E_G\bracket{\1{Z_G>0}D\paren{\mu_G\middle\Vert\hmu^{\mathrm{md}}_{G,\ell(N)}}}=o(N)$.
\end{theorem}

In the converse direction, window-$\ell$ masked diffusion fails, in the complementary sense of 
$\Omega(N)$ relative entropy, whenever the tree model has reconstruction with pinning for an 
interval of pinning parameters $t$.
\begin{theorem}[{\cite[Theorem 2]{ours-corr-decay}}]\label{theorem:general_impossibility}
    Fix $q$, $\gamma$, and $\psi$. Suppose that
    $\sum_{y\in[q]}\psi(x,y)=\opsi$ is independent of $x\in[q]$, 
     that $\psi$ satisfies 
    \cref{condition:second_moment} at density $\gamma$, that $\psi(x,y)>0$ for all $x,y\in[q]$,
     and that $\langle v,\psi v\rangle<0$ for all nonzero $v\in\R^q$ with $\langle v,\vone\rangle=0$.
    If there exist $0<t_1<t_2<1$ and a constant $\eps_0>0$ such that 
    $\liminf_{\ell\to\infty}\eps_\ell(t)\geq\eps_0$ for every $t\in(t_1,t_2)$, then, with 
    $\hmu^{\mathrm{md}}_{G,\ell}$ as in \cref{theorem:general_algorithm}, there exists $c_*>0$ such that for every 
    $\ell\geq1$,
    \begin{align}
    \liminf_{N\to\infty}\frac1N\E_G\bracket{D\paren{\mu_G\middle\Vert\hmu^{\mathrm{md}}_{G,\ell}}} \geq c_*. 
    \end{align}
\end{theorem}
\begin{remark}
    In \cite{ours-corr-decay}, point-to-set correlation decay is defined in terms of 
    a slightly different quantity from $\eps_{\ell}(t)$. We refer to \cref{sec:MatchingDefs},
    which shows that the two definitions are actually equivalent.
 \end{remark}

\subsection{Masked diffusions with belief propagation}\label{sec:BP_masked_diffusion}

The window-$\ell$ masked diffusion of \cref{definition:algorithm} uses the exact finite-window conditional marginals of $\mu_G$.
On locally tree-like graphs, these can be computed approximately by belief propagation (BP), which yields the algorithm of \cref{theorem:Potts_nonreconstruction,theorem:Potts_impossibility}.
Our definition corresponds to the special case of BP for pairwise graphical models; we refer readers to \cite{mezard_montanari} for a comprehensive overview of BP.
\begin{definition}[Belief propagation]\label{definition:BP}
    Let $H=(V_H,E_H)$ be a graph, $S\subseteq V_H$ a pinned set with data $x_S\in[q]^S$, and $\ell\geq1$.
    Belief propagation messages are indexed by ordered pairs $(v,u)$ with $\set{v,u}\in E_H$, and are probability distributions on $[q]$, initialized as
    \[ \nu^0_{v\to u} = \begin{cases} \delta_{x_v} & v\in S, \\ \Unif([q]) & v\not\in S,\end{cases} \]
    and updated, for $s\geq0$, by $\nu^{s+1}_{v\to u}=\delta_{x_v}$ for $v\in S$, and for $v\not\in S$ by
    \[ \nu^{s+1}_{v\to u}(a) = \frac{1}{z^{s+1}_{v\to u}}\prod_{w\in N(v)\setminus\set{u}}\sum_{b\in[q]}\psi(a,b)\nu^s_{w\to v}(b), \]
    where $z^{s+1}_{v\to u}$ is the normalizing constant; if $z^{s+1}_{v\to u}=0$ we set $\nu^{s+1}_{v\to u}=\Unif([q])$ by convention.
    For $r\in V_H\setminus S$, the \emph{depth-$\ell$ BP marginal estimate} at $r$ is
    \[ \mu_H^{\BP(\ell)}(x_r=a;x_S) = \frac{1}{z}\prod_{w\in N(r)}\sum_{b\in[q]}\psi(a,b)\nu^{\ell-1}_{w\to r}(b), \]
    with normalizing constant $z$, again with the convention that the output is $\Unif([q])$ if $z=0$.
    (For $r\in S$ we set the output to $\delta_{x_r}$.)
    We refer to this computation as \emph{$\ell$ BP iterations}: $\ell-1$ rounds of message updates, followed by the final product at $r$.
\end{definition}
\begin{definition}[BP-based masked diffusion]\label{definition:BP_algorithm}
    Fix $\ell\geq1$.
    The \emph{BP-based masked diffusion with $\ell$ BP iterations} uses the same ordering $i(1),\dots,i(N)$ as in \cref{definition:algorithm}, and at each step $m\in[N]$ samples $x_{i(m)}$ according to the depth-$\ell$ BP marginal estimate given the previously sampled values:
    \begin{equation}\label{eq:BP_masked_diffusion_step}
     x_{i(m)}\sim\mu_G^{\BP(\ell)}\paren{x_{i(m)}\in\,\cdot\,;x_{S(m-1)}}\, .
    \end{equation}
    We denote by $\hmu_{G,\ell}$ the law of the resulting output $x=(x_1,\dots,x_N)$ conditional on $G$.
\end{definition}
As for \cref{definition:algorithm}, the law of $D(\mu_G\|\hmu_{G,\ell})$ does not depend on the ordering when $G\sim\mc G\paren{N,\gamma/N}$, and we take $i(m)=m$ for all $m\in[N]$.

The following proposition, proven in \cref{appendix:BP}, shows that replacing the exact finite-window marginals by their BP estimates does not change the relative entropy per coordinate.
Its main input is the comparison between $\mu_G$ and the Gibbs measure on a ball established in \cite[Proposition 4.5]{ours-corr-decay}; see also \cite[Remark 3.4]{ours-corr-decay}.
\begin{proposition}\label{proposition:BP_transfer}
    Fix $q$, $\gamma$, and $\psi$. Suppose that $\sum_{y\in[q]}\psi(x,y)=\opsi$ is independent of $x\in[q]$ and that $\psi(x,y)>0$ for all $x,y\in[q]$.
    For $\ell\geq1$, let $\hmu^{\mathrm{md}}_{G,\ell}$ and $\hmu_{G,\ell}$ be as in \cref{definition:algorithm,definition:BP_algorithm}, respectively.
    \begin{enumerate}[label=(\alph*), ref=(\alph*)]
        \item\label{item:BP_transfer_lower} For every graph $G$ on the vertex set $[N]$ and every $\ell\geq1$,
        \[ D\paren{\mu_G\middle\Vert\hmu_{G,\ell}} \geq D\paren{\mu_G\middle\Vert\hmu^{\mathrm{md}}_{G,\ell}}. \]
        \item\label{item:BP_transfer_upper} If $\psi$ satisfies \cref{condition:second_moment} at density $\gamma$, then for every fixed $\ell\geq1$ and $G\sim\cG(N,\gamma/N)$,
        \[ \lim_{N\to\infty}\frac1N\E_G\bracket{D\paren{\mu_G\middle\Vert\hmu_{G,\ell}}-D\paren{\mu_G\middle\Vert\hmu^{\mathrm{md}}_{G,\ell}}} = 0. \]
    \end{enumerate}
    In particular, under the hypotheses of \cref{theorem:general_algorithm} and \cref{theorem:general_impossibility}, respectively, their conclusions hold with $\hmu_{G,\ell}$ in place of $\hmu^{\mathrm{md}}_{G,\ell}$.
\end{proposition}

 \subsection{\cref{theorem:Potts_nonreconstruction}}\label{subsubsec:Potts_nonreconstruction}

By an application of Theorem \ref{theorem:general_algorithm} and \cref{proposition:BP_transfer}, 
the proof of \cref{theorem:Potts_nonreconstruction} amounts to verifying 
non-reconstruction with pinning for the antiferromagnetic Potts model on the $\Pois(\gamma)$ GW
 tree $T$,
for $\gamma = (q-1+e^{-\beta})D$ and $D\leq\log q - O(1)$
at all sufficiently large $\beta$. In what follows, $T_{\ell}$ will be the subtree formed by the first $\ell$ generations
 of $T$.

The proof of non-reconstruction  comprises two main phases, presented in 
\cref{subsection:nonreconstruction_burnin,subsection:contraction}, respectively.
The structure of the arguments is similar to that of Sly \cite{sly2009reconstruction}, who considered the 
case for $\beta=\infty$, $t=0$  (proper $q$-colorings with no pinning). Pinning 
introduces new challenges, in particular for the second phase, as we will emphasize below.

 Reconstruction can be characterized by whether,
 conditioned on the root being color 1, the difference in posterior probabilities of the 
 root being color 1 depending on whether the boundary (i.e., depth-$\ell$) colors are revealed 
 or not goes to 0.
In other words, let $x_r$ denote the color of the root $r$,
let $S(\ell)$ be the side information consisting of the $t$-fraction of pinned vertices, and 
let $L(\ell)$ be the leaf colors in $T_{\ell}$.
We denote by $\bel(\ell)=(\bel_i(\ell):i\in [q])$ and $\bel^0(\ell)=(\bel^0_i(\ell):i\in [q])$ 
the posterior distributions of the root color with and without the leaf colors, respectively.
\begin{align}
\bel_i(\ell):=\P(x_r=i|S(\ell),L(\ell)),\;\;\;\;\bel^0_i(\ell):=\P(x_r=i|S(\ell))\, .
\end{align}
To establish non-reconstruction, it is sufficient to show 
\begin{align}
    \Delta_\ell(t) = \E_1\bracket{\bel_1(\ell)-\bel^0_1(\ell)} \to 0\label{eq:Delta-Non-Rec}
\end{align}
for all $t\in[0,1]$ as $\ell\to\infty$, where $\E_1$ denotes the expectation conditioned on $x_r=1$.
This difference is always nonnegative, as intuitively $L$ and $S$ provide more 
information than just $S$ about the fact that $x_r$ was indeed 1.

The beliefs $\bel(\ell)$, $\bel^0(\ell)$ obey distributional recursions (in $\ell$),
which are given in Section \ref{section:preliminaries} (see e.g. \cite{mezard2006reconstruction,sly2009reconstruction}). 
The first phase of Sly's argument bounds the recursion 
for $\bel(\ell)$, and establishes that, for $t=0$, $\beta=\infty$,
$\limsup_{\ell\to\infty}\E\bracket{\bel_1(\ell)} < 2/q$.
An analogous argument lets us prove that for sufficiently large $\beta$ and fixed $t\in[0,1]$,
\begin{align}
\limsup_{\ell\to\infty}\E_1\bracket{\bel_1(\ell)}
\leq \frac{1}{(q-1)e^{-tD}}\Big(1+O\paren{(\log q)^{-1}}\Big) \, .\label{eq:FirstPhaseBound}
\end{align}
We observe that the right-hand side is small for all $t\in[0,1]$, provided
 $D\leq \log (q-1) - O(1)$. This is the basic mechanism that  prevents
non-reconstruction with pinning at general $t$ from holding all the way to the 
$t=0$ threshold  $D=\log (q-1) + \log\log (q-1) + O(1)$.

The bound in Eq.~\eqref{eq:FirstPhaseBound} has a simple heuristic explanation.
Consider the case $\beta=\infty$ for simplicity and consider only the information about the
root that comes from vertices that are pinned (revealed) among the depth-one vertices.
Then the belief at the root $b(1)$ is uniformly random among colors that do not appear among the revealed ones.
A simple calculation shows that the number of occurrences of color $j\in \set{2,\dots,q}$ among the 
children of $r$ is $\Pois(D)$ (each of the $\Pois(\gamma)$ children has color $j$ with probability 
$1/(q-1+e^{-\beta})$).
Hence, the probability that the root has no pinned children of color $j\in \{2,\dots,q\}$
is $e^{-tD}$, and the expected number of such `available' colors is
$(q-1)e^{-tD}$. Since color 1 is always available, the  belief of color 1 is approximately 
$1/(1+(q-1)e^{-tD})\approx 1/((q-1)e^{-tD})$.

Note that this calculation does not use any information about the root 
from vertices of depth $2$ and larger. Hence, it can actually be turned into a lower bound on $\bel^0_1(\ell)$,
namely $\E\bel^0_1(\ell) \ge (1+o(1))/((q-1)e^{-tD})$. This is different from 
the case $t=0$ analyzed in \cite{sly2009reconstruction}, since in that case 
$\bel^0_1(\ell)  =1/q$ with probability one.
This has two  implications. \emph{First,} it means that the upper bound of \eqref{eq:FirstPhaseBound}
is essentially sharp. \emph{Second,} in order to prove \cref{eq:Delta-Non-Rec},
we need to really analyze the difference $\bel_1(\ell)-\bel^0_1(\ell)$, and not just the recursion for 
$\bel(\ell)$. This is the most significant challenge in comparison with the proof
of \cite{sly2009reconstruction}.

Hence in the second phase of the proof, we need to show that 
$\E_1\bracket{\bel_1(\ell)-\bel^0_1(\ell)} \to 0$
and can assume that $\E\bracket{\bel_1(\ell_0)}\lesssim  1/((q-1)e^{-tD})$
for some $\ell_0$ large enough. 

To motivate our argument, 
suppose that  $\bel_1(\ell)$ and $\bel^0_1(\ell)$ are already infinitesimally close together
(the first phase does not imply this).
Then we can hope to differentiate the belief recursion to show that, under one iteration,
$\Delta_{\ell+1}(t) \le (1/2)\cdot \Delta_{\ell}(t)$, and hence conclude.

In order to be able to apply differential calculus, 
we interpolate between $b^0(\ell)$ and $b(\ell)$, i.e., between the posterior of the root given
only the pinned/unmasked vertices $S(\ell)$ and the posterior given the vertices $S(\ell)$ as well as the leaf
colors $L(\ell)$.
We construct this interpolation by revealing the leaf colors through independent Gaussian channels 
with signal-to-noise ratio $s$ ranging from 0 to $\infty$.

With this setup, the belief at the root, $b^s_i(\ell)$ for $i\in[q]$, is a Doob martingale in $s$,
and $\Delta_\ell(t)$ is the integral of the quadratic variation $\de[b^s_i(\ell)]$ of this martingale.
In fact we will show that $\de[b^s_i(\ell)]=\gamma_{ii}(s,\ell)\de s$ 
(where $\gamma_{ii'}(s,\ell)$ more generally gives the quadratic covariation between the 
beliefs for colors $i$ and $i'$).
Denoting by $\E$ the expectation over the root color as well, we get:
\begin{align}
\Delta_\ell(t) = \sum_{i=1}^q\int_0^\infty \E\big\{\gamma_{ii}(s,\ell)\big\}\, \de s\, .
\end{align}
We will essentially show contraction in
\begin{equation}\label{eq:summary_contraction_term}
    \E\bracket{\sum_{i=1}^q \frac{1}{\paren{1-\bel_i(\ell)}^2}\gamma_{ii}(s,\ell)}
\end{equation}
under recursion in $\ell$, which in turn implies exponential decay of $\Delta_\ell(t)$ in $\ell$.

\subsection{\cref{theorem:Potts_impossibility}}

By an application of \cref{theorem:general_impossibility} and \cref{proposition:BP_transfer}, the proof of \cref{theorem:Potts_impossibility} 
follows by showing that, for any $D = \log q + C$, and any sufficiently low temperature,
there exists a non-empty interval of $t$ such that
\begin{align}
\liminf_{\ell\to\infty}\Delta_\ell(t) \ge 1-\delta_C,
\end{align}
where $\delta_C\to0$ as $C\to\infty$, and $\Delta_{\ell}(t)$ is defined as per \cref{eq:Delta-Non-Rec}.

The proof proceeds by separately controlling the recursions for $\bel_1(\ell)$ and $\bel^0_1(\ell)$,
and deriving a lower bound on $\E\bracket{\bel_1(\ell)}$ and an upper bound on 
$\E\bracket{\bel^0_1(\ell)}$. The upper bound on $\E\bracket{\bel^0_1(\ell)}$ is completely
analogous to the first phase of the non-reconstruction proof. Indeed, the recursion
obeyed by $\bel^0_1(\ell)$ is the same as the one  for $\bel_1(\ell)$, with the only
difference that $\bel^0_1(0)=1/q$. We will indeed establish
\begin{align}
\limsup_{\ell\to\infty}\E_1\bracket{\bel^0_1(\ell)} \le \frac{1}{(q-1)e^{-tD}}\, ,
\end{align}
which is small for $D=\log q+C$ and $t = 1-C'/\log q$ with $C'$ large enough.

The main challenge in the proof is showing that $\liminf_{\ell\to\infty}\E_1\bracket{\bel_1(\ell)}$ 
is large, specifically close to 1. To this end, we consider the recursion in the related
quantity 
\begin{align}
h_1(\ell):=\frac{1-\bel_1(\ell)}{e^{-\beta}+\paren{1-e^{-\beta}}\bel_1(\ell)}\, .
\end{align}
We will show that   $\limsup_{\ell \to\infty}\E_1\bracket{h_1(\ell)}$  is small, which will imply that 
$\liminf_{\ell\to\infty}\E_1\bracket{\bel_1(\ell)}$ is large.

We split the analysis of the above quantity into two cases, the case in which there is a pinned, i.e., unmasked,
depth-1 child of color 1, and the case in which there is no such child.
In the latter case the ratio is relatively easily shown to be small. In the former,
$\bel_1(\ell)$ is very small, and hence $h_1(\ell)$ is of order $e^{\beta}$, which is very large.
However, the probability of a pinned depth-1 child of color 1 is of order $e^{-\beta}$ under $\P_1$,
and the two factors cancel.

This analysis is still not sufficient, because we want to prove that $h_1(\ell)$ is small, not
just bounded. This requires an additional technical idea. Instead of controlling 
$\bel_1(\ell)$, we control $\tilde\bel_1(\ell)=\P_{\beta/2}(x_{r}=1|S(\ell),L(\ell))$,
i.e. the posterior at the root computed `as if' the inverse temperature were $\beta/2$
instead of $\beta$. This turns out to have a much more regular behavior than $\bel_1(\ell)$,
and does not suffer from large contributions on rare events.
The bound on this quantity is subsequently used to bound the original belief.
%
%
\section{Preliminaries}\label{section:preliminaries}

In this section, we provide necessary background and preliminary results for the 
proofs of our main results, \cref{theorem:Potts_nonreconstruction,theorem:Potts_impossibility}.

Some of the results in this section apply to the general Gibbs measure of 
\cref{eq:FirstGibbs}, where $\opsi=\sum_{y\in[q]}\psi(x,y)>0$ is always assumed to be independent of 
$x\in[q]$.

\subsection{Second moment condition}\label{subsection:second_moment}
We now state the second moment condition of \cite{ours-corr-decay},
which is required to apply 
\cref{theorem:general_algorithm} and \cref{theorem:general_impossibility}.

For $N\in\N$ and $x,x^1,x^2\in[q]^N$, define the empirical distributions
\begin{align}
\pi(x)=\frac1N\sum_{i=1}^N\delta_{x_i}\in\cuP([q]), \qquad 
\pi_2(x^1,x^2)=\frac1N\sum_{i=1}^N\delta_{(x^1_i,x^2_i)}\in\cuP([q]^2), 
\end{align}
where $\cuP(\Omega)$ denotes the set of probability measures over the set (measurable space)
 $\Omega$, and let $\pi_0=\Unif([q])$ and $\nu_0=\Unif([q]^2)$.
For a graph $G=(V,E)$ on $N$ vertices and $\eps,\eps'>0$, define
\begin{align}
 Z_{\mathrm{bal},\eps} &:= \sum_{x:\norm{\pi(x)-\pi_0}_\TV<\eps}w_G(x)\,,\;\;\;\;w_G(x):=\prod_{(i,j)\in E}\psi(x_i,x_j), \\
Y_{\eps,\eps'} &:= \sum_{\substack{(x^1,x^2): \norm{\pi(x^j)-\pi_0}_\TV<\eps\text{ for }j=1,2\\ \norm{\pi_2(x^1,x^2)-\nu_0}_\TV\geq\eps'}}
w_G(x^1)w_G(x^2)\,.
\end{align}
In words, $Z_G-Z_{\mathrm{bal},\eps}$ is the contribution to $Z_G$ of configurations 
with unbalanced color profile, and $Y_{\eps,\eps'}$ is the contribution to $Z_G^2$ of balanced pairs
 whose overlap profile is $\eps'$-far from uniform.
\begin{condenv}[{\cite[Condition 1]{ours-corr-decay}}]\label{condition:second_moment}
    The model $\psi$ satisfies the \emph{second moment condition at density $\gamma$} if, letting 
    $Z=Z_G$ for $G\sim\mc G(N,\gamma_N/N)$ an Erd\H os--R\'enyi graph on $N$ vertices with edge probability 
    $\gamma_N/N$, the following holds for every sequence $\gamma_N$ with $\abs{\gamma_N-\gamma}=o(N^{-1/2})$.
    For some fixed $\delta\in(0,1)$, define the high-probability event
     $\Omega_\delta=\set{G:\abs{\abs{E_G}-\gamma_N N/2}\leq N^{(1+\delta)/2}}$, and let $\E[X;\Omega_\delta]=\E[X\1{G\in\Omega_\delta}]$ denote the expectation of $X$ over $G\in\Omega_\delta$:
    \begin{enumerate}[label=(\roman*), ref=(\roman*)]
        \item\label{item:condition_balance} for every $\eps>0$ there exists $c>0$ such that $\E[Z-Z_{\mathrm{bal},\eps};\Omega_\delta]\leq e^{-cN}\,\E[Z;\Omega_\delta]$ for all sufficiently large $N$;
        \item\label{item:condition_overlap} for every $\eps'>0$ there exist $\eps,c>0$ such that $\E[Y_{\eps,\eps'};\Omega_\delta]\leq e^{-cN}\,\E[Z;\Omega_\delta]^2$ for all sufficiently large $N$;
        \item\label{item:condition_lower_tail} for every $\eta>0$, $\P\paren{Z\leq e^{-\eta N}\E[Z;\Omega_\delta]}=o_N(1)$.
    \end{enumerate}
\end{condenv}

The following lemma establishes that this condition holds for the 
antiferromagnetic Potts model in a large range of values of $\gamma$ (in particular including the whole
regime below the reconstruction/dynamical transition $\gamma_{\sr}$).
\begin{lemma}\label{lemma:second_moment_condition_holds}
    Let $q\ge q_0$, for an absolute constant $q_0$, and $\psi(x,y) = \exp(-\beta \bone_{x=y})$ for $\beta\in(0,\infty)$ be the potential
    for the antiferromagnetic Potts model. Then, for every $\gamma\in(0,2(q-1)\log(q-1))$, the 
    model satisfies \cref{condition:second_moment} at density $\gamma$.
\end{lemma}
Statements very similar to this one have been proven in the literature 
\cite{achlioptas2005two,gerschenfeld2007reconstruction,montanari2011reconstruction}.
For the reader's convenience, we give a self-contained proof in \cref{appendix:second_moment_condition}.

\subsection{Recursion for beliefs on trees}

We will use several times the following recursion for beliefs on a tree.
If $\bel(\ell)$ is the posterior distribution of the color at the root $r$ of a tree $T$
of depth $\ell$, and $r$ has $d$ children (indexed by $v\in\{1,2,\ldots,d\}$), 
then the following holds for all $x\in [q]$:
\begin{align}
\bel_x(\ell) &= \begin{cases}
\bone_{x=x_r} & \text{if $r$ is pinned/unmasked}, \\
\tilde\bel_x(\ell) & \text{otherwise}, 
\end{cases} \notag\\
\tilde\bel_x(\ell)  &:= \frac{1}{z_r}\prod_{v=1}^d 
\big(1+(e^{-\beta}-1)\bel_{x}^{(v)}(\ell-1)\big)\, ,
\end{align}
where $z_r$ is a normalization constant ensuring $\sum_{x\in [q]} \tilde\bel_x(\ell) = 1$,
and $\bel^{(v)}(\ell-1)$ is the posterior distribution of the color at the $v$-th child of $r$ in the 
subtree rooted at $v$ (which is a tree of depth $\ell-1$).

In particular, if $T$ is a $\Pois(\gamma)$ GW tree, then $d\sim\Pois(\gamma)$
independently of the i.i.d. collection $\{\bel^{(v)}(\ell-1)\}_{v=1}^d$, whose members have the same distribution as 
$\bel(\ell-1)$. Hence, the above induces a distributional recursion on the law of $\bel(\ell)$. 
The initialization of this recursion depends on whether the boundary colors are revealed or not.
We will use this characterization of the law of $\bel(\ell)$ several times in the proofs of our main results.

%
%
\section{Non-reconstruction: Proof of Theorem \ref{theorem:Potts_nonreconstruction}}\label{section:algorithm}
In this section we prove \cref{theorem:Potts_nonreconstruction}.
Throughout, $\psi$ is the antiferromagnetic Potts model at inverse temperature $\beta$, with $q=k+1$ colors, and $\gamma=(k+e^{-\beta})D$ for a branching parameter $0<D\leq\log k-7$, unless explicitly noted otherwise, which will only be invoked to study the boundary case $D=\log k+c$ for a constant $c$.
\subsection{Setup}\label{subsection:nonreconstruction_setup}
Let $T^+$ be a $\Pois(\gamma)$ GW tree truncated to depth $\ell+1$ and rooted at $r$, and let $R^+$ be a random subset of the non-root vertices of $T^+$ such that each vertex is independently included in $R^+$ with probability $t$.
Let $x\sim\mu_{T^+}$.
Let $T$ be $T^+$ truncated to depth $\ell$ and let $R$ be $R^+\cap T$.
Let $J\sim\Pois(\gamma)$ be the number of children of $r$, and enumerate the children $u_1,\dots,u_J$.
Let $S^0=S^0(\ell)$ be the colors of $R$ under $\mu_T$, and let $S^1=S^1(\ell)$ be the colors of $R$ under $\mu_T|x_r=1$.
Similarly define $L^0$ and $L^1$ for the colors of the depth-$\ell$ vertices.
In addition, let $T_j$ for $1 \leq j \leq J$ denote the subtree of $T^+$ rooted at $u_j$, and let $S_j^0$ and $S_j^1$ be the colors of $R^+\cap T_j$ under $\mu_{T^+}$ and $\mu_{T^+}|x_r=1$, respectively.
Similarly let $L_j^0$ and $L_j^1$ denote the colors of the depth-$\ell$ vertices of $T_j$, which are a subset of the depth-$(\ell+1)$ vertices of $T^+$.

The following lemma gives us a sufficient condition for non-reconstruction with pinning at density $\gamma$ (recall \eqref{eq:tree_KL}), which will be more natural for us to work with in this section.
The proof uses no structure of the model beyond the alphabet size, so for example it also works at zero temperature.
\begin{lemma}\label{lemma:KL_bridge}
    Fix $q$, $\gamma>0$, a symmetric $\psi$ with constant row sums, $t\in[0,1]$, and $\ell\geq1$, and let
    \[ \Delta_\ell = \Delta_\ell(t) = \sum_{i=1}^q \E\bracket{\paren{\P\paren{x_r=i\middle| S^0,L^0}-\P\paren{x_r=i\middle| S^0}}^2} \]
    using the notation defined above.
    Then, with $h(s)=-s\log s-(1-s)\log(1-s)$ denoting the binary entropy function and $\eps_\ell(t)$ as in \eqref{eq:tree_KL},
    \[ \eps_\ell(t) \leq h\paren{\min\set{\eta_\ell(t),\tfrac12}}+\eta_\ell(t)\log(q-1), \]
    where $\eta_\ell(t)=\frac{\sqrt{q\Delta_\ell(t)}}{2}$.
    In particular, if $\Delta_\ell(t)\to0$ as $\ell\to\infty$, then $\eps_\ell(t)\to0$, so if $\Delta_\ell(t)\to0$ for all fixed $t\in[0,1]$, then the model has non-reconstruction with pinning at density $\gamma$.
\end{lemma}
\begin{proof}
    The tree model of this section, with observations $(S^0,L^0)=(x_R,x_{\partial T})$, is exactly the model in \eqref{eq:tree_KL}, and with all entropies computed conditionally on $(T,R)$ and then averaged,
    \[ \eps_\ell(t) = \E\bracket{D\paren{\Law\paren{x_r\middle|S^0,L^0}\middle\Vert\Law\paren{x_r\middle|S^0}}} = \E\bracket{H\paren{\Law\paren{x_r\middle|S^0}}}-\E\bracket{H\paren{\Law\paren{x_r\middle|S^0,L^0}}}, \]
    the second equality being the standard identity $\E_{Y,Z}[D(P_{X|Y,Z}\Vert P_{X|Z})]=H(X|Z)-H(X|Y,Z)$, i.e., \eqref{eq:mutual_information_relative_entropy}.

    We claim that for any probability distributions $p,p'$ on $[q]$ with $\tau=\norm{p-p'}_\TV$,
    \begin{equation}\label{eq:fannes}
        \abs{H(p)-H(p')} \leq h(\tau)+\tau\log(q-1).
    \end{equation}
    Indeed, let $(X,X')$ be a maximal coupling, so $\P(X\neq X')=\tau$, and let $J=\1{X\neq X'}$.
    Then
    \[ H(p)-H(p') = H(X)-H(X') \leq H(X|X') \leq H(J|X')+H(X|X',J) \leq h(\tau)+\tau\log(q-1), \]
    since given $J=0$ we have $X=X'$, while given $J=1$ (an event of probability $\tau$) the variable $X$ takes values in $[q]\setminus\set{X'}$; by symmetry the same bound holds for $H(p')-H(p)$.

    Applying \eqref{eq:fannes} pointwise with $p=\Law(x_r|S^0)$, $p'=\Law(x_r|S^0,L^0)$, and $\tau=\tau(S^0,L^0)$ their total variation distance, then taking expectations and using Jensen's inequality for the concave function $h$,
    \[ \eps_\ell(t) \leq \E\bracket{h(\tau)}+\log(q-1)\E[\tau] \leq h\paren{\E[\tau]}+\log(q-1)\E[\tau]. \]
    By Cauchy--Schwarz, applied twice,
    \begin{align*}
        \E[\tau] &= \frac12\E\bracket{\sum_{i=1}^q\abs{\P\paren{x_r=i\middle|S^0,L^0}-\P\paren{x_r=i\middle|S^0}}}
        \\ &\leq \frac12\E\bracket{\sqrt{q\sum_{i=1}^q\paren{\P\paren{x_r=i\middle|S^0,L^0}-\P\paren{x_r=i\middle|S^0}}^2}}
        \\ &\leq \frac{\sqrt{q\Delta_\ell(t)}}{2}
        \\ &= \eta_\ell(t).
    \end{align*}
    Finally, $h(\E[\tau])\leq h(\min\set{\eta_\ell(t),\frac12})$: if $\eta_\ell(t)\leq\frac12$ this holds since $h$ is increasing on $[0,\frac12]$ and $\E[\tau]\leq\eta_\ell(t)$, while if $\eta_\ell(t)>\frac12$ it holds since $h\leq h(\frac12)=\log2$ globally.
\end{proof}
Note that as
\begin{equation*}
    \P\paren{x_r=i\middle| S^0}=\E_{L^0|S^0}\bracket{\P\paren{x_r=i\middle| S^0,L^0}},
\end{equation*}
we have
\[ \E_{L^0|S^0}\bracket{\paren{\P\paren{x_r=i\middle| S^0,L^0}-\P\paren{x_r=i\middle|S^0}}^2} = \E_{L^0|S^0}\bracket{\P\paren{x_r=i\middle|S^0,L^0}^2}-\E_{L^0|S^0}\bracket{\P\paren{x_r=i\middle|S^0,L^0}}^2, \]
so
\begin{equation}\begin{aligned}
    \Delta_\ell(t) &= \sum_{i=1}^q \E\bracket{\paren{\P\paren{x_r=i\middle|S^0,L^0}-\P\paren{x_r=i\middle|S^0}}^2}
    \\ &= \sum_{i=1}^q \E_{S^0}\bracket{\E_{L^0|S^0}\bracket{\P\paren{x_r=i\middle|S^0,L^0}^2} - \P\paren{x_r=i\middle|S^0}^2} 
    \\ &= \sum_{i=1}^q \paren{\E\bracket{\P\paren{x_r=i\middle|S^0,L^0}^2} - \E\bracket{\P\paren{x_r=i\middle|S^0}^2}}. \label{eq:Potts_nonreconstruction_setup_1}
\end{aligned}\end{equation}
\begin{lemma}\label{lemma:sly_lemma1}
    We have
    \[ \Delta_\ell(t) = \E\bracket{\P\paren{x_r=1\middle|S^1,L^1}}-\E\bracket{\P\paren{x_r=1\middle|S^1}}. \]
\end{lemma}
\begin{proof}
    This essentially follows from \cite[Lemma 1]{sly2009reconstruction}, but we provide a proof for completeness.
    By symmetry, $\P(x_r=i)=\frac{1}{q}$ and
    \[ \P\paren{x_r=i\middle|S^0,L^0} \stackrel{d}{=} \P\paren{x_r=1\middle|S^0,L^0} \]
    for all $i$.
    Thus,
    \begin{align*}
        \sum_{i=1}^q \E\bracket{\P\paren{x_r=i\middle|S^0,L^0}^2}
        &= q \E\bracket{\P\paren{x_r=1\middle|S^0,L^0}^2} 
        \\ &= q \sum_{s,\ell}\P\paren{S^0=s,L^0=\ell}\P\paren{x_r=1\middle|S^0=s,L^0=\ell}^2
        \\ &= q\sum_{s,\ell}\P\paren{x_r=1,S^0=s,L^0=\ell}\P\paren{x_r=1\middle|S^0=s,L^0=\ell}
        \\ &= \sum_{s,\ell}\frac{\P\paren{x_r=1,S^0=s,L^0=\ell}\P\paren{x_r=1\middle|S^0=s,L^0=\ell}}{\P\paren{x_r=1}}
        \\ &= \sum_{s,\ell}\P\paren{S^0=s,L^0=\ell\middle|x_r=1}\P\paren{x_r=1\middle|S^0=s,L^0=\ell}
        \\ &= \sum_{s,\ell} \P\paren{S^1=s,L^1=\ell}\P(x_r=1|S^0=s,L^0=\ell)
        \\ &= \E\bracket{\P\paren{x_r=1\middle|S^1,L^1}}.
    \end{align*}
    An identical computation shows
    \begin{equation}\label{eq:sly_lemma1_identity}
        \sum_{i=1}^q \E\bracket{\P\paren{x_r=i\middle|S^0}^2} = \E\bracket{\P\paren{x_r=1\middle|S^1}},
    \end{equation}
    completing the proof using the representation of $\Delta_\ell(t)$ from \eqref{eq:Potts_nonreconstruction_setup_1}.
\end{proof}
As the original definition of $\Delta_\ell$ trivially implies it is nonnegative, \cref{lemma:sly_lemma1} immediately implies the following corollary.
\begin{corollary}\label{corollary:nonreconstruction_gap}
    We have
    \begin{equation*}
        \E\bracket{\P\paren{x_r=1\middle|S^1,L^1}} \geq \E\bracket{\P\paren{x_r=1\middle|S^1}},
    \end{equation*}
    and
    \[ \lim_{\ell\to\infty} \paren{\E\bracket{\P\paren{x_r=1\middle|S^1,L^1}}-\E\bracket{\P\paren{x_r=1\middle|S^1}}} = 0 \]
    implies non-reconstruction.
\end{corollary}

\subsection{Bounding the recursion}\label{subsection:nonreconstruction_burnin}
We first analyze how this difference evolves with $\ell$ to bound it away from 1 for sufficiently large $\ell$.

Recall we let $k=q-1$ and $\gamma=(k+e^{-\beta})D$.
Let
\[ \bel_+ = \bel_+(\ell) = \P\paren{x_r = 1\middle|S^1,L^1}, \]
with $x_+(\ell)=\E\bracket{\bel_+(\ell)}$.
The following result, as well as its proof, including \cref{lemma:sly_lemma3} that follows, is a modification of \cite[Lemmas 2 and 3]{sly2009reconstruction} to account for positive temperature and our pinning of a $t$-fraction of the vertices.
\begin{lemma}\label{lemma:sly_lemma2}
    For all $-100\leq c\leq 1.2$ and $t\in[0,1]$, and for all sufficiently large $k\geq k_0(t)$ and $\beta\geq2\log\log k$, if $D=\log k + c$, then
    \[ \limsup_\ell x_+(\ell) \leq \frac{1+O\paren{\frac{1}{\log k}}}{ke^{-tD}}, \]
    where $O\paren{\frac1{\log k}}$ denotes a term bounded by $\frac{C}{\log k}$ for some absolute constant $C$.
\end{lemma}
\begin{proof}
    For brevity, let $a=1-e^{-\beta}$.
    We first record why a child of true color $1$ can be deleted when upper bounding the expected color-$1$ belief.
    Let $Y$ be the posterior at the unpinned root of a child subtree from its observations; let $\P_0$ denote its unconditioned law and $\P_1$ its law conditioned on its true color being $1$.
    Color symmetry and Bayes' rule give $\E_1[f(Y)]=q\E_0[Y_1f(Y)]$, and the law under $\E_0$ is invariant under permutations of the coordinates.
    Fix any root belief $p\in\cuP([q])$ computed without this child, and write
    \[ d(Y)=1-a\sum_i p_iY_i, \qquad d_j(Y)=1-a\paren{p_1Y_j+p_jY_1+\sum_{i\notin\set{1,j}}p_iY_i}. \]
    Both denominators are at least $e^{-\beta}$.
    Swapping coordinates $1$ and $j$ under $\E_0$, for every $j\neq1$,
    \begin{align*}
        \E_0\bracket{\frac{Y_1(Y_j-Y_1)}{d(Y)}}
        &= \frac{1}{2}\E_0\bracket{\frac{Y_1(Y_j-Y_1)}{d(Y)}+\frac{Y_j(Y_1-Y_j)}{d_j(Y)}}
        \\ &= -\frac12\E_0\bracket{\frac{(Y_1-Y_j)^2\paren{1-a\paren{p_j(Y_1+Y_j)+\sum_{i\notin\set{1,j}}p_iY_i}}}{d(Y)d_j(Y)}}
        \\ &\leq0.
    \end{align*}
    Consequently, the difference between the expected beliefs with and without the color-$1$ child is 
    \begin{equation}\label{eq:same_color_deletion}
        \begin{split}
            \E_1\bracket{\frac{p_1(1-aY_1)}{d(Y)}}-p_1
            &= \E_1\bracket{\frac{p_1(1-aY_1-d(Y))}{d(Y)}}
            \\ &= \E_1\bracket{\frac{ap_1\sum_{j\neq 1}p_j(Y_j-Y_1)}{d(Y)}}
            \\ &= aqp_1\sum_{j\neq1}p_j\E_0\bracket{\frac{Y_1(Y_j-Y_1)}{d(Y)}}
            \\ &\leq0.
        \end{split}
    \end{equation}
    A pinned color-$1$ child can also be deleted, since its addition changes $p_1$ to $e^{-\beta}p_1/(1-ap_1)\leq p_1$ pointwise.

    As before, condition on $x_r=1$, and let $\mc F$ denote the $\sigma$-algebra generated by $J$, the colors $x_{u_j}$ of the depth-one vertices, and their pinning indicators.
    Let $B_j=\1{u_j\notin R^+}$, $C_{ij}=\1{u_j\in R^+,x_{u_j}=i}$, and let $Y_{ij}$ be the posterior probability of $x_{u_j}=i$ from the observations in $T_j$, with the child itself unpinned.
    For $1\leq i\leq q$, let $b_i$ be the number of unpinned depth-one vertices of color $i$.
    By Poisson splitting, the $b_i$ are independent, with $b_1\sim\Pois((1-t)e^{-\beta}D)$ and $b_i\sim\Pois((1-t)D)$ for $2 \leq i \leq q$.
    Define
    \[ U_i=\prod_{1\leq j\leq J:x_{u_j}=i,\ u_j\notin R^+}(1-aY_{ij}). \]
    Conditional on $\mc F$, the $U_i$ are independent and distributed as products of $b_i$ independent copies of $1-a\bel_+(\ell)$; in particular $0<U_i\leq1$.

    Let $\overline \bel$ be the root belief computed after deleting every depth-one vertex of true color $1$ and its subtree.
    Conditional on $\mc F$, the child-subtree observations are independent.
    Applying \eqref{eq:same_color_deletion} successively to the unpinned color-$1$ children, and deleting the pinned color-$1$ children pointwise, gives
    \begin{equation}\label{eq:sly_lemma2_deletion}
        \E\bracket{\bel_+(\ell+1)\middle|\mc F}\leq\E\bracket{\overline \bel\middle|\mc F}.
    \end{equation}
    We write $\overline \bel=Z_1/\sum_{i=1}^qZ_i$, where the reduced weights are
    \[ Z_i=\exp\paren{-\beta\1{i\neq1}\sum_{j=1}^JC_{ij}}\prod_{1\leq j\leq J:x_{u_j}\neq1,\ u_j\notin R^+}(1-aY_{ij}). \]
    The variable $U_1$ retains its original definition and is independent, conditionally on $\mc F$, of all these reduced weights; it will be used only as an auxiliary factor below.

    Fix $2\leq m\leq q$ and define
    \[ W_1=\prod_{1\leq j\leq J:x_{u_j}\notin\set{1,m},\ u_j\notin R^+}(1-aY_{1j}),\qquad
       W_m=\prod_{1\leq j\leq J:x_{u_j}\notin\set{1,m},\ u_j\notin R^+}(1-aY_{mj}). \]
    Then
    \begin{equation}\label{eq:sly_lemma2_Zm}
        Z_m=\exp\paren{-\beta\sum_{j=1}^JC_{mj}}W_mU_m.
    \end{equation}
    Define
    \[ \widetilde Z_m=\exp\paren{-\beta\sum_{j=1}^JC_{mj}}W_1U_m,\qquad
       \widetilde Z_1=W_m\prod_{1\leq j\leq J:x_{u_j}=m,\ u_j\notin R^+}(1-aY_{1j}), \]
    and $\widetilde Z_i=Z_i$ for $i\notin\set{1,m}$.
    Let $\mc G=\sigma(\mc F,U_1,\dots,U_q)$.
    Conditional on $\mc F$, the child message vectors are independent, and for each child of true color outside $\set{1,m}$ their law is invariant under swapping coordinates $1$ and $m$, even after conditioning on their true-color coordinate.
    Thus, conditionally on $\mc G$,
    \begin{equation}\label{eq:sly_lemma2_distribution}
        (W_1,W_m,Z_1,\dots,Z_q)\stackrel d=(W_m,W_1,\widetilde Z_1,\dots,\widetilde Z_q).
    \end{equation}
    Since
    \[ \paren{W_1+\sum_{i=2}^qZ_i}-\paren{W_m+\sum_{i=2}^q\widetilde Z_i}
       =(W_1-W_m)\paren{1-\exp\paren{-\beta\sum_{j=1}^JC_{mj}}U_m}, \]
    the difference of the reciprocal denominators has the opposite sign to $W_1-W_m$.
    Symmetrizing by \eqref{eq:sly_lemma2_distribution} therefore gives
    \begin{align*}
        \E\bracket{\frac{W_m-W_1}{W_1+\sum_{i=2}^qZ_i}\middle|\mc G}
        &=\frac12\E\bracket{(W_m-W_1)\paren{\frac1{W_1+\sum_{i=2}^qZ_i}-\frac1{W_m+\sum_{i=2}^q\widetilde Z_i}}\middle|\mc G}
        \geq0.
    \end{align*}
    As $Z_1\leq W_1$, it follows that
    \begin{equation}\begin{aligned}\label{eq:sly_lemma2_Wm_inequality}
        \E\bracket{\overline \bel\middle|\mc G}
        &\leq\E\bracket{\frac{W_1}{W_1+\sum_{i=2}^qZ_i}\middle|\mc G}
        \leq\E\bracket{\frac{W_m}{W_1+\sum_{i=2}^qZ_i}\middle|\mc G}
        \leq\E\bracket{\frac{W_m}{\sum_{i=1}^qZ_i}\middle|\mc G}.
    \end{aligned}\end{equation}
    Multiplying by the $\mc G$-measurable factors $\exp(-\beta\sum_jC_{mj})U_m$ yields
    \[ \exp\paren{-\beta\sum_{j=1}^J C_{mj}}U_m \E\bracket{\overline \bel\middle|\mc G} \leq \E\bracket{\frac{Z_m}{\sum_{i=1}^q Z_i}\middle|\mc G} \]
    by \eqref{eq:sly_lemma2_Zm}, and summing over $m\geq2$, we obtain
    \[ \sum_{i=2}^q\exp\paren{-\beta\sum_{j=1}^J C_{ij}}U_i \E\bracket{\overline \bel\middle|\mc G} \leq \E\bracket{\frac{\sum_{i=2}^q Z_i}{\sum_{i=1}^q Z_i}\middle|\mc G} = 1 - \E\bracket{\frac{Z_1}{\sum_{i=1}^q Z_i}\middle|\mc G} = 1 - \E\bracket{\overline \bel\middle|\mc G},\]
    so
    \[ \E\bracket{\overline \bel\middle|\mc G}\leq\frac1{1+\sum_{i=2}^q\exp\paren{-\beta\sum_jC_{ij}}U_i}. \]
    Averaging conditionally on $\mc F$, using \eqref{eq:sly_lemma2_deletion} and $U_1\leq1$, yields the bound for the original root belief
    \begin{equation}\label{eq:sly_lemma2_conditional_bound}
        \E\bracket{\bel_+(\ell+1)\middle|\mc F}
        \leq\E\bracket{\frac1{1+U_1\sum_{i=2}^q\exp\paren{-\beta\sum_jC_{ij}}U_i}\middle|\mc F}.
    \end{equation}

    Using $1/(1+x)=\int_0^1s^x\di s$, the inequality $s^u\leq1-(1-s)u$ for $s,u\in[0,1]$ following from convexity in $u$, and the conditional independence of the $U_i$, we have
    \begin{align*}
        \E&\bracket{\bel_+(\ell+1)\middle|\mc F}
        \leq\E\bracket{\int_0^1s^{U_1\sum_{i=2}^q\exp\paren{-\beta\sum_jC_{ij}}U_i}\di s\middle|\mc F}
        \\ &\leq 1-\paren{1-ax_+(\ell)}^{b_1}\E\bracket{1-\int_0^1 s^{\sum_{i=2}^q\exp\paren{-\beta\sum_j C_{ij}}U_i}\di s\middle|\mc F}
        \\ &\leq1-\paren{1-ax_+(\ell)}^{b_1}
        \paren{1-\int_0^1\prod_{i=2}^q\paren{1-(1-s)\exp\paren{-\beta\sum_jC_{ij}}\paren{1-ax_+(\ell)}^{b_i}}\di s}.
    \end{align*}
    Here the convexity bound is applied first to $U_1$, with base $s^{\sum_{i=2}^q\exp(-\beta\sum_jC_{ij})U_i}$, and then to each $\exp(-\beta\sum_jC_{ij})U_i$.
    The counts $b_1,\dots,b_q$ and $\sum_jC_{ij}\sim\Pois(tD)$ for $2\leq i\leq q$ are mutually independent.
    Averaging these Poisson variables gives
    \begin{align*}
        x_+(\ell+1)
        &\leq1-\exp\paren{-ax_+(\ell)(1-t)e^{-\beta}D}
        \paren{1-\int_0^1\paren{1-(1-s)e^{-atD}e^{-ax_+(\ell)(1-t)D}}^k\di s}
        \\ &\leq1-\exp\paren{-ax_+(\ell)(1-t)e^{-\beta}D}
        \paren{1-\int_0^1\exp\paren{-k(1-s)e^{-atD}e^{-ax_+(\ell)(1-t)D}}\di s}.
    \end{align*}
    Evaluating the integral shows $x_+(\ell+1)\leq g(x_+(\ell))$, where $g:[0,1]\to[0,1]$ is given by
    \begin{equation}\begin{aligned}
        g(y) &= 1 - \exp\paren{-\paren{1-e^{-\beta}}y(1-t)e^{-\beta}D}
        \\ &\quad\cdot\paren{1-\frac{1-\exp\paren{-k\exp\paren{-\paren{1-e^{-\beta}}tD}\exp\paren{-\paren{1-e^{-\beta}}y(1-t)D}}}{k\exp\paren{-\paren{1-e^{-\beta}}tD}\exp\paren{-\paren{1-e^{-\beta}}y(1-t)D}}}. \label{eq:sly_lemma2_function}
    \end{aligned}\end{equation}
    As $(1-e^{-z})/z$ is decreasing in $z>0$, both factors in $1-g(y)$ are nonincreasing in $y$, so $g$ is increasing.
    The result now follows from \cref{lemma:sly_lemma3}.
\end{proof}
Note that $g$ is an increasing function with $g(0)>0$ and $g(1)<1$, so it has at least one fixed point in $[0,1]$.
\begin{lemma}\label{lemma:sly_lemma3}
    Let $x_0,x_1,\dots$ be a sequence of positive real numbers such that $x_0=1$ and $x_{\ell+1}=g(x_\ell)$ for all $\ell$, where $g$ is given by \eqref{eq:sly_lemma2_function}.
    For all $-100\leq c\leq 1.2$ and $t\in[0,1]$, and for all sufficiently large $k\geq k_0(t)$ and $\beta\geq2\log\log k$, if $D=\log k + c$, then $g$ has a unique fixed point, and thus $\limsup_\ell x_\ell$ is this fixed point, and moreover satisfies 
    \begin{equation}\label{eq:sly_lemma3}
        \limsup_\ell x_\ell \leq \frac{1+O\paren{\frac{1}{\log k}}}{ke^{-tD}}.
    \end{equation}
\end{lemma}
\begin{proof}
    We rewrite $g$ as
    \begin{align*}
        g(x)
        &= 1 - \exp\paren{-\paren{1-e^{-\beta}}x(1-t)e^{-\beta}D}
        \\ &\quad\cdot\paren{1-\frac{1-\exp\paren{-k\exp\paren{-\paren{1-e^{-\beta}}\paren{t+(1-t)x}D}}}{k\exp\paren{-\paren{1-e^{-\beta}}\paren{t+(1-t)x}D}}}.
    \end{align*}
    Let $y_\ell=t+(1-t)x_\ell\in[t,1]$, so that we equivalently want to understand when
    \begin{align*}
        h(y)
        &= 1 - (1-t)\exp\paren{-\paren{1-e^{-\beta}}(y-t)e^{-\beta}D}
        \\ &\quad\cdot\paren{1-\frac{1-\exp\paren{-k\exp\paren{-\paren{1-e^{-\beta}}yD}}}{k\exp\paren{-\paren{1-e^{-\beta}}yD}}}
    \end{align*}
    has a unique fixed point in $y\in[t,1]$ for all $t\in[0,1)$; when $t=1$, $g$ is constant and thus has a unique fixed point.
    The fixed-point equation is equivalent to
    \begin{align*}
        1 - t
        &= \frac{(1-y)e^{\paren{1-e^{-\beta}}(y-t)e^{-\beta}D}ke^{-\paren{1-e^{-\beta}}yD}}{ke^{-\paren{1-e^{-\beta}}yD}+\exp\paren{-ke^{-\paren{1-e^{-\beta}}yD}}-1},
    \end{align*}
    which we rearrange to
    \begin{align}\label{eq:sly_lemma3_fixedpoint}
        \paren{1-t}e^{\paren{1-e^{-\beta}}te^{-\beta}D}
        &= \frac{(1-y)ke^{-\paren{1-e^{-\beta}}^2yD}}{ke^{-\paren{1-e^{-\beta}}yD}+\exp\paren{-ke^{-\paren{1-e^{-\beta}}yD}}-1}.
    \end{align}
    Note that the left-hand side depends on $t$ but not $y$, and vice versa for the right-hand side, which we denote as $R(y)$.
    Then it suffices to show $R$ is strictly decreasing on $[0,1]$, as then \eqref{eq:sly_lemma3_fixedpoint} has at most one solution in $y\in[t,1]$ for any fixed $t\in[0,1]$, but one solution must always exist as we previously justified that $g$ has at least one fixed point in $[0,1]$.

    Note that $z+e^{-z}>1$ for all $z>0$, and let $z=ke^{-\paren{1-e^{-\beta}}yD}>0$.
    Then
    \begin{align*}
        R'(y)
        &= \frac{\paren{z+e^{-z}-1}\paren{-ke^{-\paren{1-e^{-\beta}}^2yD}-k(1-y)D\paren{1-e^{-\beta}}^2e^{-\paren{1-e^{-\beta}}^2yD}}}{\paren{z+e^{-z}-1}^2}
        \\ &\quad - \frac{\paren{-D\paren{1-e^{-\beta}}z+D\paren{1-e^{-\beta}}ze^{-z}}\paren{1-y}ke^{-\paren{1-e^{-\beta}}^2yD}}{\paren{z+e^{-z}-1}^2},
    \end{align*}
    where the numerator has the same sign as $R'(y)$.
    Let $y=1-\frac{a}{\log k}$ for $a\in[0,200]$ and $D=\log k + c$ for $c\in[-100,100]$.
    Then as $\beta\geq2\log\log k$, so that $1-e^{-\beta} \geq 1 - \frac{1}{(\log k)^2}$, we have
    \[ z=e^{a-c}\paren{1+O\paren{\frac{1}{\log k}}} \]
    and similarly
    \[ ke^{-\paren{1-e^{-\beta}}^2yD} = e^{a-c}\paren{1+O\paren{\frac{1}{\log k}}}, \]
    as well as
    \[ e^{-z} = e^{-e^{a-c}}\paren{1+O\paren{\frac{1}{\log k}}}. \]
    Thus, the numerator of $R'(y)$ is
    \begin{align*}
        & \paren{1+O\paren{\frac{1}{\log k}}}\paren{e^{a-c}+e^{-e^{a-c}} - 1}\paren{-e^{a-c}-\frac{a}{\log k}\paren{\log k + c}e^{a-c}}
        \\ &\quad + \paren{1+O\paren{\frac{1}{\log k}}}\paren{\paren{\log k + c}e^{a-c}\paren{1-e^{-e^{a-c}}}}\frac{a}{\log k}e^{a-c},
    \end{align*}
    which simplifies to
    \begin{align*}
        e^{a-c}\paren{a\paren{1-e^{-e^{a-c}}-e^{a-c}e^{-e^{a-c}}}+\paren{1-e^{a-c}-e^{-e^{a-c}}}} + O\paren{\frac{1}{\log k}}.
    \end{align*}
    For $c\leq 1.2$, this expression without the $O\paren{\frac{1}{\log k}}$ error is at most some negative constant for all $a\in[0,200]$.
    Taking $k\geq k_0'$ for some absolute constant $k_0'$ then ensures this expression is always negative, for all $c\in[-100,1.2]$ and $a\in[0,200]$.
    For $a\geq200$ and $c\in[-100,1.2]$, define for brevity of notation
    \[ z' = ke^{-\paren{1-e^{-\beta}}^2yD} > 0, \]
    so that by factoring out a $z'$ term from the numerator, $R'(y)$ has the same sign as
    \begin{align*}
        &-\paren{z+e^{-z}-1}\paren{1+(1-y)D\paren{1-e^{-\beta}}^2}+(1-y)Dz\paren{1-e^{-\beta}}\paren{1-e^{-z}}
        \\ &= (1-y)D\paren{\paren{1-e^{-\beta}}^2\paren{1-z-e^{-z}}+\paren{1-e^{-\beta}}\paren{z-ze^{-z}}} + \paren{1-z-e^{-z}}
        \\ &\leq \frac{aD}{\log k}\paren{1+e^{-\beta}z} + 1 - z
        \\ &= \paren{a+\frac{ac}{\log k}}\paren{1+e^{-\beta}z} + 1 - z.
    \end{align*}
    Note that for $k\geq e^{200}$,
    \[ z \in\bracket{e^{a-c}e^{\frac{ac}{\log k}}e^{-\frac{2a}{(\log k)^2}},e^{a-c}e^{\frac{ac+2}{\log k}}}, \]
    so
    \[ z\geq e^{a-1.2}e^{-\frac{100a}{200}}e^{-\frac{2a}{(200)^2}} \geq e^{\frac{a}{4}}.  \]
    As $y\in[0,1]$ so $a\leq\log k$, and $\beta\geq2\log\log k$ so $e^{-\beta}\leq\frac{1}{(\log k)^2}$,
    \begin{align*}
        \paren{a+\frac{ac}{\log k}}\paren{1+e^{-\beta}z} + 1 - z
        &\leq 2a + 1 + \frac{2z}{\log k} - z
        \\ &\leq 2a + 1 - \frac{e^{a/4}}{2}
        \\ &< 0,
    \end{align*}
    so $R$ is strictly decreasing on $\bracket{0,1-\frac{200}{\log k}}$.
    Combining this with our analysis for $a\in[0,200]$ shows that $R$ is strictly decreasing on $[0,1]$, as desired, so $g$ has a unique fixed point for all $t\in[0,1]$.

    Lastly, to show \eqref{eq:sly_lemma3}, it suffices to show that for sufficiently large $k\geq k_0(t)$ and $x=\frac{1+\eps}{ke^{-tD}}$ for some $\eps=\eps(k)=O\paren{\frac{1}{\log k}}$, we have $g(x)<x$. Since $g(0)>0$ and $g$ is continuous, the unique fixed point then lies in $(0,x)$.
    Note for $t=1$, as $\beta\geq2\log\log k$, we have
    \[ \paren{1-e^{-\beta}}D=\log k + c - O\paren{\frac{1}{\log k}}, \]
    so
    \[ g\equiv\frac{1-e^{-ke^{-\paren{1-e^{-\beta}}D}}}{ke^{-\paren{1-e^{-\beta}}D}} = \frac{1-e^{-e^{-c}\paren{1+O\paren{\frac{1}{\log k}}}}}{e^{-c}e^{O\paren{\frac{1}{\log k}}}} \leq \frac{1}{e^{-c}} = \frac{1}{ke^{-tD}}. \]
    We now fix $t\in[0,1)$, and observe that $ke^{-tD}=k^{1-t}e^{-tc}$.
    Then we compute, only assuming $\eps\in[0,1]$, which need not be constant in $k$,
    \begin{align*}
        g\paren{\frac{1+\eps}{ke^{-tD}}}
        &= 1 - \exp\paren{-\paren{1-e^{-\beta}}\frac{1+\eps}{ke^{-tD}}(1-t)e^{-\beta}D}
        \\ &\quad + \frac{1-\exp\paren{-k\exp\paren{-\paren{1-e^{-\beta}}\paren{t+(1-t)\frac{1+\eps}{ke^{-tD}}}D}}}{k\exp\paren{-\paren{1-e^{-\beta}}\paren{t+(1-t)\paren{1-e^{-\beta}}\frac{1+\eps}{ke^{-tD}}}D}}
        \\ &\leq O\paren{\frac{1+\eps}{ke^{-tD}}e^{-\beta}D} + \frac{1}{k\exp\paren{-\paren{1-e^{-\beta}}\paren{t+(1-t)\paren{1-e^{-\beta}}\frac{1+\eps}{ke^{-tD}}}D}}
        \\ &\leq \frac{O\paren{\frac{1}{\log k}}}{ke^{-tD}} + \frac{1}{ke^{-tD}e^{-(1-t)\paren{1-e^{-\beta}}\frac{1+\eps}{ke^{-tD}}D}e^{O\paren{\frac{1}{\log k}}}}
        \\ &\leq \frac{O\paren{\frac{1}{\log k}} + 1 + O\paren{\frac{\log k}{ke^{-tD}}} - O\paren{\frac{1}{\log k}}}{ke^{-tD}}
        \\ &\leq \frac{1+O\paren{\frac{1}{\log k}}}{ke^{-tD}},
    \end{align*}
    for sufficiently large $k\geq k_0(t)$, where we use the fact that $t<1$ so that $ke^{-tD}$ is polynomial in $k$, and thus $O\paren{\frac{\log k}{ke^{-tD}}}=O\paren{\frac{1}{\log k}}$.
    Thus, taking $\eps=O\paren{\frac{1}{\log k}}$ for a sufficiently large coefficient, we get the desired result.
\end{proof}
We provided the above lemma to isolate its relatively simple proof by computation, demonstrate the asymptotic coefficient of 1, and push $c$ to be as large as our arguments allow.
The precise upper bound on $c$ implied by our arguments is slightly larger than 1.2, and does not appear to have a simple closed form.
The asymptotic coefficient of 1 supports the following intuition from the zero-temperature case of proper $q$-colorings.
Each of the $k$ other colors, i.e., $\set{2,\dots,q}$ conditioned on $x_r=1$, does not have a pinned depth-1 child of that color with probability $e^{-tD}$, as the rate of such children is $tD$.
Such colors, along with color $1$, which cannot have pinned children at zero temperature, are the only possible colors for the root.
Ignoring second-order effects from depth 2 and beyond, one expects the belief on the root to be uniform among the $1+ke^{-tD}$ expected available colors, and so the belief of color 1 is approximately $\frac{1}{1+ke^{-tD}}\approx\frac{1}{ke^{-tD}}$.

However, the condition $k\geq k_0(t)$ from \cref{lemma:sly_lemma3} involves a bound $k_0(t)$ that diverges as $t\to1$, while \cref{theorem:Potts_nonreconstruction} requires a sufficiently large absolute constant $k_0$ such that we have non-reconstruction for all $t\in[0,1]$ for $k\geq k_0$, i.e., needs a uniform bound in $t$.
Similarly, the previous argument needs some constant lower bound on $c$, though any constant will suffice, not necessarily $-100$ as we arbitrarily chose, and in \cref{theorem:Potts_nonreconstruction} we require non-reconstruction for all $D\leq \log k - 7$, which includes cases with $c$ being arbitrarily negative.
The following supplement establishes the desired uniformity.
\begin{lemma}\label{lemma:burnin_uniform}
    There is an absolute constant $k_0$ such that for all $k\geq k_0$, all $\beta\geq2\log\log k$, all $t\in[0,1]$, and all $0<D\leq\log k-7$,
    \[ \limsup_\ell x_+(\ell) \leq \frac{3}{2ke^{-tD}}. \]
\end{lemma}
\begin{proof}
    The proof of \cref{lemma:sly_lemma2} makes no use of the form of $D$: it shows that $x_+(\ell+1)\leq g(x_+(\ell))$ for all $\ell\geq0$, where $g$ is the increasing function \eqref{eq:sly_lemma2_function}.
    Hence, with $x_0=1$ and $x_{\ell+1}=g(x_\ell)$ as in \cref{lemma:sly_lemma3}, induction gives $x_+(\ell)\leq x_\ell$ for all $\ell$; moreover $x_1\leq1=x_0$, so $(x_\ell)$ is nonincreasing by induction, and its limit is a fixed point of $g$ by continuity.
    It therefore suffices to show that $g(y)<y$ for all $y\in\bracket{\frac3{2\theta},1}$, where $\theta=ke^{-tD}$, as then this fixed point is smaller than $\frac3{2\theta}$.

    Write $x=(1-t)D$ and $A=\paren{1-e^{-\beta}}(1-t)e^{-\beta}D$.
    Since $1-e^{-\beta}\leq1$, the denominator
    \[ z = k\exp\paren{\paren{e^{-\beta}-1}tD}\exp\paren{-\paren{1-e^{-\beta}}y(1-t)D} \]
    appearing in \eqref{eq:sly_lemma2_function} for $y\in[0,1]$ satisfies $z\geq ke^{-tD}e^{-xy}=\theta e^{-xy}$, so, using $e^{-Ay}\geq1-Ay$ and $\frac{1-e^{-z}}z\leq\frac1z$,
    \begin{equation}\label{eq:g_bound}
        g(y) = 1-e^{-Ay}\paren{1-\frac{1-e^{-z}}z} \leq Ay+\frac{1-e^{-z}}z \leq Ay+\frac{e^{xy}}\theta.
    \end{equation}
    Since $\beta\geq2\log\log k$ and $D\leq\log k$, we have $A\leq e^{-\beta}D\leq\frac1{\log k}\leq\frac18$ for $k\geq e^8$.
    Since $D\leq\log k-7$, we have $\theta=ke^{-D}e^x\geq e^7e^x$, so $\frac{e^x}\theta\leq e^{-7}$; in particular $\frac3{2\theta}<1$, and also $\frac x\theta\leq e^{-7}xe^{-x}\leq e^{-8}$, using $xe^{-x}\leq e^{-1}$.
    For $f(y)=\frac{e^{xy}}y>0$, the derivative $\frac{\di\log f}{\di y}=x-\frac1y$ is increasing in $y$. Thus $f$ is maximized over $y\in\bracket{\frac{3}{2\theta},1}$ at one of its endpoints, where
    \[ \frac1\theta\cdot\frac{e^{3x/(2\theta)}}{3/(2\theta)} = \frac23\,e^{3x/(2\theta)} \leq \frac23\,e^{2e^{-8}} \leq \frac34 \qquad\text{and}\qquad \frac1\theta\cdot\frac{e^{x}}{1} \leq e^{-7}. \]
    Hence $\frac{e^{xy}}\theta\leq\frac34\,y$ for all $y\in\bracket{\frac3{2\theta},1}$, and therefore
    \[ g(y) \leq Ay+\frac{e^{xy}}\theta \leq \frac y8+\frac{3y}4 < y. \qedhere \]
\end{proof}
\subsection{Contraction}\label{subsection:contraction}
\cref{lemma:sly_lemma2} shows that the boundary-revealed posterior enters a small neighborhood, which vanishes as $q\to\infty$, but to prove \cref{theorem:Potts_nonreconstruction} we must show the difference $\E\bracket{\P(x_r=1|S^1,L^1)}-\E\bracket{\P(x_r=1|S^1)}$ tends to $0$ for sufficiently large, but finite, $q$.
Our strategy is to interpolate between the two expectations by revealing the depth-$\ell$ colors through independent Gaussian channels of increasing signal-to-noise ratio: the root belief is then a martingale in the channel parameter, the $L^2$ gap is exactly its total expected quadratic variation, and non-reconstruction follows from the expected quadratic variation rate contracting by a factor of $\frac12$ per tree level, by taking our depth $\ell$ to be sufficiently large.

\subsubsection{Belief martingale}
As in the proof of \cref{lemma:sly_lemma2}, we condition on $x_r=1$ and study the recursion for the conditional root marginals.
For $i\in[q]$ let
\[ \bel_i = \bel_i(\ell) = \P\paren{x_r=i\middle|S^1,L^1}, \]
so $\bel_+=\bel_1$, and for a depth-1 vertex $u=u_j$ let
\[ Y_{ui} = \P\paren{x_{u}=i\middle|S_j^1,L_j^1} \]
be the posterior for $u$ within its subtree; this is the quantity denoted $Y_{ij}$ in the proof of \cref{lemma:sly_lemma2}, indexing the children of $r$ by $j$.
For $i\in[q]$, let $S(i)$ denote the set of unpinned depth-1 vertices of color $i$, write $S=S(1)\cup\dots\cup S(q)$, and let $C_i$ be the number of pinned depth-1 vertices of color $i$.
Conditional on $x_r=1$, by Poisson splitting, $\abs{S(i)}\sim\Pois((1-t)D)$ for $2\leq i\leq q$ and $\abs{S(1)}\sim\Pois((1-t)e^{-\beta}D)$, while $C_i\sim\Pois(tD)$ for $2\leq i\leq q$ and $C_1\sim\Pois(te^{-\beta}D)$, all mutually independent.
In this notation the recursion from the proof of \cref{lemma:sly_lemma2} reads
\begin{equation}\label{eq:contraction_recursion}
    \bel_i(\ell+1) = \frac{\displaystyle e^{-\beta C_i}\prod_{u\in S}\paren{1-\paren{1-e^{-\beta}}Y_{ui}}}{\displaystyle\sum_{j=1}^q e^{-\beta C_j}\prod_{u\in S}\paren{1-\paren{1-e^{-\beta}}Y_{uj}}},
\end{equation}
where, conditional on the depth-one data, the vectors $Y_u=(Y_{u1},\dots,Y_{uq})$, $u\in S$, are independent, and for $u\in S(j)$ the law of $Y_u$ is that of $(\bel_i(\ell))_{i\in[q]}$ with the roles of colors $1$ and $j$ interchanged.

The following lemma computes the derivative of the recursion output along any differentiable curve of input messages.
\begin{lemma}\label{lemma:linearized_recursion}
    Fix $\beta\in(0,\infty)$, nonnegative integers $(C_i)_{i\in[q]}$, a finite set $S$, and curves $Y_u:[0,1]\to[0,1]^q$ for $u\in S$.
    Suppose the $Y_u(s)$ are differentiable at $s=0$ with $Y_{ui}(0)<1$ for all $u\in S$ and $i\in[q]$, where $Y_{ui}$ denotes the $i$th component of $Y_u$.
    Define $\bel(s)$ by the right-hand side of \eqref{eq:contraction_recursion} with input $Y(s)$, i.e.,
    \[ \bel_i(s) = \frac{\displaystyle e^{-\beta C_i}\prod_{u\in S}\paren{1-\paren{1-e^{-\beta}}Y_{ui}(s)}}{\displaystyle\sum_{j=1}^q e^{-\beta C_j}\prod_{u\in S}\paren{1-\paren{1-e^{-\beta}}Y_{uj}(s)}} \]
    for all $i\in[q]$, and define $\Delta_{ui}$ by $Y_{ui}'(0)=(1-Y_{ui}(0))\Delta_{ui}$, and let
    \[ g_\beta(y) = \frac{\paren{1-e^{-\beta}}(1-y)}{1-\paren{1-e^{-\beta}}y} \in [0,1-e^{-\beta}] \qquad\text{and}\qquad
    \sigma_i = \sum_{u\in S}g_\beta\paren{Y_{ui}(0)}\Delta_{ui}. \]
    Then $\bel_i(0)\in(0,1)$ for all $i$, $\bel(s)$ is differentiable at $s=0$, and
    \[ \bel_i'(0) = \bel_i(0)\paren{-\sigma_i+\sum_{j=1}^q\bel_j(0)\sigma_j}; \]
    equivalently, defining $\Delta_i$ by $\bel_i'(0)=(1-\bel_i(0))\Delta_i$,
    \begin{equation}\label{eq:Delta_recursion_beta}
        \Delta_i = \bel_i(0)\paren{-\sigma_i+\frac{1}{1-\bel_i(0)}\sum_{j\neq i}\bel_j(0)\sigma_j}.
    \end{equation}
\end{lemma}
\begin{proof}
    Let
    \[ Z_i(s) = e^{-\beta C_i}\prod_{u\in S}\paren{1-\paren{1-e^{-\beta}}Y_{ui}(s)}, \]
    so that
    \[ \bel_i(s) = \frac{Z_i(s)}{\displaystyle\sum_{j=1}^q Z_j(s)}. \]
    Each factor in the product defining $Z_i(s)$ lies in $[e^{-\beta},1]$, so $Z_i(s)>0$ and $\bel_i(0)\in(0,1)$ as $q\geq2$.
    Differentiating,
    \[ (\log Z_i)'(0) = -\sum_{u\in S}\frac{\paren{1-e^{-\beta}}Y_{ui}'(0)}{1-\paren{1-e^{-\beta}}Y_{ui}(0)} = -\sum_{u\in S}g_\beta\paren{Y_{ui}(0)}\Delta_{ui} = -\sigma_i. \]
    Since
    \[ \frac{\displaystyle\sum_{j=1}^q Z_j'(0)}{\displaystyle\sum_{j=1}^q Z_j(0)}=\sum_j\bel_j(0)(\log Z_j)'(0)=-\sum_j\bel_j(0)\sigma_j, \]
    we have
    \[ (\log \bel_i)'(0) = (\log Z_i)'(0)-\frac{\sum_jZ_j'(0)}{\sum_jZ_j(0)} = -\sigma_i+\sum_{j=1}^q\bel_j(0)\sigma_j. \]
    Multiplying by $\bel_i(0)$ gives the formula for $\bel_i'(0)$, and writing
    \[ -\sigma_i+\sum_j\bel_j(0)\sigma_j=-(1-\bel_i(0))\sigma_i+\sum_{j\neq i}\bel_j(0)\sigma_j \]
    and dividing by $1-\bel_i(0)>0$ gives \eqref{eq:Delta_recursion_beta}.
\end{proof}
\begin{corollary}\label{corollary:raw_gradient}
    In the setting of \cref{lemma:linearized_recursion}, view \eqref{eq:contraction_recursion} as a map $F:(Y_u)_{u\in S}\mapsto \bel$ with the counts $(C_i)_{i\in[q]}$ fixed, defined wherever all $Y_{ui}\in[0,1)$.
    Then $F$ is smooth and, with
    \[ \chi_\beta(y) = \frac{g_\beta(y)}{1-y} = \frac{1-e^{-\beta}}{1-\paren{1-e^{-\beta}}y} \in \bracket{1-e^{-\beta},\,e^\beta\paren{1-e^{-\beta}}}, \]
    we have
    \[ \frac{\partial \bel_i}{\partial Y_{uj}} = \chi_\beta\paren{Y_{uj}}\,\bel_i\paren{\bel_j-\delta_{ij}}, \]
    where $\delta_{ij}=\1{i=j}$ is the Kronecker delta function.
\end{corollary}
\begin{proof}
    Apply \cref{lemma:linearized_recursion} to the curve that increases the single coordinate $Y_{uj}$ linearly, so that $\bel_i'(0)=\frac{\partial \bel_i}{\partial Y_{uj}}$: then $\Delta_{uj}=(1-Y_{uj})^{-1}$ and all other $\Delta_{u'j'}$'s vanish, so 
    \[ \sigma_m=\delta_{mj}\,g_\beta(Y_{uj})(1-Y_{uj})^{-1}=\delta_{mj}\,\chi_\beta(Y_{uj}). \qedhere \]
\end{proof}

Recall our notation from \cref{subsection:nonreconstruction_setup}.
Conditionally on $(T,R,x)$, let $(B^v)_{v\in\partial T}$ be independent standard Brownian motions in $\R^q$ indexed by the depth-$\ell$ vertices $v\in\partial T$, and for $s\in[0,\infty)$ define the observation processes
\[ W^v_s = s\,\mbf e_{x_v}+B^v_s \in \R^q, \]
where $\mbf e_1,\dots,\mbf e_q$ is the standard basis of $\R^q$, together with the filtration
\[ \mc H_s = \sigma\paren{T,R,x_R,\paren{W^v_{s'}}_{s'\leq s,\ v\in\partial T}}. \]
At $s=0$ the observer knows the pinned colors only, while as $s\to\infty$ the depth-$\ell$ colors are revealed.

To describe the conditioning on $\mc H_s$, fix $s>0$ and let $\P^s_i$, for $i\in[q]$, denote the law of $\paren{s'\mbf e_i+B_{s'}}_{s'\leq s}$ on the space of continuous paths $b:[0,s]\to\R^q$ with $b(0)=0$, equipped with its Borel $\sigma$-field; thus $\P^s_i$ is the conditional law of the observation $\paren{W^v_{s'}}_{s'\leq s}$ at a leaf $v$ given $x_v=i$. Write $\P^s_0$ for its driftless counterpart, Wiener measure.
These $q+1$ laws are mutually absolutely continuous, with Radon--Nikodym derivatives
\begin{equation}\label{eq:cameron_martin}
    \frac{\di\P^s_i}{\di\P^s_0}(b) = \exp\paren{b_i(s)-\frac s2}.
\end{equation}
This is the Cameron--Martin formula, the case of a constant drift in Girsanov's theorem; see \cite[\S3.5]{karatzas_shreve}.
The point is that the right-hand side of \eqref{eq:cameron_martin} depends on the path $b$ only through its endpoint.
Indeed, conditionally on $(T,R,x)$ the leaf observations are independent with laws $\P^s_{x_v}$, so Bayes' rule with the dominating measure $\bigotimes_{v\in\partial T}\P^s_0$ gives, for $x'\in[q]^{V_T}$,
\begin{equation}\label{eq:leaf_likelihood}
    \P\paren{x=x'\middle|\mc H_s} \propto \1{x'_R=x_R}\,w_T(x')\prod_{v\in\partial T}h_{v,x'_v}(s),
\end{equation}
where $w_T(x')$, as defined in \cref{section:preliminaries}, is the unnormalized measure of $x'$ under our Potts model, and the $h_{v,i}$ are the \emph{leaf likelihood weights}
\begin{equation*}
    h_{v,i}(s) = \exp\paren{W^v_{s,i}-\tfrac s2}.
\end{equation*}
In particular, every conditional law given $\mc H_s$ depends on the observations only through their endpoints $(W^v_s)_{v\in\partial T}$.

Let
\[ \mc S_q = \set{y\in[0,1]^q: \sum_{i=1}^q y_i = 1} \]
be the probability simplex over the $q$ colors.
For a vertex $u$ of $T$, let $T_u$ denote the subtree rooted at $u$ and define the \emph{belief} $M_u(s)\in\mc S_q$ by
\[ M_{u,i}(s) = \P\paren{x_u=i\;\middle|\;x_{R\cap T_u},\ \paren{W^v_{s'}}_{s'\leq s,\ v\in\partial T\cap T_u}} = \P\paren{x_u=i\;\middle|\;x_{R\cap T_u},\ \paren{W^v_{s}}_{v\in\partial T\cap T_u}}, \]
the posterior of $x_u$ in the subtree model $\mu_{T_u}$, given the pinned colors and leaf observations of $T_u$.

Analogously to \eqref{eq:contraction_recursion}, we immediately have the following recursion for $M_{u,i}(s)$.
\begin{fact}\label{fact:soft_BP}
    Almost surely, simultaneously for all $s\in[0,\infty)$:
    \begin{enumerate}[label=(\alph*), ref=(\alph*)]
        \item\label{item:soft_BP_leaves} if $u\in R$ then $M_u(s)=\delta_{x_u}$, and if $u\in\partial T\setminus R$ then
        \[ M_{u,i}(s)=\frac{h_{u,i}(s)}{\displaystyle\sum_{j\in[q]}h_{u,j}(s)}; \]
        \item\label{item:soft_BP_recursion} if $u\notin R\cup\partial T$ has unpinned children $S_u$ and $C_{u,i}$ pinned children of color $i$ for each $i$, then
        \[ M_{u,i}(s) = \frac{e^{-\beta C_{u,i}}\displaystyle\prod_{w\in S_u}\paren{1-\paren{1-e^{-\beta}}M_{w,i}(s)}}{\displaystyle\sum_{j=1}^qe^{-\beta C_{u,j}}\prod_{w\in S_u}\paren{1-\paren{1-e^{-\beta}}M_{w,j}(s)}}, \]
        i.e., the recursion \eqref{eq:contraction_recursion} holds with input messages $Y_w=M_w(s)$;
        \item\label{item:soft_BP_support} if $u\notin R$, then $M_{u,i}(s)\in(0,1)$ for every $i\in[q]$.
    \end{enumerate}
    In particular, $M_r(s)=\P\paren{x_r\in\bullet\middle|\mc H_s}$.
\end{fact}
The following result shows that the belief $M_{u,i}(s)$ is a martingale.
\begin{lemma}\label{lemma:belief_martingale}
    Let $u$ be a vertex of $T$ and let $\mc H^u_s=\sigma\paren{T,R,x_{R\cap T_u},(W^v_{s'})_{s'\leq s,\ v\in\partial T\cap T_u}}$.
    \begin{enumerate}[label=(\alph*), ref=(\alph*)]
        \item\label{item:belief_martingale} For each $i$, $\paren{M_{u,i}(s)}_{s\geq0}$ is a bounded a.s.\ continuous martingale with respect to $(\mc H^u_s)_{s\geq0}$.
        \item\label{item:belief_ito} $M_{u,i}(s)$ is a smooth function of $\paren{s,(W^v_s)_{v\in\partial T\cap T_u}}$ and, pathwise,
        \[ \gamma^u_{ii'}(s) := \frac{\di\bra M_{u,i},M_{u,i'}\ket_s}{\di s} = \sum_{v\in\partial T\cap T_u}\sum_{j=1}^q\frac{\partial M_{u,i}}{\partial W^v_j}(s)\,\frac{\partial M_{u,i'}}{\partial W^v_j}(s). \]
        In particular, the matrix $\gamma^u(s)$ is a.s.\ positive semidefinite.
        Moreover $\bra M_{u,i},M_{u',i'}\ket\equiv0$ whenever $T_u\cap T_{u'}=\emptyset$.
        \item\label{item:belief_endpoints} $M_u(0)$ is the posterior given the pinned colors of $T_u$ alone, while $M_u(\infty):=\lim_{s\to\infty}M_u(s)$ exists a.s.\ and in $L^2$ and is the posterior given additionally the depth-$\ell$ colors of $T_u$.
        We have
        \begin{equation}\label{eq:belief_martingale_upward}
            \sum_{i=1}^q\E\bracket{\bra M_{u,i}\ket_\infty} = \sum_{i=1}^q\E\bracket{\paren{M_{u,i}(\infty)-M_{u,i}(0)}^2} \leq 2.
        \end{equation}
        \item\label{item:belief_gap} For the root, with $\Delta_\ell(t)$ the quantity of \cref{lemma:KL_bridge},
        \[ \Delta_\ell(t) = \sum_{i=1}^q\E\bracket{\bra M_{r,i}\ket_\infty} = \int_0^\infty\sum_{i=1}^q\E\bracket{\gamma^r_{ii}(s)}\di s = \int_0^\infty\sum_{i=1}^q\E\bracket{\gamma^r_{ii}(s)\middle|x_r=1}\di s. \]
    \end{enumerate}
\end{lemma}
\begin{proof}
    \begin{enumerate}[label=(\alph*)]
    \item $M_{u,i}(s)=\P(x_u=i|\mc H^u_s)$ and $(\mc H^u_s)_s$ is a filtration, so $M_{u,i}$ is a Doob martingale; boundedness is clear and continuity follows from \ref{item:belief_ito}.

    \item By Bayes' rule and \eqref{eq:leaf_likelihood},
    \begin{equation}\label{eq:belief_bayes}
        M_{u,i}(s) = \frac{\displaystyle\sum_{x'\in[q]^{V_{T_u}}}\1{x'_u=i,\ x'_{R\cap T_u}=x_{R\cap T_u}}\,w_{T_u}(x')\prod_{v\in\partial T\cap T_u}h_{v,x'_v}(s)}{\displaystyle\sum_{x'\in[q]^{V_{T_u}}}\1{x'_{R\cap T_u}=x_{R\cap T_u}}\,w_{T_u}(x')\prod_{v\in\partial T\cap T_u}h_{v,x'_v}(s)}.
    \end{equation}
    The denominator is positive via the summand $x'=x_{V_{T_u}}$, and the numerator and denominator are both smooth in $\paren{s,(W^v_s)_v}$, so $M_{u,i}$ is smooth as well.
    Each $W^v_j$ is a continuous semimartingale with respect to $\sigma\paren{T,R,x,(W_{s'}^v)_{s'\leq s,v\in\partial T}}$ with
    \[ \bra W^v_j,W^{v'}_{j'}\ket_s=\1{(v,j)=(v',j')}\,s, \]
    as the drift components have finite variation and thus do not affect the quadratic covariation.
    Then the stated formula for $\gamma^u$ follows from It\^o's formula.
    It is a sum of outer products, hence positive semidefinite.
    If $T_u\cap T_{u'}=\emptyset$, the two beliefs are smooth functions of disjoint collections of the driving Brownian motions, so all terms vanish.

    \item At $s=0$ all weights $h_{v,i}(0)=1$.
    As $s\to\infty$, $W^v_s/s\to\mbf e_{x_v}$ a.s., so $x_{\partial T\cap T_u}$ is $\mc H^u_\infty$-measurable.
    Conversely, the Brownian motions are independent of $(T,R,x)$, so
    \[ \P\paren{x_u=i\middle|\mc H^u_\infty}=\P\paren{x_u=i\middle|x_{R\cap T_u},x_{\partial T\cap T_u}}, \]
    and L\'evy's upward theorem gives $M_{u,i}(s)\to\P\paren{x_u=i\middle|\mc H^u_\infty}$ a.s.\ and, by boundedness, in $L^2$.
    The equality in \eqref{eq:belief_martingale_upward} is the $L^2$ isometry for bounded continuous martingales, and pathwise
    \[ \sum_{i=1}^q \paren{M_{u,i}(\infty)-M_{u,i}(0)}^2\leq\sum_{i=1}^q \abs{M_{u,i}(\infty)-M_{u,i}(0)}\leq2, \]
    where both inequalities follow from $M_{u}(s)\in\mc S_q$ for all $s\in[0,\infty]$.
 
    \item The first equality is \ref{item:belief_endpoints} at $u=r$; the second follows from Tonelli's theorem.
    For the third, $\sum_i\gamma^r_{ii}(s)$ is invariant under a global permutation of the colors, and the model conditioned on $\set{x_r=c}$ is the image of the model conditioned on $\set{x_r=1}$ under such a relabeling; averaging over $c$ gives the claim. \qedhere
    \end{enumerate}
\end{proof}
\begin{remark}\label{remark:s_monotonicity}
    Since $M_{u,i}$ is a bounded martingale, $s\mapsto\E\bracket{M_{u,i}(s)^2}$ is nondecreasing.
    By the same computation as in the proof of \cref{lemma:sly_lemma1}, the planted true-color mean satisfies
    \[ \E\bracket{M_{r,1}(s)\middle|x_r=1}=q\,\E\bracket{M_{r,1}(s)^2}, \]
    so it is nondecreasing in $s$ and in particular bounded, \emph{uniformly in $s$}, by its value at $s=\infty$, which is exactly the quantity $x_+(\ell)$ controlled by \cref{lemma:sly_lemma2}; the same holds at every unpinned vertex, with $\ell$ replaced by the subtree depth.
\end{remark}
The expansions below repeatedly use planted expectations; the following lemma, which can be viewed as a finite form of the Mecke equation {\cite[Theorem~4.1]{Last_Penrose}}, makes them rigorous.
We provide a proof of this specific formulation for completeness, but results of this form are standard.
\begin{lemma}\label{lemma:mecke}
    Let $A$ be a finite index set, let $(N_a)_{a\in A}$ be independent with $N_a\sim\Pois(\lambda_a)$, and conditionally on $(N_a)_{a\in A}$, let $(S_a)_{a\in A}$ be disjoint index sets with $\abs{S_a}=N_a$ whose elements $u\in S_a$ carry conditionally i.i.d.\ marks $V_u\sim\rho_a$ for some distribution $\rho_a$, independently across classes $a\in A$.
    Write $S=\bigsqcup_aS_a$.
    For $a\in A$, let $\E^{+a}$ denote expectation in the augmented experiment where one additional element $u_*$ with an independent mark $V_{u_*}\sim\rho_a$ is adjoined to $S_a$ (all else unchanged), and define $\E^{+a,+b}$ analogously with two added elements $u_*,w_*$ (allowing $b=a$).
    Then for any bounded measurable function $\Psi$ of the marked collection,
    \begin{align*}
        \E\bracket{\sum_{u\in S_a}\Psi\paren{V_u;(V_w)_{w\in S\setminus\set u}}} &= \lambda_a\,\E^{+a}\bracket{\Psi\paren{V_{u_*};(V_w)_{w\in S}}}, \\
        \E\bracket{\sum_{\substack{u,w\in S_a\\u\neq w}}\Psi\paren{V_u,V_w;(V_{w'})_{w'\in S\setminus\set{u,w}}}} &= \lambda_a^2\,\E^{+a,+a}\bracket{\Psi\paren{V_{u_*},V_{w_*};(V_w)_{w\in S}}}, \\
        \E\bracket{\sum_{u\in S_a}\sum_{w\in S_b}\Psi\paren{V_u,V_w;(V_{w'})_{w'\in S\setminus\set{u,w}}}} &= \lambda_a\lambda_b\,\E^{+a,+b}\bracket{\Psi\paren{V_{u_*},V_{w_*};(V_w)_{w\in S}}} \qquad \text{for }a\neq b,
    \end{align*}
    where the sum in the second identity is over ordered pairs.
\end{lemma}
\begin{proof}
    For the first identity, condition on $N_a=m$: by exchangeability of the marks within $S_a$,
    \[ \E\bracket{\sum_{u\in S_a}\Psi\paren{V_u;(V_w)_{w\in S\setminus\set{u}}}\middle|N_a=m} = m\,\E\bracket{\Psi\paren{V_{u_1};(V_w)_{w\in S\setminus\set{u_1}}}\middle|N_a=m}, \]
    where $u_1$ is a distinguished element of $S_a$.
    Since $m\P(N_a=m)=\lambda_a\P(N_a=m-1)$ for the Poisson distribution, summing over $m$ gives
    \[ \E\bracket{\sum_{u\in S_a}\Psi} = \lambda_a\sum_{m\geq1}\P(N_a=m-1)\,\E\bracket{\Psi\paren{V_{u_1};\cdots}\middle|N_a=m}, \]
    and the experiment conditioned on $N_a=m$ with one distinguished element is exactly the augmented experiment with $N_a=m-1$ ordinary elements plus the planted one.
    The other identities follow similarly, using $m(m-1)\P(N_a=m)=\lambda_a^2\P(N_a=m-2)$ and independence across classes.
\end{proof}
The next lemma computes the quadratic variation rate at a vertex in terms of the rates of its children.
Crucially, no terms coupling distinct children appear: by \cref{lemma:belief_martingale}, the beliefs of distinct children have zero cross quadratic covariation, since their observation processes have disjoint and thus independent driving Brownian motions.
\begin{lemma}\label{lemma:one_step}
    Let $v\notin R\cup\partial T$ be an unpinned vertex with $S_v$ its set of unpinned children, and fix $s\geq0$.
    Abbreviate $\bel=M_v(s)$ and $Y_u=M_u(s)$ for $u\in S_v$, and let $\gamma^v$ and $\gamma^u$ be as in \cref{lemma:belief_martingale}.
    Then, pathwise, for all $i,i'\in[q]$,
    \begin{equation}\label{eq:one_step_gamma}
        \gamma^v_{ii'}(s) = \sum_{u\in S_v}\sum_{j,j'=1}^q a_{ij}^u\, a_{i'j'}^u\, \gamma_{jj'}^u(s),
    \end{equation}
    where
    \[ a^u_{ij} = \frac{\partial \bel_i}{\partial Y_{uj}}=\chi_\beta\paren{Y_{uj}}\,\bel_i\paren{\bel_j-\delta_{ij}}. \]
    Consequently, for every $i\in[q]$,
    \begin{equation}\label{eq:ab_split}
        \gamma^v_{ii}(s) \leq 2\bel_i^2(1-\bel_i)^2\sum_{u\in S_v}\chi_\beta\paren{Y_{ui}}^2\gamma^u_{ii}(s) + 2\bel_i^2\sum_{u\in S_v}\bra b^{u,i},\gamma^u(s)\,b^{u,i}\ket,
    \end{equation}
    where $\bra\cdot,\cdot\ket$ denotes the usual dot product in $\R^q$ and
    \[ b^{u,i}_j = \chi_\beta\paren{Y_{uj}}\bel_j\1{j\neq i}. \]
\end{lemma}
\begin{proof}
    Applying the recursion from \cref{fact:soft_BP}\ref{item:soft_BP_recursion} to \cref{lemma:belief_martingale}\ref{item:belief_ito}, we have
    \begin{align*}
        \gamma^v_{ii'}(s)
        &= \sum_{w\in\partial T\cap T_v}\sum_{j=1}^q\paren{\frac{\partial \bel_i}{\partial W^w_j}(s)}\paren{\frac{\partial \bel_{i'}}{\partial W^w_j}(s)}
        \\ &= \sum_{w\in\partial T\cap T_v}\sum_{j=1}^q \paren{\sum_{u\in S_v}\sum_{j'=1}^q\frac{\partial \bel_i}{\partial Y_{uj'}}\frac{\partial Y_{uj'}}{\partial W^w_j}(s)}\paren{\sum_{u\in S_v}\sum_{j'=1}^q\frac{\partial \bel_{i'}}{\partial Y_{uj'}}\frac{\partial Y_{uj'}}{\partial W^w_j}(s)}.
    \end{align*}
    For a given $u\in S_v$, only the $w$ in $\partial T \cap T_u$ have nonzero $\frac{\partial Y_{uj'}}{\partial W_j^w}$, or conversely, for a given $w\in\partial T\cap T_v$, there is a unique $u\in S_v$ that can have nonzero $\frac{\partial Y_{uj'}}{\partial W_j^w}$.
    Thus,
    \begin{align*}
        \gamma^v_{ii'}(s)
        &= \sum_{u\in S_v}\sum_{w\in\partial T\cap T_u}\sum_{j=1}^q\paren{\sum_{j'=1}^q a_{ij'}^u\frac{\partial Y_{uj'}}{\partial W_j^w}(s)}\paren{\sum_{j'=1}^q a_{i'j'}^u\frac{\partial Y_{uj'}}{\partial W_j^w}(s)}
        \\ &= \sum_{u\in S_v}\sum_{j,j'=1}^qa_{ij}^u a_{i'j'}^u\gamma_{jj'}^u(s),
    \end{align*}
    where the formula for $a_{ij}^u$ is given by \cref{corollary:raw_gradient}.
    For \eqref{eq:ab_split}, write $a^u_{ij}=\bel_i\,v^{u,i}_j$ with
    \[ v^{u,i}=-\chi_\beta(Y_{ui})(1-\bel_i)\,\mbf e_i+b^{u,i}, \]
    so that the $i'=i$ case of \eqref{eq:one_step_gamma} reads 
    \[ \gamma^v_{ii}(s)=\bel_i^2\sum_{u\in S_v}\bra v^{u,i}, \gamma^u(s) v^{u,i}\ket. \]
    Since $\gamma^u(s)$ is positive semidefinite,
    \[ \bra v+w,\gamma^u(v+w)\ket\leq2\bra v,\gamma^uv\ket+2\bra w,\gamma^uw\ket, \]
    for arbitrary vectors $v$ and $w$, and applying this to $v^{u,i}$ yields \eqref{eq:ab_split}, where $\bra\mbf e_i,\gamma^u\mbf e_i\ket=\gamma^u_{ii}$.
\end{proof}
\subsubsection{Decomposing the potential}
Fix $\ell_0\leq d\leq\ell$ and $s\geq0$ for sufficiently large $\ell_0$ so that $x_+(\ell)\leq\frac{2}{ke^{-tD}}$ for all $\ell\geq \ell_0$, which exists by \cref{lemma:burnin_uniform}, and consider an unpinned vertex $u$ of subtree depth $d$ conditioned on $\set{x_u=1}$. Write $\E_1$ for the conditional expectation, $\bel=M_u(s)$ for its belief, $C_i$ for its number of pinned children of color $i$, and $\gamma=\gamma^u(s)$, and define
\begin{equation}\begin{aligned}\label{eq:potential_def}
    A_d(s) &= \E_1\bracket{\chi_\beta(\bel_1)^2\,\gamma_{11}(s)}, \\
    B_d(s) &= \E_1\bracket{\chi_\beta(\bel_2)^2\,\gamma_{22}(s)}, \\
    \mc P_d(s) &= A_d(s) + kB_d(s).
\end{aligned}\end{equation}
Now consider an unpinned vertex of subtree depth $d+1$, conditioned on its color being $1$, with unpinned children $w\in S=S(1)\cup\dots\cup S(q)$ carrying the pairs $(Y_w,\gamma^w)=(M_w(s),\gamma^w(s))$; recall $S(i)$ denotes the set of unpinned children of color $i$.
Conditionally on the counts $C_i$ of pinned children of each color and sizes $\abs{S(i)}$, the pairs $(Y_w,\gamma^w)_{w\in S}$ are independent, and for $w\in S(j)$ the pair has the law of the depth-$d$ pair $(\bel,\gamma)$ above with the colors $1$ and $j$ interchanged, which we denote $\zeta_d^{(j)}$ (with $\zeta_d^{(1)}=\zeta_d$).
Applying \eqref{eq:ab_split} at this vertex with $i=1,2$ gives
\begin{equation}\label{eq:P_expansion}
    \mc P_{d+1}(s) \leq 2\paren{\romIa+\romIb} + 2k\paren{\romIIa+\romIIb},
\end{equation}
where, with $b^{w,i}$ as in \cref{lemma:one_step},
\begin{equation}\label{eq:four_terms}
    \begin{aligned}
        \romIa &= \E_1\bracket{\chi_\beta(\bel_1)^2\bel_1^2(1-\bel_1)^2\sum_{w\in S}\chi_\beta(Y_{w1})^2\gamma^w_{11}}, \\
        \romIb &= \E_1\bracket{\chi_\beta(\bel_1)^2\bel_1^2\sum_{w\in S}\bra b^{w,1},\gamma^wb^{w,1}\ket}, \\
        \romIIa &= \E_1\bracket{\chi_\beta(\bel_2)^2\bel_2^2(1-\bel_2)^2\sum_{w\in S}\chi_\beta(Y_{w2})^2\gamma^w_{22}}, \\
        \romIIb &= \E_1\bracket{\chi_\beta(\bel_2)^2\bel_2^2\sum_{w\in S}\bra b^{w,2},\gamma^wb^{w,2}\ket}. 
    \end{aligned}
\end{equation}
We aim to show $\mc P_{d+1}\leq\frac12\mc P_d$.
Throughout the rest of the subsection we abbreviate
\[ \theta = ke^{-tD} = ke^{-D}\,e^{(1-t)D}, \]
noting $ke^{-D}\geq e^7$ as $D\leq\log k-7$.

By exchangeability of the colors $2,\dots,q$,
\[ \mc P_d(s) = \E_1\bracket{\sum_{i=1}^q\chi_\beta(\bel_i)^2\gamma_{ii}(s)}. \]
The following lemma bounds conditional expectations given the mark of one unpinned child, uniformly in the mark value, by reducing to the vertices of the simplex, where the child acts exactly as one additional pinned child.
\begin{lemma}\label{lemma:cavity}
    In the setting of \eqref{eq:P_expansion}, fix a child $w_*\in S$ and let $\bel^-$ denote the root belief computed with $w_*$ deleted.
    Pathwise, with $y=Y_{w_*}$, we have the following:
    \begin{enumerate}[label=(\alph*), ref=(\alph*)]
        \item\label{item:cavity_identity} $\bel_i=\paren{1-\paren{1-e^{-\beta}} y_i}\,R\,\bel^-_i$ for all $i$, where $R=\paren{1-\paren{1-e^{-\beta}}\sum_{j=1}^q\bel^-_jy_j}^{-1}\in[1,e^\beta]$, or equivalently $\chi_\beta(y_i)\bel_i=\paren{1-e^{-\beta}} R\bel^-_i$;
        \item\label{item:cavity_vertex} viewing $\bel_i$ as a function of $y\in\mc S_q$ with all else fixed, $\displaystyle\sup_{y\in\mc S_q}\bel_i(y)=\max_{m\in[q]}\bel_i(\mbf e_m)$, and
        \[ \bel_i(\mbf e_m)=\frac{e^{-\beta\1{m=i}}\bel^-_i}{1-\paren{1-e^{-\beta}} \bel^-_m} \qquad\text{so that}\qquad \sup_{y\in\mc S_q}\bel_i(y)\leq\frac{\bel^-_i}{1-\paren{1-e^{-\beta}}\max_{m\neq i}\bel^-_m}. \]
    \end{enumerate}
\end{lemma}
\begin{proof}
    \begin{enumerate}[label=(\alph*)]
        \item Writing $Z^-_j$ for the root numerators with $w_*$ deleted, the numerators with $w_*$ present are $(1-\paren{1-e^{-\beta}} y_j)Z^-_j$, so
        $\bel_i=\frac{\paren{1-\paren{1-e^{-\beta}} y_i}\bel^-_i}{1-\paren{1-e^{-\beta}}\sum_{j=1}^q \bel^-_j y_j}$, which is the claim; the bound $R\in[1,e^\beta]$ follows from $\sum_{j=1}^q \bel^-_j y_j\in[0,1]$.
    
        \item By \ref{item:cavity_identity}, $y\mapsto \bel_i(y)$ is a ratio of two affine functions of $y$ with positive denominator, so along any line segment $y(\tau)=(1-\tau)y^0+\tau y^1$ it has the form $\tau\mapsto\frac{a+b\tau}{c+d\tau}$ with positive denominator, whose derivative $\frac{bc-ad}{(c+d\tau)^2}$ has constant sign; hence $\bel_i(y)$ is monotone along every segment and its supremum over the simplex is attained at a vertex.
        At $y=\mbf e_m$ the formula follows from \ref{item:cavity_identity}, and for $m=i$ we use $e^{-\beta}\leq1-\paren{1-e^{-\beta}} \bel^-_i$. \qedhere
    \end{enumerate}
\end{proof}
Recall that \cref{lemma:burnin_uniform} and \cref{remark:s_monotonicity} show that uniformly in $s\geq0$ and $\ell_0\leq d\leq\ell$, we have $\E_1\bracket{\bel_1}\leq\frac2\theta=\frac{2}{ke^{-tD}}$ for all $k\geq k_0$ with $k_0$ absolute and sufficiently large $\ell_0$, and $\E_1\bracket{\bel_2}\leq\frac1k$ by exchangeability of the colors $2,\dots,q$.
Our contraction argument $\mc P_{d+1}\leq\frac12\mc P_d$ will require bounds on the second moments and freezing probabilities of the belief.
Remarkably, these all follow from this first moment bound, via the following exchange identity.
\begin{lemma}\label{lemma:planted_exchange}
    Fix $s\in[0,\infty]$ and a vertex $u$ of subtree depth $d$. Write $\bel=M_u(s)$ and $\E_1=\E[\,\cdot\,|x_u=1]$.
    For every $j\in[q]$ and every bounded measurable $h\colon[0,1]\to\R$,
    \[ \E_1\bracket{\bel_j\,h(\bel_j)} = \E_1\bracket{\bel_j\,h(\bel_1)}. \]
\end{lemma}
\begin{proof}
    Write $\E$ for the unconditioned expectation, so that $\E_1[\,\cdot\,]=q\,\E[\1{x_u=1}\,\cdot\,]$.
    Since $\bel_i=\P(x_u=i\,|\,\mc F)$ for $\mc F=\mc H_s^u$, the tower property gives, for any bounded $\mc F$-measurable $V$,
    $\E\bracket{\1{x_u=i}V}=\E\bracket{\bel_iV}$.
    Hence
    \[ \E_1\bracket{\bel_jh(\bel_j)} = q\,\E\bracket{\bel_1\bel_jh(\bel_j)}
    \qquad\text{and}\qquad
    \E_1\bracket{\bel_jh(\bel_1)} = q\,\E\bracket{\bel_1\bel_jh(\bel_1)}, \]
    and the two right-hand sides are equal via exchangeability of $\bel_1$ and $\bel_j$.
\end{proof}
\begin{corollary}\label{corollary:moment_inputs}
    For $k\geq k_0$, uniformly in $s\in[0,\infty]$ and $\ell_0\leq d\leq\ell$, with $\bel$ the depth-$d$ belief:
    \begin{enumerate}[label=(\alph*), ref=(\alph*)]
        \item\label{item:mi_second} we have 
        \[ \sum_{j=2}^q\E_1\bracket{\bel_j^2} = \E_1\bracket{\bel_1(1-\bel_1)} \leq \frac2\theta, \]
        and by exchangeability, for every $2\leq j \leq q$,
        \[ \E_1\bracket{\bel_j^2}\leq\frac2{k\theta}; \]
        \item\label{item:mi_freeze} for every $\delta\in(0,1]$ and every $2\leq j \leq q$,
        \[ \P_1\paren{\bel_j>\delta}\leq\frac2{\delta^2k\theta}, \]
        and so, by a union bound,
        \[ \rho_\delta:=\P_1\paren{\max_{j\geq2}\bel_j>\delta}\leq\frac2{\delta^2\theta}; \]
        \item\label{item:mi_planted_tail} $\displaystyle \P_1\paren{\bel_1>\delta}\leq\frac2{\delta\theta}$ and $\E_1\bracket{\bel_1^2}\leq\frac2\theta$.
    \end{enumerate}
\end{corollary}
\begin{proof}
    \begin{enumerate}[label=(\alph*)]
        \item \cref{lemma:planted_exchange} with $h(x)=x$ gives $\E_1[\bel_j^2]=\E_1[\bel_j\bel_1]$; summing over $j\geq2$ yields the identity, with the inequality simply following from $1-\bel_1\leq1$; the per-color bound follows from exchangeability of the colors $2,\dots,q$.
        \item Markov's inequality yields $\P_1(\bel_j>\delta)\leq\delta^{-2}\E_1[\bel_j^2]$. Now apply \ref{item:mi_second}.
        \item This immediately follows from Markov's inequality and $\E_1[\bel_1^2]\leq\E_1[\bel_1]\leq\frac2\theta$. \qedhere
    \end{enumerate}
\end{proof}
The following lemma uses \cref{lemma:cavity,corollary:moment_inputs} to uniformly bound the second moments of the beliefs given a fixed belief $Y_{w_*}=y$ of an unpinned child.
Recalling our notation of $\E^{+a}$ from \cref{lemma:mecke}, conditioned on a fixed value $Y_{w_*}=y$, it does not matter which distribution the planted vertex came from, and so for simplicity and to not have to declare which color class the planted vertex came from, we simply write $\E^+_1$ in the following lemma for the planted setup of \cref{lemma:mecke}, as usual conditioning the root to have color 1.
\begin{lemma}\label{lemma:conditional_moments}
    Let $k\geq k_0$.
    In the planted experiment at the depth-$(d+1)$ root, with $\ell_0\leq d\leq\ell-1$, define for $y\in\mc S_q$
    \[ \varphi_1(y)=\E^+_1\bracket{\bel_1^2\,\middle|\,Y_{w_*}=y} \qquad\text{and}\qquad
    \varphi_2(y)=\E^+_1\bracket{\bel_2^2\,\middle|\,Y_{w_*}=y}, \]
    which do not depend on the class of the plant, and let $\rho=\P_1\paren{\max_{j\geq2}\bel_j>\frac12}$ for the unplanted depth-$(d+1)$ root.
    Then, uniformly in $s\in[0,\infty]$, $d$, and $y$,
    \[ \rho\leq\frac8\theta, \qquad
    \varphi_1(y)\leq\frac{16}\theta, \qquad\text{and}\qquad
    \varphi_2(y)\leq\frac{20}{k\theta}. \]
\end{lemma}
\begin{proof}
    The bound on $\rho$ is \cref{corollary:moment_inputs}\ref{item:mi_freeze} with $\delta=\frac12$, at depth $d+1$.
 
    By \cref{lemma:cavity}\ref{item:cavity_vertex}, pathwise
    \[ \sup_{y}\bel_1(y)\leq \frac{\bel^-_1}{1-\paren{1-e^{-\beta}} M} \]
    with $M=\max_{j\geq2}\bel^-_j$, where $\bel^-$ is the belief with the plant deleted, whose law is that of the unplanted depth-$(d+1)$ root belief, independent of the plant's mark $Y_{w_*}$.
    Then
    \[ \varphi_1(y) \leq \E_1\bracket{\frac{(\bel^-_1)^2}{\paren{1-\paren{1-e^{-\beta}} M}^2}\wedge1} \leq 4\E_1\bracket{(\bel^-_1)^2}+\P_1\paren{M>\tfrac12} \leq \frac8\theta+\frac8\theta, \]
    where the last step follows from \cref{corollary:moment_inputs}.
 
    Similarly, 
    \[ \sup_y \bel_2(y) \leq \frac{\bel^-_2}{1-\paren{1-e^{-\beta}} M'} \]
    with $M'=\max_{j\neq2}\bel^-_j$, so
    \[ \varphi_2(y) \leq \E_1\bracket{\paren{\frac{(\bel^-_2)^2}{(1-\paren{1-e^{-\beta}} M')^2}\wedge\frac{\bel^-_2}{1-M'}}}, \]
    where the second term uses $(\bel_2(y))^2\leq \bel_2(y)$.
    Let $m^*=\argmax_{j\neq 2}\bel^-_j$, so that $M'=\bel^-_{m^*}$; we will only use $m^*$ when $M'>\frac12$, in which case $m^*$ is uniquely defined.
    On $\set{M'\leq\frac12}$, the integrand is at most $4(\bel^-_2)^2$, contributing at most $\frac{8}{k\theta}$ by \cref{corollary:moment_inputs}\ref{item:mi_second}.
    For $\set{M'>\frac12}\cap\set{m^*=1}$, by exchangeability of the colors $2,\dots,q$, we bound
    \[ \E_1\bracket{\frac{\bel^-_2}{1-\bel^-_1}\1{\bel^-_1>\tfrac12}} = \frac1k\E_1\bracket{\frac{\displaystyle\sum_{j=2}^q \bel^-_j}{1-\bel^-_1}\1{\bel^-_1>\tfrac12}} \leq \frac{\P_1\paren{\bel^-_1>\frac12}}k \leq \frac4{k\theta},  \]
    by \cref{corollary:moment_inputs}\ref{item:mi_planted_tail}.
    On $\set{M'>\frac12}\cap\set{m^*=m}$ for $m\geq3$, by exchangeability of the colors $[q]\setminus\set{1,m}$,
    \[ \E_1\bracket{\frac{\bel^-_2}{1-\bel^-_m}\1{\bel^-_m>\tfrac12}} \leq \frac1{k-1}\E_1\bracket{\frac{\displaystyle\sum_{j\not\in\set{1,m}}\bel^-_j}{1-\bel^-_m}\1{\bel^-_m>\tfrac12}} \leq \frac{\P_1\paren{\bel^-_m>\frac12}}{k-1} \leq \frac{8}{(k-1)k\theta}, \]
    and summing over $m\geq3$ gives $\frac{8}{k\theta}$.
    Collecting terms gives $\varphi_2\leq\frac{8+4+8}{k\theta}$.
\end{proof}
\subsubsection{Bounding the potential}
We now bound the a-terms of \eqref{eq:four_terms}.
\begin{proposition}\label{proposition:a_terms}
    Let $k\geq k_0$ be sufficiently large and set $\Phi_1=\frac{16}\theta$ and $\Phi_2=\frac{20}{k\theta}$.
    Then, for all $\ell_0\leq d\leq\ell-1$ and $s\geq0$,
    \[ 2\,\romIa+2k\,\romIIa \leq 2(1-t)D\paren{e^{-\beta}\Phi_1+k\Phi_2}A_d(s) + 4k(1-t)D\paren{\Phi_1+k\Phi_2}B_d(s). \]
\end{proposition}
\begin{proof}
    Recall from \cref{corollary:raw_gradient} that $\chi_\beta(x)(1-x)=g_\beta(x)\leq 1-e^{-\beta}\leq1$, so
    \[ \romIa\leq\E_1\bracket{\bel_1^2\sum_{w\in S}\chi_\beta(Y_{w1})^2\gamma^w_{11}} \qquad\text{and}\qquad
    \romIIa\leq\E_1\bracket{\bel_2^2\sum_{w\in S}\chi_\beta(Y_{w2})^2\gamma^w_{22}}. \]
    Applying \cref{lemma:mecke}, which applies to not necessarily bounded nonnegative measurable $\Psi$ by monotone convergence, with classes $S(1),\dots,S(q)$ of intensities $\lambda_1=(1-t)e^{-\beta}D$ and $\lambda_j=(1-t)D$ for $j\geq2$, gives
    \[ \romIa \leq \sum_{j=1}^q\lambda_j\,\E^{+j}\bracket{\bel_1^2\,\chi_\beta(Y_{w_*1})^2\gamma^{w_*}_{11}} \qquad\text{and}\qquad \romIIa \leq \sum_{j=1}^q \lambda_j \E^{+j}\bracket{\bel_2^2\chi_\beta(Y_{w_*2})^2\gamma_{22}^{w_*}}. \]
    By the tower property,
    \[ \E^{+j}\bracket{\bel_1^2\,\chi_\beta(Y_{w_*1})^2\gamma^{w_*}_{11}} = \E_{(Y,\Gamma)\sim\zeta_d^{(j)}}\bracket{\varphi_1(Y)\,\chi_\beta(Y_1)^2\,\Gamma_{11}} \leq \Phi_1\,\E_{(Y,\Gamma)\sim\zeta_d^{(j)}}\bracket{\chi_\beta(Y_1)^2\,\Gamma_{11}}. \]
    Undoing the swap, for $j\geq2$ the last expectation equals $\E_1\bracket{\chi_\beta(\bel_j)^2\gamma_{jj}}$ at depth $d$, which by relabeling the colors $2,\dots,q$ is the same for every $j\geq2$ and equals $B_d(s)$ from \eqref{eq:potential_def}.
    The case $j=1$ simply yields $A_d(s)$.
    Hence,
    \[ \romIa \leq (1-t)e^{-\beta}D\,\Phi_1A_d(s) + 2k(1-t)D\,\Phi_1B_d(s). \]
    For \romIIa, the same argument applies with $\varphi_2$ in place of $\varphi_1$ and the coordinate $2$ in place of $1$: the class $j=2$ produces $\E_1\bracket{\chi_\beta(\bel_1)^2\gamma_{11}}=A_d(s)$, while the classes $j\notin\set2$ fix the coordinate $2$ and produce $\E_1\bracket{\chi_\beta(\bel_2)^2\gamma_{22}}\leq2B_d$ each, so
    \[ \romIIa \leq (1-t)D\,\Phi_2A_d(s) + 2k(1-t)D\,\Phi_2B_d(s). \qedhere \]
\end{proof}
Now we handle the b-terms via a similar approach.
It will be useful for us to define the notation $s_j^{(i)}=\frac{\bel_j}{1-\bel_i}$ for $j\neq i$, so that $\sum_{j\neq i}s_j^{(i)}=1$.
We note that $s^{(i)}$ obeys the same conditional expectation structure as the beliefs $\bel_i$: in the setting of \cref{lemma:cavity}, denote $s^{(i)-}_j = \frac{\bel^-_j}{1-\bel^-_i}$, where $\bel^-$ is the root belief with plant $w_*$ deleted, and let $Y_{w_*}=y$.
Then, viewing $s^{(i)}$ as a function of $y\in\mc S_q$ with all else fixed, by \cref{lemma:cavity}\ref{item:cavity_identity}
\begin{equation}\label{eq:share_cavity}
    \begin{aligned}
        s^{(i)}_j(y)
        &= \frac{\paren{1-\paren{1-e^{-\beta}}y_j}R\bel_j^-}{1-\paren{1-\paren{1-e^{-\beta}}y_i}R\bel_i^-}
        \\ &= \frac{\paren{1-\paren{1-e^{-\beta}}y_j}\bel_j^-}{1-\paren{1-e^{-\beta}}\sum_{m=1}^q \bel_m^- y_m -\paren{1-\paren{1-e^{-\beta}}y_i}\bel_i^-}
        \\ &= \frac{\paren{1-\paren{1-e^{-\beta}}y_j}\bel_j^-}{1-\bel_i^- - \paren{1-e^{-\beta}}\sum_{m\neq i} \bel_m^- y_m}
        \\ &= \frac{(1-\paren{1-e^{-\beta}} y_j)\,s^{(i)-}_j}{1-\paren{1-e^{-\beta}}\sum_{m\neq i}s^{(i)-}_my_m}.
    \end{aligned}
\end{equation}
Then the same proof as that of \cref{lemma:cavity}\ref{item:cavity_vertex} shows that the supremum over $y\in\mc S_q$ is attained at a vertex. Letting $T^{(i,j)}=\max_{m\in[q]\setminus\set{i,j}}s_m^{(i)-}$, we have
\begin{equation}\label{eq:share_vertex}
    \sup_{y\in\mc S_q}s^{(i)}_j(y) \leq 1\wedge\frac{s^{(i)-}_j}{1-\paren{1-e^{-\beta}} T^{(i,j)}};
\end{equation}
the second term arises from the case $y=\mbf e_m$ for $m\in[q]\setminus\set{i,j}$, whereas for $y=\mbf e_j$ we get
\[ s_j^{(i)}(\mbf e_j) = \frac{e^{-\beta}s_j^{(i)-}}{1-\paren{1-e^{-\beta}}s_j^{(i)-}} \leq s_j^{(i)-} \leq \frac{s_j^{(i)-}}{1-\paren{1-e^{-\beta}}T^{(i,j)}}, \]
and for $y=\mbf e_i$ we simply have
\[ s_j^{(i)}(\mbf e_i) = s_j^{(i)-} \leq \frac{s_j^{(i)-}}{1-\paren{1-e^{-\beta}}T^{(i,j)}}. \]
Note also that at most one $m$ can have $s^{(i)-}_m>\frac12$, and that $\bel^-_m>\frac12$ implies $s^{(i)-}_m>\frac12$, as $s^{(i)-}_m\geq \bel^-_m$.

Thus equipped, we bound the b-terms.
The proof is structurally similar to that of \cref{proposition:a_terms}.
\begin{proposition}\label{proposition:b_terms}
    Let $k\geq k_0$ be sufficiently large.
    With $\Psi = \frac{100}{k\theta}$,
    for all $\ell_0\leq d\leq\ell-1$ and $s\geq0$,
    \[ 2\,\romIb+2k\,\romIIb \leq 3k(1-t)D\,\Psi\,A_d(s)+6k^2(1-t)D\,\Psi\,B_d(s). \]
\end{proposition}
\begin{proof}
    Recall our notation $b_j^{w,i}=\chi_\beta(Y_{wj})\bel_j\1{j\neq i}$.
    For any positive semidefinite $\Gamma$, the triangle inequality and then Cauchy--Schwarz give
    \begin{align*}
        \bra b^{w,i},\Gamma b^{w,i}\ket
        &= \norm{\Gamma^{1/2}b^{w,i}}^2
        \\ &= \norm{\sum_{j\neq i}\sqrt{\bel_j}\cdot\sqrt{\bel_j}\,\chi_\beta(Y_{wj})\Gamma^{1/2}\mbf e_j}^2
        \\ &\leq \paren{\sum_{j\neq i}\sqrt{\bel_j}\norm{\sqrt{\bel_j}\,\chi_\beta(Y_{wj})\Gamma^{1/2}\mbf e_j}}^2
        \\ &\leq \paren{\sum_{j\neq i} \bel_j} \sum_{j\neq i} \bel_j\,\chi_\beta(Y_{wj})^2\,\mbf e_j^{\mathsf T}\Gamma \mbf e_j
        \\ &= (1-\bel_i)^2\sum_{j\neq i}s^{(i)}_j\,\chi_\beta(Y_{wj})^2\,\Gamma_{jj}.
    \end{align*}
    Pulling the $(1-\bel_i)^2$ factor out, the coefficients in \eqref{eq:four_terms} for the b-terms become 
    \[ \chi_\beta(\bel_i)^2\bel_i^2(1-\bel_i)^2=g_\beta(\bel_i)^2\bel_i^2\leq \bel_i^2. \]
    Hence,
    \[ \romIb \leq \E_1\bracket{\bel_1^2\sum_{w\in S}\sum_{j=2}^q s_j^{(1)}\,\chi_\beta(Y_{wj})^2\gamma^w_{jj}}, \qquad
    \romIIb \leq \E_1\bracket{\bel_2^2\sum_{w\in S}\sum_{j\neq2}s^{(2)}_j\,\chi_\beta(Y_{wj})^2\gamma^w_{jj}}. \]

    As in the proof of \cref{proposition:a_terms}, letting
    \[ \psi_j^{(1)}(y) = \E^+_1\bracket{\bel_1^2\,s_j^{(1)}\,\middle|\, Y_{w_*}=y}\qquad\text{and}\qquad \psi_j^{(2)}(y) = \E^+_1\bracket{\bel_2^2\,s_j^{(2)}\,\middle|\,Y_{w_*}=y}, \]
    \cref{lemma:mecke} and conditioning on the plant's mark give
    \[ \romIb \leq \sum_{j_0=1}^q\lambda_{j_0}\sum_{j\geq2}\E_{(Y,\Gamma)\sim\zeta_d^{(j_0)}}\bracket{\psi_j^{(1)}(Y)\,\chi_\beta(Y_j)^2\,\Gamma_{jj}} \]
    and
    \[ \romIIb \leq \sum_{j_0=1}^q\lambda_{j_0}\sum_{j\neq 2}\E_{(Y,\Gamma)\sim\zeta_d^{(j_0)}}\bracket{\psi_j^{(2)}(Y)\,\chi_\beta(Y_j)^2\,\Gamma_{jj}}. \]
    
    Most of the remaining proof is dedicated to proving that, uniformly in $y\in\mc S_q$, $s\geq0$, and $d$,
    \begin{equation}\label{eq:psi_bounds}
        \sup_y\psi^{(1)}_j(y)\leq\frac{40}{k\theta} \quad\text{for }j\geq2, \qquad
        \sup_y\psi^{(2)}_j(y)\leq\frac{100}{k^2\theta} \quad\text{for }j\geq3, \quad\text{and}\quad
        \sup_y\psi^{(2)}_1(y)\leq\frac{20}{k\theta}.
    \end{equation}
    However, we first demonstrate that \eqref{eq:psi_bounds} implies the result.
    
    As in \cref{proposition:a_terms}, for a class $j_0$ and a coordinate $j$, undoing the swap yields
    \[ \E_{(Y,\Gamma)\sim\zeta_d^{(j_0)}}\bracket{\chi_\beta(Y_j)^2\Gamma_{jj}} = \E_1\bracket{\chi_\beta(\bel_{\sigma_{j_0}(j)})^2\gamma_{\sigma_{j_0}(j)\sigma_{j_0}(j)}} \]
    at depth $d$, where $\sigma_{j_0}$ transposes $1$ and $j_0$; this equals $A_d(s)$ if $j=j_0$, and $B_d(s)$ otherwise, by \eqref{eq:potential_def}.
    Then
    \begin{align*}
        \romIb
        &\leq k(1-t)D\,\frac{2\Psi}{5} A_d(s) + \paren{k(k-1)+ke^{-\beta}}(1-t)D\,\frac{2\Psi}{5} B_d(s)
        \\ &\leq k(1-t)D\,\frac{2\Psi}{5} A_d(s) + k^2(1-t)D\,\frac{2\Psi}{5} B_d(s)
    \end{align*}
    and
    \begin{align*}
        k\,\romIIb
        &\leq k\bracket{(k-1)(1-t)D\,\frac\Psi k+(1-t)e^{-\beta}D\,\frac\Psi5}A_d(s)
        \\ &\quad + k\bracket{k^2(1-t)D\,\frac{\Psi}k+k(1-t)D\,\frac\Psi5}\cdot2B_d(s)
        \\ &\leq \frac{11}{10} k(1-t)D\,\Psi A_d(s)+\frac{12}{5}k^2(1-t)D\,\Psi B_d(s)
    \end{align*}
    for sufficiently large $k\geq k_0$, recalling $\beta\geq2\log\log k$.
    Doubling and summing yields the result.

    Lastly, we prove \eqref{eq:psi_bounds}.
    We bound each conditional expectation by its pathwise supremum over the mark value.
    By \cref{lemma:cavity}\ref{item:cavity_vertex} and \eqref{eq:share_vertex},
    \[ \sup_y \bel_i(y)\leq U_i:=1\wedge\frac{\bel^-_i}{1-\paren{1-e^{-\beta}} M^{(i)}} \]
    and
    \[ \sup_ys^{(i)}_j(y)\leq V^{(i)}_j:=1\wedge\frac{s^{(i)-}_j}{1-\paren{1-e^{-\beta}} T^{(i,j)}}, \]
    with $M^{(i)}=\max_{m\neq i}\bel^-_m$ and $T^{(i,j)}=\max_{m\not\in\set{i,j}}s^{(i)-}_m$.
    Since $\bel^-$ is computed with the plant removed, it has the same distribution as the unplanted belief at depth $d+1$, and so \cref{corollary:moment_inputs} holds.
    By exchangeability of $\bel_2^-,\bel_3^-,\dots,\bel_q^-$ given $\bel_1^-$,
    \begin{equation}\label{eq:b_x1sj1}
        \E_1\bracket{\bel^-_1s^{(1)-}_j}=\frac1k\E_1[\bel^-_1]\leq\frac2{k\theta}
    \end{equation}
    for $j\geq2$.
    Similarly,
    \begin{equation}\label{eq:b_s21_tail}
        \E_1\bracket{s^{(1)-}_2\1{\bel^-_1>\frac12}}\leq\frac1k\,\P_1\paren{\bel^-_1>\frac12}\leq\frac4{k\theta},
    \end{equation}
    where the second inequality is from \cref{corollary:moment_inputs}\ref{item:mi_planted_tail}.
    Also recall our observation that at most one $j\neq i$ has $s_j^{(i)-}>\frac12$, where $\bel^-_j>\frac12$ forces $s^{(i)-}_j>\frac12$.

    We first bound $\psi_j^{(1)}$ for $j\geq2$.
    Note that $\bel_1^2s_j^{(1)}\leq \bel_1s_j^{(1)}\leq U_1V^{(1)}_j$.
    Similar to our proof of \cref{lemma:conditional_moments}, decompose on the disjoint events $G=\set{\max_{m\geq2}s^{(1)-}_m\leq\frac12}$ and, on its complement, the unique $m^*\geq2$ with $s^{(1)-}_{m^*}>\frac12$; further define $E=\set{\max_{m\geq2}\bel^-_m\leq\frac12}\supseteq G$, outside of which the unique $m$ with $\bel_m^->\frac12$ must be $m^*$.
    On $G\subseteq E$, we have $U_1V_j^{(1)}\leq4\bel^-_1s^{(1)-}_j$, and so the event $G$ contributes at most $\frac8{k\theta}$ to $\psi_j^{(1)}$ by \eqref{eq:b_x1sj1}.
    On $G^c\cap E \cap \set{m^*=j}$, we have $T^{(1,j)}<\frac12$ so
    \[ U_1V_j^{(1)}\leq4\bel^-_1s^{(1)-}_j. \]
    As we are using the same bound as we did on the event $G$, we can combine these two cases and bound them together by $\frac8{k\theta}$ by \eqref{eq:b_x1sj1}.
    On $E^c\cap\set{m^*=j}$, we bound $U_1V_j^{(1)}\leq1$ to yield a contribution of at most $\P_1(\bel^-_j>\frac12)\leq\frac8{k\theta}$ by \cref{corollary:moment_inputs}\ref{item:mi_freeze}.
    Lastly, the remaining event is $\set{m^*\neq j}\cap G^c$.
    Then $V_j^{(1)}\leq \frac{s^{(1)-}_j}{1-s^{(1)-}_{m^*}}$, and by conditioning on $m^*$ and then exchangeability of the colors $\set{2,\dots,q}\setminus\set{m^*}$,
    \[ \E_1\bracket{\bel^-_1\,\frac{s^{(1)-}_j}{1-s^{(1)-}_{m^*}}\,\1{s^{(1)-}_{m^*}>\tfrac12}} \leq \frac{\displaystyle\E_1\bracket{\bel^-_1\1{s^{(1)-}_{m^*}>\frac12}}}{k-1} \]
    and
    \[ \E_1\bracket{\frac{s^{(1)-}_j}{1-s^{(1)-}_{m^*}}\,\1{\bel^-_{m^*}>\tfrac12}} \leq \frac{\P_1\paren{\bel^-_{m^*}>\frac12}}{k-1}. \]
    On $G^c\cap E\cap\set{m^*\neq j}$, we have $U_1V_j^{(1)}\leq 2\bel_1^-V_j^{(1)}$, and using the first bound controls its contribution by $\frac{2\E_1[\bel_1^-]}{k-1}\leq\frac{8}{k\theta}$ for $k\geq k_0\geq2$.
    On $E^c\cap\set{m^*\neq j}$, we have $U_1V_j^{(1)}\leq V_j^{(1)}$, and the second bound controls its contribution by at most $\frac{16}{k\theta}$, recalling $\P_1(\bel_{m^*}^->\frac12)\leq\frac8\theta$ by \cref{corollary:moment_inputs}\ref{item:mi_freeze}.
    In total, $\psi_j^{(1)}\leq\frac{40}{k\theta}$.

    Next, we bound $\psi^{(2)}_j$ for $j\geq3$.
    Note that $\bel_2^2s^{(2)}_j\leq U_2^2\,V^{(2)}_j$.
    Similar to before, decompose on the disjoint events $G=\set{\max_{m\neq2}s^{(2)-}_m\leq\frac12}$ and, on its complement, the unique $m^*\neq2$ with $s^{(2)-}_{m^*}>\frac12$; further define $E=\set{M^{(2)}\leq\frac12}\supseteq G$.
    On $G\subseteq E$, we have $U_2^2V_j^{(2)}\leq 8(\bel_2^-)^2s_j^{(2)-}$, where exchangeability of the colors $3,\dots,q$ bounds this contribution by
    \[ 8\E_1[(\bel_2^-)^2s_j^{(2)-}] \leq \frac{8}{k-2}\E_1[(\bel_2^-)^2] \leq \frac{20}{k^2\theta} \]
    for sufficiently large $k\geq k_0$ by \cref{corollary:moment_inputs}\ref{item:mi_second}.
    On $G^c\cap\set{m^*=1}$, we have $V_j^{(2)}\leq \frac{s_j^{(2)-}}{1-s_1^{(2)-}}$, and exchangeability of the colors $3,\dots,q$ bounds this contribution by
    \[ \E_1\bracket{U_2^2\frac{s_j^{(2)-}}{1-s_1^{(2)-}}\1{s_1^{(2)-}>\frac12}}=\frac{1}{k-1}\E_1\bracket{U_2^2\1{s_1^{(2)-}>\frac12}}. \]
    On $G^c\cap E\cap\set{m^*=1}$, we can further bound $U_2^2\leq 4(\bel_2^-)^2$, so by \cref{corollary:moment_inputs}\ref{item:mi_second} we can again bound this contribution by $\frac{10}{k^2\theta}$ for sufficiently large $k\geq k_0$.
    On $E^c\cap\set{m^*=1}$, we bound
    \[ U_2^2 \leq U_2 \leq \frac{\bel_2^-}{1-\bel_1^-} = s_2^{(1)-}, \]
    and so the contribution of this event to $\psi_j^{(2)}$ can be bounded by
    \[ \frac{1}{k-2}\E_1\bracket{s_2^{(1)-}\1{\bel_1^->\frac12}} \leq \frac{5}{k^2\theta} \]
    for sufficiently large $k\geq k_0$ by \eqref{eq:b_s21_tail}.
    
    We have accumulated $\frac{35}{k^2\theta}$ so far, and the remaining event is $G^c\cap\set{m^*\geq3}$.
    On $G^c\cap E\cap\set{m^*\geq3,m^*\neq j}$, bounding $U_2\leq 2\bel_2^-$ and $V_j^{(2)}\leq\frac{s_j^{(2)-}}{1-s_{m^*}^{(2)-}}$, by conditioning on $m^*$ and then exchangeability of the colors $\set{3,\dots,q}\setminus\set{m^*}$ to remove the $V_j^{(2)}$ bound, the contribution of this event can be bounded by
    \[ \frac{4}{k-2}\E_1\bracket{(\bel_2^-)^2} \leq \frac{10}{k^2\theta}. \]
    Similarly, on $E^c\cap\set{m^*\geq3,m^*\neq j}$, we bound $U_2^2\leq U_2 \leq \frac{\bel_2^-}{1-\bel_{m^*}^-}$ and apply the same exchangeability symmetrization over $\set{3,\dots,q}\setminus\set{m^*}$ to bound the contribution of this event by
    \[ \frac{1}{k-2}\E_1\bracket{\frac{\bel_2^-}{1-\bel_{m^*}^-}\1{\bel_{m^*}^->\frac12}} \leq \frac{1}{(k-2)(k-1)}\P_1\paren{\bel_{m^*}^->\frac12} \leq \frac{10}{k^2\theta} \]
    for sufficiently large $k\geq k_0$, where the first inequality follows from another exchangeability symmetrization to symmetrize the numerator $\bel_2^-$'s color 2 across $\set{2,\dots,q}\setminus\set{m^*}$, and the second inequality follows from \cref{corollary:moment_inputs}\ref{item:mi_freeze}.
    Lastly, the remaining event is $G^c\cap\set{m^*=j}$.
    We bound $V_j^{(2)}\leq1$ in this case and $\1{s_j^{(2)-}>\frac12}\leq 2s_j^{(2)-}$.
    On $G^c\cap E \cap\set{m^*=j}$, so that we can bound $U_2\leq 2\bel_2^-$, we bound the contribution by
    \[ 8\E_1\bracket{(\bel_2^-)^2s_j^{(2)-}} \leq \frac{8}{k-2}\E_1\bracket{(\bel_2^-)^2} \leq \frac{20}{k^2\theta} \]
    for sufficiently large $k\geq k_0$, where the first inequality symmetrizes $j$ over $\set{3,\dots,q}$ and the second is from \cref{corollary:moment_inputs}\ref{item:mi_second}.
    Lastly, on $E^c\cap\set{m^*=j}$, we bound $U_2^2\leq U_2 \leq \frac{\bel_2^-}{1-\bel_j^-}$, to bound the contribution by
    \[ \E_1\bracket{\frac{\bel_2^-}{1-\bel_j^-}\1{\bel_j^->\frac12}} \leq \frac{\P_1\paren{\bel_j^->\frac12}}{k-1} \leq \frac{10}{k^2\theta} \]
    for sufficiently large $k\geq k_0$, where the first inequality symmetrizes the color 2 across $\set{2,\dots,q}\setminus\set{j}$, and the second follows from \cref{corollary:moment_inputs}\ref{item:mi_freeze}.
    In total, $\psi_j^{(2)}\leq\frac{85}{k^2\theta}$.
    
    Lastly, since $s_1^{(2)}\leq1$, \cref{lemma:conditional_moments} immediately gives
    \[ \psi_1^{(2)}(y)\leq\varphi_2(y)\leq\frac{20}{k\theta}. \qedhere \]
\end{proof}
\subsubsection{Contraction and the proof of \cref{theorem:Potts_nonreconstruction}}
We now combine the a-term and b-term bounds from \cref{proposition:a_terms,proposition:b_terms} to yield the following contraction result.
\begin{theorem}\label{theorem:contraction}
    Let $k_0$ and $\ell_0$ be sufficiently large, with $k_0$ absolute.
    Then $\mc P_{d+1}(s)\leq\frac12\,\mc P_d(s)$ for all $k\geq k_0$, $0<D\leq\log k-7$, $t\in[0,1]$, $\ell_0\leq d\leq\ell-1$, and $s\geq0$.
\end{theorem}
\begin{proof}
    Let $\Phi_1=\frac{16}{\theta}$, $k\Phi_2=\frac{20}{\theta}$, and $k\Psi=\frac{100}{\theta}$.
    By \eqref{eq:P_expansion} and \cref{proposition:a_terms,proposition:b_terms},
    \begin{align*}
        \mc P_{d+1} &\leq \bracket{2(1-t)D\paren{e^{-\beta}\Phi_1+k\Phi_2}+3(1-t)Dk\Psi}A_d
        \\ &\quad + \bracket{4(1-t)D\paren{\Phi_1+k\Phi_2}+6(1-t)Dk\Psi}\cdot kB_d,
    \end{align*}
    and the two brackets are at most $500(1-t)D/\theta$ and $744(1-t)D/\theta$ respectively.
    It suffices to show that
    \[ 1488(1-t)D \leq \theta = ke^{-D}\,e^{(1-t)D}. \]
    Using $ex\leq e^x$ and $ke^{-D}\geq e^7\geq\frac{1488}e$, we have
    \[ 1488(1-t)D \leq \frac{1488}e\,e^{(1-t)D} \leq ke^{-D}\,e^{(1-t)D}. \qedhere \]
\end{proof}
This lets us complete the proof of \cref{theorem:Potts_nonreconstruction}.
\begin{proof}[Proof of \cref{theorem:Potts_nonreconstruction}]
    Fix $s\geq0$.
    Since $\chi_\beta\geq \paren{1-e^{-\beta}}$ (see \cref{corollary:raw_gradient}), by \eqref{eq:potential_def} and exchangeability at the depth-$\ell$ root $r$,
    \begin{align*}
        \sum_{i=1}^q\E_1\bracket{\gamma^r_{ii}(s)}
        &= \E_1\bracket{\gamma_{11}^r(s)} + k\,\E_1\bracket{\gamma_{22}^r(s)}
        \\ &\leq \frac{1}{\paren{1-e^{-\beta}}^2}\,\mc P_\ell(s)
        \\ &\leq 4\,\mc P_\ell(s).
    \end{align*}
    Then \cref{theorem:contraction} gives $\mc P_\ell(s)\leq2^{-(\ell-\ell_0)}\mc P_{\ell_0}(s)$.
    Since $\chi_\beta\leq \paren{1-e^{-\beta}} e^\beta$,
    \[ \mc P_{\ell_0}(s) \leq \paren{1-e^{-\beta}}^2e^{2\beta}\paren{\E_1\bracket{\gamma^u_{11}(s)}+k\,\E_1\bracket{\gamma^u_{22}(s)}} \leq e^{2\beta}\,\E_1\bracket{\sum_{j=1}^q\gamma^u_{jj}(s)} \]
    at a vertex $u$ of subtree depth $\ell_0$.
    Then by \cref{lemma:belief_martingale},
    \[ \Delta_\ell(t) = \int_0^\infty\sum_{i=1}^q\E_1\bracket{\gamma^r_{ii}(s)}\di s \leq 4\cdot2^{-(\ell-\ell_0)}e^{2\beta}\int_0^\infty\E_1\bracket{\sum_j\gamma^u_{jj}(s)}\di s \leq 8e^{2\beta}\,2^{-(\ell-\ell_0)}. \]
    This tends to 0 as $\ell\to\infty$ for all $t\in[0,1]$, and thus we have non-reconstruction with pinning at density $\gamma$ by \cref{lemma:KL_bridge}.

    Finally, $\gamma=\paren{k+e^{-\beta}}D<2k\log k$, so, taking $q_0$ at least as large as in \cref{lemma:second_moment_condition_holds}, $\psi$ satisfies \cref{condition:second_moment} at density $\gamma$, and $Z_G>0$ for every graph $G$ since $\psi>0$.
    Thus \cref{theorem:general_algorithm} applies, and \cref{proposition:BP_transfer}\ref{item:BP_transfer_upper} transfers its conclusion to the BP-based masked diffusion, which completes the proof.
\end{proof}

\section{Reconstruction: Proof of Theorem \ref{theorem:Potts_impossibility}}\label{section:impossibility}
In this section we prove \cref{theorem:Potts_impossibility}.
The main step is the following reconstruction estimate, stated in the notation of \cref{subsection:nonreconstruction_setup}.
\begin{theorem}\label{theorem:Potts_freezing}
    Using the same notation as \cref{theorem:Potts_nonreconstruction}, let $D=\log k + c$ and $t=1-\frac{c'}{\log k}$ for constants $c,c'$ satisfying $e^c \geq 18c' \geq 36c$.
    Then for all sufficiently large $k\geq k_0(c,c')$ and $\beta\geq4\log\log k$,
    \[ \liminf_{\ell\to\infty} \paren{\E\bracket{\P\paren{x_r=1\middle| S^1,L^1}} - \E\bracket{\P\paren{x_r=1\middle| S^1}}} = 1 - o_c(1), \]
    where $o_c(1)$ denotes a term that tends to zero as $c\to\infty$.
    Thus, for some sufficiently large $c$, for all sufficiently large $k$ and $\beta$, we have reconstruction for some $t\in[0,1]$.
\end{theorem}

Recall our setup from \cref{section:algorithm}, where $G\sim\mc G\paren{N,\frac{\gamma}{N}}$ for $\gamma=\paren{k+e^{-\beta}}D$, which we related to $T$, a $\Pois(\gamma)$ GW tree, in which each non-root vertex is revealed independently with probability $t\in[0,1]$, regardless of whether the boundary is revealed.
We establish reconstruction for some $t\in[0,1]$ when we take $D=\log k + c$ for some large constant $c\geq4$, for any $\beta\geq4\log\log k$.
Specifically, we take $t=1-\frac{c'}{\log k}$ for some large constant $c'$.
We assume $e^c \geq 18c'$, and that $k\geq k_0$ for $k_0=k_0(c,c')$ sufficiently large.
This is a positive-temperature analog of a freezing argument in the case of graph colorings.

Recall our notation from \cref{subsection:contraction} of $\bel_i=\bel_i(\ell)$ for the posterior probability of the root $r$ being color $i$ when the tree $T$ is truncated to depth $\ell$.
Also recall $Y_{ui}$ is the analogous posterior probability for depth-1 vertex $u$.
We assume the root has color 1, so $\bel_+=\bel_1$, and for $i\in[q]$, recall $S(i)$ denotes the set of unpinned depth-1 vertices $u$ of color $i$.
Let $C_i$ be the number of pinned depth-1 vertices of color $i$, so $C_i\sim\Pois(tD)$ for $2 \leq i \leq q$ and $C_1\sim\Pois\paren{te^{-\beta}D}$.
We have $\abs{S(i)}\sim\Pois((1-t)D)$ for all $2 \leq i \leq q$, and $\abs{S(1)}\sim\Pois\paren{(1-t)e^{-\beta}D}$.
By Poisson splitting, $\abs{S(1)},\dots,\abs{S(q)},C_1,\dots,C_q$ are mutually independent.
Note that $\bel_i(\ell)$ satisfies the recursion
\[ \bel_i(\ell) = \frac{\displaystyle e^{-\beta C_i}\prod_{u\in S(1)\cup\cdots\cup S(q)} \paren{1-\paren{1-e^{-\beta}}Y_{ui}}}{\displaystyle\sum_{j=1}^q e^{-\beta C_j}\prod_{u\in S(1)\cup\cdots\cup S(q)} \paren{1-\paren{1-e^{-\beta}}Y_{uj}}}. \]

Recall $\bel_i(\ell)$ is a function of $S^1$ and $L^1$, the colors of the pinned vertices and the depth-$\ell$ vertices, respectively.
We now define $\widetilde \bel_i(\ell)$ to be the analogous function of $S^1$ and $L^1$ that would be the posterior probability of the root $r$ being color $i$ upon observing $S^1$ and $L^1$, if the inverse temperature were $\beta/2$ instead of $\beta$.
That is, analogously defining $\widetilde Y_{ui}$, we have the recursion
\[ \widetilde \bel_i(\ell) = \frac{\displaystyle e^{-\beta C_i/2}\prod_{u\in S(1)\cup\cdots\cup S(q)}\paren{1-\paren{1-e^{-\beta/2}}\widetilde Y_{ui}}}{\displaystyle \sum_{j=1}^q e^{-\beta C_j/2}\prod_{u\in S(1)\cup\cdots\cup S(q)}\paren{1-\paren{1-e^{-\beta/2}}\widetilde Y_{uj}}}. \]

\begin{lemma}\label{lemma:freezing_revealed}
    Let $D=\log k + c$ and $t=1-\frac{c'}{\log k}$ for constants $c,c'$ satisfying $e^c \geq 18c'$.
    Using the above notation, define
    \[ A_\ell(t) = \E\bracket{\frac{1-\widetilde \bel_1(\ell)}{e^{-\beta/2}+\paren{1-e^{-\beta/2}}\widetilde \bel_1(\ell)}}. \]
    Then for all sufficiently large $k\geq k_0(c,c')$ and $\beta\geq4\log\log k$,
    \[ \limsup_{\ell\to\infty}A_\ell(t) \leq 6e^{-c}. \]
\end{lemma}

\begin{proof}
By exchangeability of $\widetilde \bel_2,\widetilde \bel_3,\dots,\widetilde \bel_q$ given $\widetilde \bel_1$ and $C_1$, we have
\begin{align*}
    A_\ell(t)
    &= \E\bracket{\frac{\widetilde \bel_2 + \cdots + \widetilde \bel_q}{e^{-\beta/2}+\paren{1-e^{-\beta/2}}\widetilde \bel_1}}
    \\ &= k\E\bracket{\frac{\widetilde \bel_2}{e^{-\beta/2}+\paren{1-e^{-\beta/2}}\widetilde \bel_1}\1{C_1 = 0}} + \E\bracket{\frac{1-\widetilde \bel_1}{e^{-\beta/2}+\paren{1-e^{-\beta/2}}\widetilde \bel_1}\1{C_1\geq 1}}
    \\ &\leq k\paren{1+O\paren{\frac{1}{\log k}}}\E\bracket{\frac{\widetilde \bel_2}{\widetilde \bel_1}\middle|C_1=0}+e^{\beta/2}\P(C_1\geq1)
    \\ &\leq k\paren{1+O\paren{\frac{1}{\log k}}}\E\bracket{\frac{\widetilde \bel_2}{\widetilde \bel_1}\middle|C_1=0}+te^{-\beta/2}D
    \\ &\leq k\paren{1+O\paren{\frac{1}{\log k}}}\E\bracket{\frac{\widetilde \bel_2}{\widetilde \bel_1}\middle|C_1=0}+O\paren{\frac{1}{\log k}}.
\end{align*}
Recall that for $M\sim\Pois(\lambda)$, we have
\begin{equation*}
    \E\bracket{u^M} = \exp\paren{\lambda(u-1)}.
\end{equation*}
This lets us bound
\begin{align*}
    \E\bracket{\frac{\widetilde \bel_2}{\widetilde \bel_1}\middle|C_1=0}
    &= \E\bracket{e^{-\beta C_2 / 2}\prod_{u\in S(1)\cup\cdots\cup S(q)}\frac{1-\paren{1-e^{-\beta/2}}\widetilde Y_{u2}}{1-\paren{1-e^{-\beta/2}}\widetilde Y_{u1}}}
    \\ &= \exp\paren{tD\paren{e^{-\beta/2}-1}}\exp\paren{(1-t)e^{-\beta}D\E_{u\in S(1)}\bracket{\frac{1-\paren{1-e^{-\beta/2}}\widetilde Y_{u2}}{1-\paren{1-e^{-\beta/2}}\widetilde Y_{u1}}-1}}
    \\ &\quad \cdot\exp\paren{(1-t)D\E_{u\in S(2)}\bracket{\frac{1-\paren{1-e^{-\beta/2}}\widetilde Y_{u2}}{1-\paren{1-e^{-\beta/2}}\widetilde Y_{u1}}} - (1-t)D}
    \\ &\quad \cdot\exp\paren{(k-1)(1-t)D\E_{u\in S(3)}\bracket{\frac{1-\paren{1-e^{-\beta/2}}\widetilde Y_{u2}}{1-\paren{1-e^{-\beta/2}}\widetilde Y_{u1}}-1}},
\end{align*}
noting that for any $i\in[q]$, the distribution of $\frac{1-\paren{1-e^{-\beta/2}}\widetilde Y_{u2}}{1-\paren{1-e^{-\beta/2}}\widetilde Y_{u1}}$ is the same for any $u\in S(i)$, and moreover these distributions for $i\in\set{3,4,\dots,q}$ are the same.

We bound the $S(1)$ term by simply noting
\begin{align*}
    (1-t)e^{-\beta}D\E_{u\in S(1)}\bracket{\frac{1-\paren{1-e^{-\beta/2}}\widetilde Y_{u2}}{1-\paren{1-e^{-\beta/2}}\widetilde Y_{u1}}-1}
    & \leq (1-t)e^{-\beta}De^{\beta/2}
    = O\paren{\frac{1}{\log k}}.
\end{align*}

We address the $S(2)$ term by bounding
\begin{align*}
    &(1-t)D\E_{u\in S(2)}\bracket{\frac{1-\paren{1-e^{-\beta/2}}\widetilde Y_{u2}}{1-\paren{1-e^{-\beta/2}}\widetilde Y_{u1}}}
    \\ &= (1-t)D\E_{u\in S(2)}\bracket{\frac{e^{-\beta/2}+\paren{1-e^{-\beta/2}}\paren{1-\widetilde Y_{u2}}}{e^{-\beta/2}+\paren{1-e^{-\beta/2}}\paren{1-\widetilde Y_{u1}}}}
    \\ &\leq (1-t)D\E_{u\in S(2)}\bracket{\frac{e^{-\beta/2}+\paren{1-e^{-\beta/2}}\paren{1-\widetilde Y_{u2}}}{e^{-\beta/2}+\paren{1-e^{-\beta/2}}\widetilde Y_{u2}}}
    \\ &\leq (1-t)D\E_{u\in S(2)}\bracket{\1{\widetilde Y_{u2}\leq e^{-\beta/4}}+e^{-\beta/4}} + (1-t)DA_{\ell-1}(t),
\end{align*}
noting that for $\widetilde Y_{u2}>e^{-\beta/4}$,
\[ \frac{e^{-\beta/2}}{e^{-\beta/2}+\paren{1-e^{-\beta/2}}\widetilde Y_{u2}} < \frac{e^{-\beta/2}}{e^{-\beta/2}+e^{-\beta/4}-e^{-3\beta/4}} < \frac{e^{-\beta/2}}{e^{-\beta/4}} = e^{-\beta/4}. \]
Since
\begin{align*}
    \set{\widetilde Y_{u2} \leq e^{-\beta/4}} &= \set{\frac{1-\widetilde Y_{u2}}{e^{-\beta/2}+\paren{1-e^{-\beta/2}}\widetilde Y_{u2}} \geq \frac{1-e^{-\beta/4}}{e^{-\beta/2}+e^{-\beta/4}-e^{-3\beta/4}}},
\end{align*}
Markov's inequality gives the following bound on the exponent of the $S(2)$ term
\begin{align*}
    &(1-t)D\E_{u\in S(2)}\bracket{\1{\widetilde Y_{u2}\leq e^{-\beta/4}}+e^{-\beta/4}} + (1-t)DA_{\ell-1}(t)
    \\ &\leq O\paren{\frac{1}{\log k}} + (1-t)D\paren{1+\frac{e^{-\beta/4}+e^{-\beta/2}-e^{-3\beta/4}}{1-e^{-\beta/4}}}A_{\ell-1}(t)
    \\ &\leq O\paren{\frac{1}{\log k}} + c'\paren{1+O\paren{\frac{1}{\log k}}}A_{\ell-1}(t). 
\end{align*}

Finally, we bound the exponent of the $S(3)$ term by
\begin{align*}
    & (k-1)(1-t)D\E_{u\in S(3)}\bracket{\frac{1-\paren{1-e^{-\beta/2}}\widetilde Y_{u2}}{1-\paren{1-e^{-\beta/2}}\widetilde Y_{u1}}-1}
    \\ &\leq k(1-t)D\E_{u\in S(3)}\bracket{\frac{\widetilde Y_{u1} - \widetilde Y_{u2}}{1-\paren{1-e^{-\beta/2}}\widetilde Y_{u1}}}
    \\ &\leq k(1-t)D\E_{u\in S(3)}\bracket{\frac{\widetilde Y_{u1}}{1-\paren{1-e^{-\beta/2}}\widetilde Y_{u1}}}
    \\ &= k(1-t)D\E_{u\in S(3)}\bracket{\frac{\widetilde Y_{u1}}{e^{-\beta/2}+\paren{1-e^{-\beta/2}}\paren{1-\widetilde Y_{u1}}}}
    \\ &\leq k(1-t)D\E_{u\in S(3)}\bracket{\frac{\widetilde Y_{u1}}{e^{-\beta/2}+\paren{1-e^{-\beta/2}}\widetilde Y_{u3}}}.
\end{align*}
Then by exchangeability of $\widetilde Y_{u1},\widetilde Y_{u2},\widetilde Y_{u4},\widetilde Y_{u5},\dots,\widetilde Y_{uq}$ given $\widetilde Y_{u3}$ for $u\in S(3)$, where these $k$ terms sum to $1-\widetilde Y_{u3}$, we have
\begin{align*}
    k(1-t)D\E_{u\in S(3)}\bracket{\frac{\widetilde Y_{u1}}{e^{-\beta/2}+\paren{1-e^{-\beta/2}}\widetilde Y_{u3}}}
    &= (1-t)D\E_{u\in S(3)}\bracket{\frac{1-\widetilde Y_{u3}}{e^{-\beta/2}+\paren{1-e^{-\beta/2}}\widetilde Y_{u3}}}
    \\ &= (1-t)D A_{\ell-1}(t).
\end{align*}
Combining our three bounds, we have
\begin{align*}
    A_\ell(t)
    &\leq k\paren{1+O\paren{\frac{1}{\log k}}}\exp\paren{tDe^{-\beta/2}-D+O\paren{\frac{1}{\log k}}+c'\paren{2+O\paren{\frac{1}{\log k}}}A_{\ell-1}(t)}
    \\ &\leq e^{-c}\paren{1+O\paren{\frac{1}{\log k}}}e^{3c'A_{\ell-1}(t)}
    \\ &\leq 2e^{-c}e^{3c'A_{\ell-1}(t)}.
\end{align*}
Let $f_{c,c'}(x)=2e^{-c}e^{3c'x}$, a positive increasing function in $x$, and let $f_{c,c'}^n$ denote the $n$-fold composition of $f_{c,c'}$.
Then
\[ \limsup_{\ell\to\infty}A_\ell(t) \leq \limsup_{n\to\infty}f_{c,c'}^n(0). \]
Thus $\limsup_{n\to\infty}f_{c,c'}^n(0)$ is the smallest (positive) fixed point of $f_{c,c'}$, and note that as $e^c\geq 18c'$,
\[ f_{c,c'}(6e^{-c}) = 2e^{-c}e^{18c'e^{-c}} \leq (2e)e^{-c} < 6e^{-c}. \]
Thus,
\[ \limsup_{\ell\to\infty}A_\ell(t) \leq 6e^{-c}. \qedhere \]
\end{proof}
This tells us that $\E\bracket{\P\paren{x_r=1\middle|S^1,L^1}}$ is close to 1, which we will rigorously justify later.
We first essentially reuse our argument from \cref{lemma:sly_lemma2} to show that $\E\bracket{\P\paren{x_r=1\middle|S^1}}$ is close to 0.
\begin{lemma}\label{lemma:freezing_free}
    Let $D=\log k + c$ and $t=1-\frac{c'}{\log k}$ for constants $c,c'$ satisfying $c' \geq 2c$.
    Then for all sufficiently large $k\geq k_0(c,c')$ and $\beta\geq2\log\log k$,
    \[ \limsup_{\ell\to\infty} \E\bracket{\P\paren{x_r=1\middle|S^1}} \leq \frac{1+o_{c'}(1)}{ke^{-tD}}, \]
    where $o_{c'}(1)$ refers to a positive constant that tends to 0 as $c'\to\infty$.
\end{lemma}
\begin{proof}
    As
    \[ ke^{-tD}=e^{-c}e^{(1-t)D} = e^{c'-c}e^{\frac{cc'}{\log k}} \leq 2e^{c'-c} \]
    for sufficiently large $k$, we may assume $c'$ is sufficiently large. 
    Note that $\E\bracket{\P\paren{x_r=1\middle|S^1}}$ satisfies the same recursive bound in depth $\ell$ as $x_+(\ell)$ in the proof of \cref{lemma:sly_lemma2}, but instead of starting with $x_0=1$ as in \cref{lemma:sly_lemma3}, we start at $\ell=0$ with $\P\paren{x_r=1\middle|S^1}=\frac{1}{q}$.
    Recalling the definition of $g:[0,1]\to[0,1]$ from \eqref{eq:sly_lemma2_function}, and letting $g^\ell$ denote its $\ell$-fold composition, we then have
    \[ \limsup_{\ell\to\infty}\E\bracket{\P\paren{x_r=1\middle|S^1}} \leq \limsup_{\ell\to\infty} g^\ell\paren{\frac1q}. \]
    As $g$ is an increasing function with $g(0)>0$, note that uniformly in $\eps\in[0,1]$, we have
    \begin{align*}
        g\paren{\frac{1+\eps}{ke^{-tD}}}
        &= 1 - \exp\paren{-\paren{1-e^{-\beta}}\frac{1+\eps}{ke^{-tD}}(1-t)e^{-\beta}D}
        \\ &\quad + \frac{1-\exp\paren{-k\exp\paren{-\paren{1-e^{-\beta}}\paren{t+(1-t)\frac{1+\eps}{ke^{-tD}}}D}}}{k\exp\paren{-\paren{1-e^{-\beta}}\paren{t+(1-t)\paren{1-e^{-\beta}}\frac{1+\eps}{ke^{-tD}}}D}}
        \\ &\leq O\paren{\frac{1+\eps}{ke^{-tD}}e^{-\beta}D} + \frac{1}{k\exp\paren{-\paren{1-e^{-\beta}}\paren{t+(1-t)\paren{1-e^{-\beta}}\frac{1+\eps}{ke^{-tD}}}D}}
        \\ &\leq \frac{O\paren{\frac{1}{\log k}}}{ke^{-tD}} + \frac{1}{ke^{-tD}e^{-(1-t)\paren{1-e^{-\beta}}\frac{1+\eps}{ke^{-tD}}D}e^{O\paren{\frac{1}{\log k}}}}
        \\ &\leq \frac{1+o_{c'}(1)+O\paren{\frac{1}{\log k}}-O\paren{\frac{1}{\log k}}}{ke^{-tD}}
        \\ &\leq \frac{1+o_{c'}(1)}{ke^{-tD}}
    \end{align*}
    for sufficiently large $k\geq k_0(c,c')$, as
    \[ (1-t)\paren{1-e^{-\beta}}\frac{1+\eps}{ke^{-tD}}D \leq \paren{1+O\paren{\frac{1}{\log k}}}\frac{2c'}{e^{c'-c}} = o_{c'}(1) \]
    for sufficiently large $k\geq k_0(c,c')$, using the assumption that $c'\geq 2c$.
    Thus, for any $c'$ sufficiently large so that the $o_{c'}(1)$ term is less than $\frac{1}{2}$, take $\eps$ to be twice this term, which is still $o_{c'}(1)$, to find $g\paren{\frac{1+\eps}{ke^{-tD}}}\leq\frac{1+\eps}{ke^{-tD}}$ for all sufficiently large $k\geq k_0(c,c')$.
    As $q \geq k \geq ke^{-tD}$, we have $\frac{1}{q}\leq\frac{1+\eps}{ke^{-tD}}$, and thus
    \[ \limsup_{\ell\to\infty}\E\bracket{\P\paren{x_r=1\middle|S^1}} \leq \limsup_{\ell\to\infty} g^\ell\paren{\frac1q} \leq \frac{1+\eps}{ke^{-tD}} = \frac{1+o_{c'}(1)}{ke^{-tD}}. \qedhere \]
\end{proof}
We now combine \cref{lemma:freezing_revealed,lemma:freezing_free} to prove reconstruction, i.e., \cref{theorem:Potts_freezing}.
\begin{proof}[Proof of \cref{theorem:Potts_freezing}]
    From \cref{lemma:freezing_revealed}, fix any $\ell$ sufficiently large such that $A_\ell(t) \leq 7e^{-c}$.
    By Markov's inequality,
    \[ \P\paren{\frac{1-\widetilde \bel_1}{e^{-\beta/2}+\paren{1-e^{-\beta/2}}\widetilde \bel_1} \geq e^{-c/2}} \leq 7e^{-c/2}, \]
    or equivalently
    \[ \P\paren{\widetilde \bel_1 > \frac{1-e^{-c/2}e^{-\beta/2}}{1+e^{-c/2}-e^{-c/2}e^{-\beta/2}}} \geq 1 - 7e^{-c/2}. \]
    As we may assume $c\geq 1$, for sufficiently large $k$ and thus $\beta$, we have $\frac{1-e^{-c/2}e^{-\beta/2}}{1+e^{-c/2}-e^{-c/2}e^{-\beta/2}}\geq\frac{1}{2}$ and thus
    \[ \P\paren{\widetilde \bel_1 > \frac{1}{2}} \geq 1-7e^{-c/2}. \]
    Viewing $\widetilde \bel_i$ as a function of $S^0$ and $L^0$, i.e., not conditioning on the root being 1, we use $\widetilde \bel_i$ to define an estimator for $x_r$ by $z\paren{S^0,L^0}=\argmax_i \widetilde \bel_i$, with ties broken arbitrarily.
    The above inequality then implies
    \[ \P\paren{x_r=z\paren{S^0,L^0}} \geq 1-7e^{-c/2}. \]
    Then we have
    \begin{align*}
        1 - 7e^{-c/2}
        &\leq \P\paren{x_r=z\paren{S^0,L^0}}
        \\ &= \E\bracket{\P\paren{x_r=z\paren{S^0,L^0}\middle|S^0,L^0}}
        \\ &\leq \E\bracket{\sqrt{\sum_{i=1}^q\P\paren{x_r=i\middle|S^0,L^0}^2}}
        \\ &\leq \sqrt{\E\bracket{\sum_{i=1}^q\P\paren{x_r=i\middle|S^0,L^0}^2}}
        \\ &= \sqrt{\E\bracket{\P\paren{x_r=1\middle|S^1,L^1}}},
    \end{align*}
    where the last inequality follows from Jensen's inequality and the last equality follows from the proof of \cref{lemma:sly_lemma1}.
    Thus,
    \[ \E\bracket{\P\paren{x_r=1\middle|S^1,L^1}} \geq \paren{1-7e^{-c/2}}^2. \]

    Now, \cref{lemma:freezing_free} tells us
    \begin{align*}
        \limsup_{\ell\to\infty} \E\bracket{ \P\paren{x_r=1 \middle| S^1} } 
        &\leq \frac{1+o_{c'}(1)}{ke^{-tD}}
        \\ &= \frac{1+o_{c'}(1)}{e^{c'-c+\frac{cc'}{\log k}}}
        \\ &\leq (1+o_{c'}(1))e^{-c}.
    \end{align*}
    As $c\to\infty$, we have $c'\to\infty$ and $\paren{1-7e^{-c/2}}^2\to1$ while $(1+o_{c'}(1))e^{-c}\to0$, and thus this tells us
    \[ \liminf_{\ell\to\infty} \paren{\E\bracket{\P\paren{x_r=1\middle| S^1,L^1}} - \E\bracket{\P\paren{x_r=1\middle| S^1}}} = 1 - o_c(1), \]
    as desired.
\end{proof}
It remains to deduce \cref{theorem:Potts_impossibility}, which requires reconstruction for an interval of pinning parameters $t$ at fixed $k$, $\beta$, and $D$.
\begin{remark}\label{remark:freezing_uniform}
    In the proofs of \cref{lemma:freezing_revealed,lemma:freezing_free,theorem:Potts_freezing}, the requirement that $k$ be sufficiently large in terms of $c$ and $c'$ arises only from finitely many estimates whose implied constants, namely those of the $O\paren{\frac1{\log k}}$ terms, are bounded uniformly over $(c,c')$ in any compact subset of $\R\times(0,\infty)$.
    Hence, for fixed $c$, the threshold $k_0(c,c')$ in \cref{theorem:Potts_freezing} may be chosen uniformly over $c'$ in the compact interval $\bracket{2c,\frac{e^c}{18}}$, and the $o_c(1)$ term there is bounded by a function of $c$ alone that tends to zero as $c\to\infty$.
\end{remark}
\begin{proof}[Proof of \cref{theorem:Potts_impossibility}]
    Let $c_0\geq6$ be an absolute constant such that the $o_c(1)$ term in \cref{theorem:Potts_freezing} is at most $\frac12$ for all $c\geq c_0$, and fix $c\geq c_0$; note that $e^c>36c$.
    By \cref{theorem:Potts_freezing,remark:freezing_uniform,lemma:sly_lemma1}, there exists $k_0(c)$ such that for all $k\geq k_0(c)$, all $\beta\geq4\log\log k$, and all $c'\in\bracket{2c,\frac{e^c}{18}}$, with $D=\log k+c$ and $t=1-\frac{c'}{\log k}$,
    \[ \liminf_{\ell\to\infty}\Delta_\ell(t) = \liminf_{\ell\to\infty}\,\paren{\E\bracket{\P\paren{x_r=1\middle|S^1,L^1}}-\E\bracket{\P\paren{x_r=1\middle|S^1}}} \geq \frac12. \]
    As $c'$ ranges over $\bracket{2c,\frac{e^c}{18}}$, the parameter $t$ ranges over $\bracket{1-\frac{e^c}{18\log k},1-\frac{2c}{\log k}}$, which has nonempty interior as $e^c>36c$, and is contained in $(0,1)$ once $\log k>\frac{e^c}{18}$, which we ensure by increasing $k_0(c)$.

    Next, for probability distributions $p,p'$ on $[q]$, Pinsker's inequality gives
    \[ D\paren{p\middle\Vert p'} \geq 2\norm{p-p'}_\TV^2 = \frac12\paren{\sum_{i=1}^q\abs{p_i-p'_i}}^2 \geq \frac12\sum_{i=1}^q\paren{p_i-p'_i}^2. \]
    Applying this with $p=\Law\paren{x_r\middle|S^0,L^0}$ and $p'=\Law\paren{x_r\middle|S^0}$ and taking expectations, the first display in the proof of \cref{lemma:KL_bridge} and the definition of $\Delta_\ell(t)$ give $\eps_\ell(t)\geq\frac12\Delta_\ell(t)$.
    Hence $\liminf_{\ell\to\infty}\eps_\ell(t)\geq\frac14$ for every $t\in\bracket{1-\frac{e^c}{18\log k},1-\frac{2c}{\log k}}$.

    Finally, we check the remaining hypotheses of \cref{theorem:general_impossibility}.
    After increasing $k_0(c)$ once more, we have $q=k+1\geq q_0$ and $\gamma=\paren{k+e^{-\beta}}(\log k+c)<2k\log k$, so $\psi$ satisfies \cref{condition:second_moment} at density $\gamma$ by \cref{lemma:second_moment_condition_holds}.
    Moreover, $\psi(x,y)\geq e^{-\beta}>0$ for all $x,y\in[q]$, and writing $\psi=\vone\vone^\top-\paren{1-e^{-\beta}}I_q$ as a $q\times q$ matrix, where $I_q$ denotes the identity matrix, we have $\langle v,\psi v\rangle=-\paren{1-e^{-\beta}}\norm{v}_2^2<0$ for all nonzero $v\in\R^q$ with $\langle v,\vone\rangle=0$.
    Thus \cref{theorem:general_impossibility} applies with $(t_1,t_2)=\paren{1-\frac{e^c}{18\log k},1-\frac{2c}{\log k}}$ and $\eps_0=\frac14$, which, together with \cref{proposition:BP_transfer}\ref{item:BP_transfer_lower}, completes the proof.
\end{proof}

\subsection*{Acknowledgments}
BH was supported by a Stanford Science Fellowship and a NSF Mathematical Sciences Postdoctoral Research Fellowship.
RL was partially supported by a Hertz Fellowship and a PD Soros Fellowship.
AM was partially supported by the NSF Awards MFAI-2501597 and MFAI-2601871,
as well as the ONR award N000142612467.

\subsection*{Statement of AI use}
GPT was used to generate the code for the numerical calculations in Section \ref{sec:Numerical}.
Claude and GPT were used as auxiliary tools to help with the writing process for this manuscript.
All of the main proof ideas were entirely human-generated.
All statements, arguments, and proofs were verified and either written or revised by the authors, 
who take full responsibility.

\bibliographystyle{alpha}
\newcommand{\etalchar}[1]{$^{#1}$}

\appendix
\crefalias{section}{appendix}

\section{Proof of \cref{lemma:second_moment_condition_holds}}\label{appendix:second_moment_condition}

In this appendix we prove \cref{lemma:second_moment_condition_holds}, verifying \cref{condition:second_moment} through the following criterion, which only involves Erd\H os--R\'enyi graphs with a fixed number of edges, i.e., $\mc G(N,m)$ rather than $\mc G(N,p)$.
For integers $N\geq1$ and $0\leq m\leq\binom N2$, let $\mc G(N,m)$ denote the uniformly random graph on $N$ vertices with $m$ edges.
\begin{lemma}\label{lemma:condition_transfer}
    Suppose that there is a constant $F\in\R$ such that for every sequence $m=m(N)$ of integers with $m/N\to\gamma/2$ as $N\to\infty$, with $Z=Z_H$ for $H\sim\mc G(N,m)$ and all expectations over $H$:
    \begin{enumerate}[label=(\alph*), ref=(\alph*)]
        \item\label{item:transfer_balance} for every $\eps>0$ there exists $c>0$ such that $\E[Z-Z_{\mathrm{bal},\eps}]\leq e^{-cN}\,\E[Z]$ for all sufficiently large $N$;
        \item\label{item:transfer_overlap} for every $\eps'>0$ there exist $\eps,c>0$, with $\eps$ not depending on the sequence $m$, such that $\E[Y_{\eps,\eps'}]\leq e^{-cN}\,\E[Z]^2$ for all sufficiently large $N$;
        \item\label{item:transfer_lower_tail} for every $\eta>0$, $\P\paren{Z\leq e^{-\eta N}\E[Z]}=o_N(1)$;
        \item\label{item:transfer_rate} $\displaystyle\lim_{N\to\infty}\frac1N\log\E[Z]=F$.
    \end{enumerate}
    Then $\psi$ satisfies \cref{condition:second_moment} at density $\gamma$, for any choice of $\delta\in(0,1)$.
\end{lemma}
\begin{proof}
    Fix $\delta\in(0,1)$ and a sequence $\gamma_N$ with $\abs{\gamma_N-\gamma}=o(N^{-1/2})$, let $H\sim\mc G(N,\gamma_N/N)$ with edge count $M=\abs{E_H}$, and let
    \[ W_N = \set{m\in\Z_{\geq0}:\abs{m-\gamma_N N/2}\leq N^{(1+\delta)/2}}, \]
    so that $\Omega_\delta=\set{M\in W_N}$.
    Conditionally on $\set{M=m}$, the graph $H$ is distributed as $\mc G(N,m)$; we write $\E_m$ and $\P_m$ for expectation and probability under $\mc G(N,m)$.
    For all sufficiently large $N$, $W_N$ is a nonempty subset of $\set{0,1,\dots,\binom N2}$, and every sequence $m(N)\in W_N$ satisfies $m(N)/N\to\gamma/2$, since $\abs{m/N-\gamma/2}\leq N^{(\delta-1)/2}+\abs{\gamma_N-\gamma}/2$ for $m\in W_N$.
    Consequently, each of the following four hypotheses holds uniformly over $m\in W_N$, by applying it to a sequence $m(N)\in W_N$ attaining the relevant maximum over the finite set $W_N$:
    \begin{enumerate}[label=(\alph*$'$), ref=(\alph*$'$)]
        \item\label{item:uniform_balance} for every $\eps>0$ there exists $c>0$ such that $\E_m[Z-Z_{\mathrm{bal},\eps}]\leq e^{-cN}\,\E_m[Z]$ for all sufficiently large $N$ and all $m\in W_N$;
        \item\label{item:uniform_overlap} for every $\eps'>0$ there exist $\eps,c>0$ such that $\E_m[Y_{\eps,\eps'}]\leq e^{-cN}\,\E_m[Z]^2$ for all sufficiently large $N$ and all $m\in W_N$;
        \item\label{item:uniform_lower_tail} for every $\eta>0$, $\displaystyle\max_{m\in W_N}\P_m\paren{Z\leq e^{-\eta N}\E_m[Z]}\to0$ as $N\to\infty$;
        \item\label{item:uniform_rate} $\displaystyle\max_{m\in W_N}\abs{\frac1N\log\E_m[Z]-F}\to0$ as $N\to\infty$.
    \end{enumerate}
    Indeed, for \ref{item:uniform_rate} take $m(N)\in W_N$ maximizing $\abs{\frac1N\log\E_m[Z]-F}$ and apply \ref{item:transfer_rate}; in particular $\E_m[Z]>0$ for all sufficiently large $N$ and all $m\in W_N$.
    For \ref{item:uniform_balance}, take $m(N)\in W_N$ maximizing $\E_m[Z-Z_{\mathrm{bal},\eps}]/\E_m[Z]$ and apply \ref{item:transfer_balance}; for \ref{item:uniform_overlap}, let $\eps$ be as in \ref{item:transfer_overlap}, which does not depend on the sequence, take $m(N)\in W_N$ maximizing $\E_m[Y_{\eps,\eps'}]/\E_m[Z]^2$, and apply \ref{item:transfer_overlap}; and for \ref{item:uniform_lower_tail}, take $m(N)\in W_N$ maximizing $\P_m\paren{Z\leq e^{-\eta N}\E_m[Z]}$ and apply \ref{item:transfer_lower_tail}.

    Next, $M\sim\Binom\paren{\binom N2,\frac{\gamma_N}{N}}$ has mean $\frac{\gamma_N(N-1)}{2}$ and variance at most $\frac{\gamma_N N}{2}$, so by Chebyshev's inequality, for all sufficiently large $N$,
    \[ \P\paren{\Omega_\delta^c} \leq \P\paren{\abs{M-\E M}>N^{(1+\delta)/2}-\frac{\gamma_N}{2}} \leq \frac{\gamma_N N/2}{\paren{N^{(1+\delta)/2}-\gamma_N/2}^2}, \]
    which tends to $0$ as $N\to\infty$.
    Let $A_N=\E[Z;\Omega_\delta]=\sum_{m\in W_N}\P(M=m)\E_m[Z]$, so that
    \[ \P(\Omega_\delta)\min_{m\in W_N}\E_m[Z] \leq A_N \leq \max_{m\in W_N}\E_m[Z]. \]
    By \ref{item:uniform_rate} and $\P(\Omega_\delta)\to1$, for every fixed $\kappa>0$ and all sufficiently large $N$,
    \begin{equation}\label{eq:transfer_comparable}
        e^{-\kappa N}A_N \leq \E_m[Z] \leq e^{\kappa N}A_N \qquad\text{for all }m\in W_N.
    \end{equation}

    \emph{Clause \ref{item:condition_balance}.}
    Fix $\eps>0$ and let $c$ be as in \ref{item:uniform_balance}.
    For all sufficiently large $N$,
    \[ \E[Z-Z_{\mathrm{bal},\eps};\Omega_\delta] = \sum_{m\in W_N}\P(M=m)\E_m[Z-Z_{\mathrm{bal},\eps}] \leq e^{-cN}\sum_{m\in W_N}\P(M=m)\E_m[Z] = e^{-cN}A_N. \]

    \emph{Clause \ref{item:condition_overlap}.}
    Fix $\eps'>0$ and let $\eps,c$ be as in \ref{item:uniform_overlap}.
    By \eqref{eq:transfer_comparable} with $\kappa=\frac c2$, for all sufficiently large $N$,
    \begin{align*}
        \E[Y_{\eps,\eps'};\Omega_\delta]
        = \sum_{m\in W_N}\P(M=m)\E_m[Y_{\eps,\eps'}]
        &\leq e^{-cN}\sum_{m\in W_N}\P(M=m)\E_m[Z]^2
        \\ &\leq e^{-cN}\cdot e^{cN/2}A_N\sum_{m\in W_N}\P(M=m)\E_m[Z]
        = e^{-cN/2}A_N^2.
    \end{align*}

    \emph{Clause \ref{item:condition_lower_tail}.}
    Fix $\eta>0$.
    By \eqref{eq:transfer_comparable} with $\kappa=\frac\eta2$, for all sufficiently large $N$ and all $m\in W_N$ we have $e^{-\eta N}A_N\leq e^{-\eta N/2}\E_m[Z]$, so
    \[ \P\paren{Z\leq e^{-\eta N}A_N} \leq \P\paren{\Omega_\delta^c}+\max_{m\in W_N}\P_m\paren{Z\leq e^{-\eta N/2}\E_m[Z]}, \]
    which tends to $0$ by \ref{item:uniform_lower_tail}.
\end{proof}

\subsection{Setup and moment estimates}\label{subsection:Potts_positive_temperature}
Throughout this appendix, fix $\beta\in(0,\infty)$ and write $\theta=e^{-\beta}\in(0,1)$, so that $\psi(a,b)=\theta^{\1{a=b}}$ and $w_G(x)=\theta^{\#\set{e\in E:e\text{ monochromatic under }x}}$.
We assume $\gamma < 2(q-1)\log(q-1)=2k\log k$, which is a sufficient condition for the second moment method to work; recall $k=q-1$.
Note that this is well beyond the reconstruction threshold $\gamma\approx k\log k$.
As the hypotheses of \cref{lemma:condition_transfer} concern $\mc G(N,m)$ for an arbitrary sequence of edge counts $m=m(N)$ with $m/N\to\gamma/2$, we fix such a sequence for the remainder of this appendix and take $G\sim\mc G(N,m)$; all statements are proven for every such sequence.
 
Recall from \cref{subsection:second_moment} the empirical distributions $\pi(x)\in\cuP([q])$ and $\pi_2(x^1,x^2)\in\cuP([q]^2)$ of a configuration $x\in[q]^N$ and of a pair, and the uniform measures $\pi_0=\Unif([q])$, $\nu_0=\Unif([q]^2)$.
For $S\subseteq\cuP([q])$ and $T\subseteq\cuP([q]^2)$, define the truncated partition functions
\begin{align*}
    Z_\beta(S) &= \sum_{x\in[q]^N:\pi(x)\in S}w_G(x), \qquad
    Z^{(2)}_\beta(T) = \sum_{(x^1,x^2):\pi_2(x^1,x^2)\in T}w_G(x^1)w_G(x^2),
\end{align*}
and let $Z_\beta=Z_\beta(\cuP([q]))$ be the partition function of $G$.
For $\eps>0$, let
\[ S_{\mathrm{bal},\eps} = \set{\pi\in\cuP([q]):\norm{\pi-\pi_0}_\TV<\eps}, \qquad
T_{\mathrm{bal},\eps} = \set{\nu\in\cuP([q]^2):\norm{\nu-\nu_0}_\TV<\eps}, \]
and $Z_{\beta,\mathrm{bal},\eps}=Z_\beta(S_{\mathrm{bal},\eps})$, $Z^{(2)}_{\beta,\mathrm{bal},\eps}=Z^{(2)}_\beta(T_{\mathrm{bal},\eps})$; then $Z_\beta$ and $Z_{\beta,\mathrm{bal},\eps}$ agree with the quantities $Z$ and $Z_{\mathrm{bal},\eps}$ of \cref{subsection:second_moment}, and the quantity $Y_{\eps,\eps'}$ there equals 
\[ Z^{(2)}_\beta\paren{\set{\nu:\nu^1,\nu^2\in S_{\mathrm{bal},\eps},\,\norm{\nu-\nu_0}_\TV\geq\eps'}}, \]
where $\nu^1,\nu^2$ denote the marginals of $\nu\in\cuP([q]^2)$.
Define the moment functionals
\begin{align}
    \label{eq:def_F_beta}
    F_\beta(\pi) &= H(\pi)+\frac\gamma2\log\paren{1-\paren{1-\theta}\sum_{a\in[q]}(\pi_a)^2}, \\
    \label{eq:def_F2_beta}
    F_\beta^{(2)}(\nu) &= H(\nu)+\frac\gamma2\log\paren{1-\paren{1-\theta}\paren{\sum_{a\in[q]}(\nu^1_a)^2+\sum_{b\in[q]}(\nu^2_b)^2}+\paren{1-\theta}^2\sum_{a,b\in[q]}(\nu_{a,b})^2},
\end{align}
with
\[ F_\beta(\pi_0) = \log q+\frac\gamma2\log\paren{1-\frac{1-\theta}{q}}, \qquad F_\beta^{(2)}(\nu_0)=2F_\beta(\pi_0). \]
The main result of this subsection is the following.
\begin{theorem}\label{theorem:Potts_RS_moments}
    For all sufficiently large $q=k+1$, all $\gamma<2k\log k$, and all $\beta\in(0,\infty)$, the following hold, with all expectations over $G\sim\mc G(N,m)$.
    For every $\eps>0$,
    \begin{align}
        \label{eq:Potts_RS_1mt}
        \lim_{N\to\infty}\frac1N\log\E[Z_\beta] = \lim_{N\to\infty}\frac1N\log\E[Z_{\beta,\mathrm{bal},\eps}] &= F_\beta(\pi_0), \\
        \label{eq:Potts_RS_1mt_atypical}
        \limsup_{N\to\infty}\frac1N\log\E[Z_\beta-Z_{\beta,\mathrm{bal},\eps}] &< F_\beta(\pi_0),
    \end{align}
    and there exists $\eps_0=\eps_0(q,\gamma,\beta)>0$ such that for all $\eps\in(0,\eps_0]$,
    \begin{align}
        \label{eq:Potts_RS_2mt}
        \lim_{N\to\infty}\frac1N\log\E[(Z_{\beta,\mathrm{bal},\eps})^2] &= 2F_\beta(\pi_0), \\
        \label{eq:Potts_RS_2mt_atypical}
        \limsup_{N\to\infty}\frac1N\log\E[(Z_{\beta,\mathrm{bal},\eps})^2-Z^{(2)}_{\beta,\mathrm{bal},\eps}] &< 2F_\beta(\pi_0).
    \end{align}
\end{theorem}
The proof of \cref{theorem:Potts_RS_moments} occupies \cref{subsection:Potts_moment_asymptotics,subsubsection:Potts_optimization} below.
From it, hypotheses \ref{item:transfer_balance}, \ref{item:transfer_overlap}, and \ref{item:transfer_rate} of \cref{lemma:condition_transfer} follow quickly; the lower-tail hypothesis \ref{item:transfer_lower_tail} is supplied by the concentration statement \cref{lemma:Potts_Z_concentration}.
 
\subsection{Moment asymptotics}\label{subsection:Potts_moment_asymptotics}
We begin the proof of \cref{theorem:Potts_RS_moments} by computing the first and second moments.
Recall $G\sim\mc G(N,m)$ with $m/N\to\gamma/2$.
We note that our computations essentially go back to \cite{coja2016potts}, but our statements are slightly more general in that we consider arbitrary sets of color profiles and an arbitrary sequence $\frac{m}{N}\to\frac{\gamma}{2}$, so we provide the short computations here for completeness.

Let $\npairs=\binom N2$ be the number of possible edges. 
For $x\in[q]^N$ and $a\in[q]$, let
\[ N_a = N_a(x) = N\pi(x)_a = \#\set{i\in[N]:x_i=a}, \]
and let
\[ M(x) := \sum_{a\in[q]}\binom{N_a}2 = \frac12\sum_{a\in[q]}(N_a)^2-\frac N2 \]
be the number of vertex pairs that are monochromatic under $x$.
Similarly, for a pair $(x^1,x^2)\in[q]^N\times[q]^N$ and $(a,b)\in[q]^2$, let
\[ N_{a,b} = N_{a,b}(x^1,x^2) = N\pi_2(x^1,x^2)_{a,b} = \#\set{i\in[N]:(x^1_i,x^2_i)=(a,b)}, \]
and set
\[ M_\cap(x^1,x^2) = \sum_{a,b\in[q]}\binom{N_{a,b}(x^1,x^2)}2, \]
the number of vertex pairs that are monochromatic under both $x^1$ and $x^2$.
\begin{lemma}\label{lemma:Potts_moment_asymptotics}
    There is a constant $C=C(\beta,\gamma)<\infty$ such that for all sufficiently large $N$, all $x\in[q]^N$, and all pairs $(x^1,x^2)$, with $G\sim\mc G(N,m)$:
    \begin{enumerate}[label=(\roman*)]
        \item\label{item:Potts_1mt_asymptotics} $e^{-C}\,\omega_1^m \leq \E[w_G(x)] \leq e^{C}\,\omega_1^m$, where $\omega_1=1-\paren{1-\theta}\frac{M(x)}{\npairs}$;
        \item\label{item:Potts_2mt_asymptotics} $e^{-C}\,\omega_2^m \leq \E[w_G(x^1)w_G(x^2)] \leq e^{C}\,\omega_2^m$, where
        \[ \omega_2 = 1-\paren{1-\theta}\frac{M(x^1)+M(x^2)}{\npairs}+\paren{1-\theta}^2\frac{M_\cap(x^1,x^2)}{\npairs}. \]
    \end{enumerate}
\end{lemma}
\begin{proof}
    \ref{item:Potts_1mt_asymptotics} Let $\mathrm{Mono}(x)$ denote the set of monochromatic vertex pairs, so $\abs{\mathrm{Mono}(x)}=M(x)$.
    Represent $G$ by a uniformly random sequence $(E_1,\dots,E_m)$ of distinct pairs, so that
    \[ w_G(x)=\prod_{i=1}^m\theta^{\1{E_i\in\mathrm{Mono}(x)}}, \] 
    and reveal the edges one at a time.
    Given $E_1,\dots,E_{i-1}$, the edge $E_i$ is uniform on the $\npairs-i+1$ unchosen pairs, of which some number $M_i\in[M(x)-i+1,M(x)]$ lie in $\mathrm{Mono}(x)$, so
    \[ \E\bracket{\theta^{\1{E_i\in\mathrm{Mono}(x)}}\middle|E_1,\dots,E_{i-1}} = 1-\paren{1-\theta}\frac{M_i}{\npairs-i+1}. \]
    For $i\leq m\leq \npairs/2$,
    \[ \abs{\frac{M_i}{\npairs-i+1}-\frac{M(x)}{\npairs}} \leq \frac{i-1}{\npairs-i+1}+M(x)\paren{\frac1{\npairs-i+1}-\frac1\npairs} \leq \frac{4m}{\npairs}, \]
    and $\omega_1\geq\theta$, so each conditional factor equals $\omega_1e^{\eta_i}$ with $\abs{\eta_i}\leq\frac{4m}{\theta \npairs}$ for $N$ large, using
    \[ \abs{\log(u/v)}\leq\frac{\abs{u-v}}{\min(u,v)} \]
    and that both quantities are at least $\theta$.
    Multiplying the $m$ conditional factors via the tower property,
    \[ \E[w_G(x)] = \omega_1^m\,e^{O(m^2/(\theta \npairs))} = \omega_1^m\,e^{O_{\beta,\gamma}(1)}, \]
    since $m^2/\npairs\to\gamma^2/2$.
 
    \ref{item:Potts_2mt_asymptotics} This follows by a similar argument, with the pairs classified into four classes: $\mathrm{Mono}(x^1)\cap\mathrm{Mono}(x^2)$ (weight $\theta^2$; size $M_\cap$), $\mathrm{Mono}(x^1)\setminus\mathrm{Mono}(x^2)$ and $\mathrm{Mono}(x^2)\setminus\mathrm{Mono}(x^1)$ (weight $\theta$), and the rest (weight $1$).
    The average weight of a uniformly random pair is exactly $\omega_2$, each class count seen by $E_i$ differs from its unconditional value by at most $i-1\leq m$, and $\omega_2\geq\theta^2$, giving per-step multiplicative errors $e^{O(m/(\theta^2\npairs))}$ and the claim.
\end{proof}
The total number of $x\in[q]^N$ with color counts $(N_a:a\in[q])$ is
\[ \binom{N}{N_1,\dots,N_q} = \frac{N!}{\prod_{a\in[q]}(N_a)!}, \]
and by Stirling's formula, $\frac1N\log\binom{N}{N_1,\dots,N_q}=H(\pi)+o(1)$ uniformly over all color counts, where $H$ denotes entropy and $\pi$ is the empirical measure of $x$.
Since $\frac{M(x)}\npairs=\sum_a(\pi_a)^2+O(\frac1N)$ and $\omega_1\geq\theta$, with the $O(\frac1N)$ shift contributing only $e^{O(1)}$ over the $m$ edge factors, \cref{lemma:Potts_moment_asymptotics}\ref{item:Potts_1mt_asymptotics} and $m/N\to\gamma/2$ give, uniformly over $x\in[q]^N$,
\[ \frac1N\log\paren{\frac{N!}{\prod_{a\in[q]}(N_a)!}\cdot\E[w_G(x)]} = H(\pi)+\frac\gamma2\log\paren{1-\paren{1-\theta}\sum_{a\in[q]}(\pi_a)^2}+o(1) = F_\beta(\pi)+o(1), \]
with $F_\beta$ as in \eqref{eq:def_F_beta}.
Since there are only polynomially many profiles $(N_a:a\in[q])$, these estimates yield, for any measurable $S\subseteq\cuP([q])$,
\begin{equation}\label{eq:Potts_Laplace}
    \sup_{\pi\in S^\circ}F_\beta(\pi)\leq\liminf_{N\to\infty}\frac1N\log\E[Z_\beta(S)]\leq\limsup_{N\to\infty}\frac1N\log\E[Z_\beta(S)]\leq\sup_{\pi\in\overline S}F_\beta(\pi).
\end{equation}
The lower bound follows by approximating a profile in $S^\circ$ by empirical profiles, since $F_\beta$ is continuous on the whole simplex $\cuP([q])$. In particular, for open $S$ the limit exists and equals $\sup_{\pi\in S}F_\beta(\pi)$.
 
The same estimates apply to pairs: the number of pairs $(x^1,x^2)$ with counts $(N_{a,b}:a,b\in[q])$ is $\frac{N!}{\prod_{a,b\in[q]}(N_{a,b})!}$, and writing $\nu=\pi_2(x^1,x^2)$ with marginals $\nu^1$ and $\nu^2$, we have $\frac{M(x^1)+M(x^2)}\npairs=\sum_a(\nu^1_a)^2+\sum_b(\nu^2_b)^2+O(\frac1N)$, $\frac{M_\cap(x^1,x^2)}\npairs=\sum_{a,b}(\nu_{a,b})^2+O(\frac1N)$, and $\omega_2\geq\theta^2$.
Thus, by \cref{lemma:Potts_moment_asymptotics}\ref{item:Potts_2mt_asymptotics}, for any measurable $T\subseteq\cuP([q]^2)$,
\begin{equation}\label{eq:Potts_Laplace2}
    \sup_{\nu\in T^\circ}F_\beta^{(2)}(\nu)\leq\liminf_{N\to\infty}\frac1N\log\E[Z^{(2)}_\beta(T)]\leq\limsup_{N\to\infty}\frac1N\log\E[Z^{(2)}_\beta(T)]\leq\sup_{\nu\in\overline T}F_\beta^{(2)}(\nu),
\end{equation}
with $F_\beta^{(2)}$ as in \eqref{eq:def_F2_beta}, which is likewise continuous on the whole simplex $\cuP([q]^2)$.
For open $T$, the limit exists and equals $\sup_{\nu\in T}F_\beta^{(2)}(\nu)$.
 
\subsection{Optimization of the moment functionals}\label{subsubsection:Potts_optimization}
In this section we prove \cref{theorem:Potts_RS_moments} by optimizing the functionals $F_\beta$ and $F_\beta^{(2)}$.
 
The first moment is straightforward: both terms of $F_\beta(\pi)$ are concave (the second is a concave decreasing function of the convex function $\pi\mapsto\sum_a(\pi_a)^2$), the first strictly, so $F_\beta$ is strictly concave and, being symmetric under permutations of the colors, is maximized uniquely at $\pi=\pi_0$.
Since $\pi_0$ is in the interior of $S_{\mathrm{bal},\eps}$, this proves \eqref{eq:Potts_RS_1mt} and \eqref{eq:Potts_RS_1mt_atypical} via \eqref{eq:Potts_Laplace}, where the latter follows from $\pi_0$ being the unique maximizer: $F_\beta$ is continuous, so its supremum over the compact complement of $S_{\mathrm{bal},\eps}$ is strictly less than $F_\beta(\pi_0)$.

For the second moment, we compare $F_\beta^{(2)}$ with the zero-temperature functional
\[ F^{(2)}(\nu) := H(\nu)+\frac\gamma2\log\paren{1-\sum_{a\in[q]}(\nu^1_a)^2-\sum_{b\in[q]}(\nu^2_b)^2+\sum_{a,b\in[q]}(\nu_{a,b})^2}, \]
which is \eqref{eq:def_F2_beta} with $\theta=0$, and is the functional arising in the second moment computation for proper colorings \cite{achlioptas2005two}.
The following lemma, which directly follows from \cite[Theorem 7]{achlioptas2005two}, shows that among the couplings of the uniform distribution, the independent coupling maximizes $F^{(2)}$.
\begin{lemma}[see \protect{\cite[Theorem 7]{achlioptas2005two}}]\label{lemma:AN_optimization}
    For all sufficiently large $q=k+1$ and all $\gamma<2k\log k$, over the domain
    \[ \widehat T = \set{\nu\in\cuP([q]^2):\nu^1=\nu^2=\pi_0}, \]
    $F^{(2)}$ is maximized at $\nu_0=\Unif([q]^2)=\pi_0^{\otimes2}$.
\end{lemma}
Note that for $\nu\in\widehat T$, the expression for $F^{(2)}(\nu)$ simplifies to
\[ F^{(2)}(\nu) = H(\nu) + \frac{\gamma}{2}\log\paren{1-\frac{2}{q}+\sum_{a,b\in[q]}\paren{\nu_{a,b}}^2}. \]
\begin{corollary}\label{corollary:AN_unique}
    In the setting of \cref{lemma:AN_optimization}, the maximum of $F^{(2)}$ over $\widehat T$ is attained uniquely at~$\nu_0$.
\end{corollary}
\begin{proof}
    In this proof we write $F^{(2)}_\gamma$ for $F^{(2)}$, making the dependence on $\gamma$ explicit.
    Suppose the assertion is not true, so for some $\gamma < 2k\log k$ and $\nu_1\in\widehat T\setminus\set{\nu_0}$, we have $F_\gamma^{(2)}(\nu_0)=F_\gamma^{(2)}(\nu_1)$.
    Since $\nu_0$ is the unique maximizer of the entropy $H$ over $\cuP([q]^2)$, we have $H(\nu_1)<H(\nu_0)$, so
    \[ \sum_{a,b\in[q]}((\nu_1)_{a,b})^2 > \sum_{a,b\in[q]}((\nu_0)_{a,b})^2. \]
    Consider some $\gamma'\in(\gamma,2k\log k)$.
    Then
    \begin{align*}
        F^{(2)}_{\gamma'}(\nu_1)-F^{(2)}_{\gamma'}(\nu_0)
        &= \paren{F^{(2)}_{\gamma'}(\nu_1)-F^{(2)}_{\gamma}(\nu_1)}-\paren{F^{(2)}_{\gamma'}(\nu_0)-F^{(2)}_{\gamma}(\nu_0)}
        \\ &= \frac{\gamma'-\gamma}2\log\paren{1-\frac2q+\sum_{a,b\in[q]}((\nu_1)_{a,b})^2}-\frac{\gamma'-\gamma}2\log\paren{1-\frac2q+\sum_{a,b\in[q]}((\nu_0)_{a,b})^2}
        \\ &> 0.
    \end{align*}
    Thus $\nu_0$ does not maximize $F^{(2)}_{\gamma'}$ over $\widehat T$, contradicting \cref{lemma:AN_optimization}.
\end{proof}
The analog of \cref{corollary:AN_unique} at positive temperature is the following, a direct consequence of \cite[Lemma 13]{coja2016potts}, which proves monotonicity in $\beta$, allowing the $\beta=\infty$ result of \cref{corollary:AN_unique} to imply the result for all $\beta\in(0,\infty)$.
\begin{corollary}\label{corollary:Potts_AN_optimization}
    For all sufficiently large $q=k+1$, all $\gamma<2k\log k$, and all $\beta\in(0,\infty)$, the functional $F_\beta^{(2)}$ is maximized over $\widehat T=\set{\nu\in\cuP([q]^2):\nu^1=\nu^2=\pi_0}$ uniquely at $\nu_0$.
\end{corollary}
\begin{proof}
    \cite[Lemma 13]{coja2016potts} implies that for any $\nu\in\widehat T$, if $F^{(2)}(\nu_0)\geq F^{(2)}(\nu)$, then $F^{(2)}_\beta(\nu_0)\geq F^{(2)}_\beta(\nu)$ for all $\beta\in(0,\infty)$.
    Upon inspecting their proof, it is straightforward to see that the inequalities can be made strict, i.e., if $F^{(2)}(\nu_0)>F^{(2)}(\nu)$ then $F^{(2)}_\beta(\nu_0)>F^{(2)}_\beta(\nu)$ for all $\beta\in(0,\infty)$.
    Thus, the result follows from \cref{corollary:AN_unique}.
\end{proof}
We now work towards the following generalization of \cref{corollary:Potts_AN_optimization}.
\begin{proposition}\label{proposition:2mt_optimization}
    For all sufficiently large $q=k+1$, all $\gamma<2k\log k$, and all $\beta\in(0,\infty)$, there exists a sufficiently small $\eps=\eps(q,\gamma,\beta)>0$ such that the following holds.
    Over the domain
    \[ \widetilde T_\eps = \set{\nu\in\cuP([q]^2):\nu^1,\nu^2\in S_{\mathrm{bal},\eps}}, \]
    $F_\beta^{(2)}$ is maximized uniquely at $\nu_0$.
\end{proposition}
Note that the conclusion of \cref{proposition:2mt_optimization} for $\eps$ holds automatically for every $\eps'\in(0,\eps]$ as well, since $\widetilde T_{\eps'}\subseteq\widetilde T_\eps$ and $\nu_0\in\widetilde T_{\eps'}$; take $\eps_0$ of \cref{theorem:Potts_RS_moments} to be half the $\eps$ of \cref{proposition:2mt_optimization}, so that $\nu_0$ is also the unique maximizer on $\overline{\widetilde T_{\eps_0}}\subseteq\widetilde T_{2\eps_0}$.
Since $\nu_0$ is in the interior of $T_{\mathrm{bal},\eps}\subseteq\widetilde T_\eps$, and since the pairs counted by $(Z_{\beta,\mathrm{bal},\eps})^2$ correspond to $\widetilde T_\eps$, this directly implies \eqref{eq:Potts_RS_2mt} and \eqref{eq:Potts_RS_2mt_atypical} for all $\eps\in(0,\eps_0]$ via \eqref{eq:Potts_Laplace2}, completing the proof of \cref{theorem:Potts_RS_moments}.
Again, \eqref{eq:Potts_RS_2mt_atypical} additionally uses continuity of $F_\beta^{(2)}$ and the fact that, for $\eps\leq\eps_0$, the closure of $\widetilde T_\eps\setminus T_{\mathrm{bal},\eps}$ is a compact subset of $\overline{\widetilde T_{\eps_0}}$ that does not contain $\nu_0$. Its supremum is therefore strictly below $F_\beta^{(2)}(\nu_0)$.
The proof of \cref{proposition:2mt_optimization} appears after the following two preparatory lemmas, which are proved by compactness arguments.
\begin{lemma}\label{lemma:cpt1}
    For all sufficiently large $q=k+1$, all $\gamma<2k\log k$, and all $\beta\in(0,\infty)$, there exists a function $\delta_1(\eps)>0$ with $\lim_{\eps\downarrow0}\delta_1(\eps)=0$ such that the following holds.
    If $\nu\in\widehat T$ and $F_\beta^{(2)}(\nu)\geq F_\beta^{(2)}(\nu_0)-\eps$, then $\norm{\nu-\nu_0}_\TV\leq\delta_1(\eps)$.
\end{lemma}
\begin{proof}
    We equip $\cuP([q]^2)$ with the total variation distance.
    Note that $\widehat T$ is a compact set in this metric space.
    Let
    \begin{align*}
        A(\eps) &= \set{\nu\in\widehat T:F_\beta^{(2)}(\nu)<F_\beta^{(2)}(\nu_0)-\eps}, \\
        B(\delta_1) &= \set{\nu\in\widehat T:\norm{\nu-\nu_0}_\TV<\delta_1}.
    \end{align*}
    \cref{corollary:Potts_AN_optimization} implies that
    \[ \bigcup_{\eps>0}A(\eps) = \widehat T\setminus\set{\nu_0}. \]
    So, for any $\delta_1>0$,
    \[ B(\delta_1)\cup\bigcup_{\eps>0}A(\eps) = \widehat T \]
    is an open cover of $\widehat T$.
    This has a finite subcover.
    So, there exists $\eps>0$ such that $B(\delta_1)\cup A(\eps)=\widehat T$.
 
    Thus $\widehat T\setminus A(\eps)\subseteq B(\delta_1)$.
    We have shown that for all $\delta_1>0$, there exists $\eps$ such that if $F_\beta^{(2)}(\nu)\geq F_\beta^{(2)}(\nu_0)-\eps$, then $\norm{\nu-\nu_0}_\TV\leq\delta_1$.
    This implies the conclusion.
\end{proof}
\begin{lemma}\label{lemma:cpt2}
    For all sufficiently large $q=k+1$, all $\gamma<2k\log k$, and all $\beta\in(0,\infty)$, there exists a function ${\delta(\eps)>0}$ with $\lim_{\eps\downarrow0}\delta(\eps)=0$ such that the following holds.
    If $\nu\in\widetilde T_\eps$ and $F_\beta^{(2)}(\nu)\geq F_\beta^{(2)}(\nu_0)$, then $\norm{\nu-\nu_0}_\TV\leq\delta(\eps)$.
\end{lemma}
\begin{proof}
    Fix $r=1/8$ and let $K=\set{\nu:\norm{\nu^j-\pi_0}_\TV\leq r,\ j=1,2}$, a compact subset of $\cuP([q]^2)$. On $K$, the argument of the logarithm in $F_\beta^{(2)}$ is at least $1-2/q-8r^2>0$, since $\sum_a(\nu^j_a)^2\leq1/q+4r^2$ and $0<1-\theta<1$.
    The function $F_\beta^{(2)}$ is therefore uniformly continuous on $K$: there exists a positive function $\delta_2(\eps)$ with $\lim_{\eps\downarrow0}\delta_2(\eps)=0$ such that if $\nu,\nu'\in K$ and $\norm{\nu-\nu'}_\TV\leq\eps$, then $\abs{F_\beta^{(2)}(\nu)-F_\beta^{(2)}(\nu')}\leq\delta_2(\eps)$.
 
    Suppose $0<\eps\leq r$, $\nu\in\widetilde T_\eps$, and $F_\beta^{(2)}(\nu)\geq F_\beta^{(2)}(\nu_0)$.
    We can find $\nu'\in\widehat T$ with $\norm{\nu-\nu'}_\TV\leq2\eps$: taking a maximal coupling of $\nu^1$ with $\pi_0$ and modifying the first coordinate accordingly changes the joint law by at most $\norm{\nu^1-\pi_0}_\TV\leq\eps$ in total variation and makes the first marginal exactly $\pi_0$; repeating for the second coordinate gives $\nu'\in\widehat T$.
    Then
    \[ F_\beta^{(2)}(\nu') \geq F_\beta^{(2)}(\nu)-\abs{F_\beta^{(2)}(\nu)-F_\beta^{(2)}(\nu')} \geq F_\beta^{(2)}(\nu_0)-\delta_2(2\eps). \]
    By \cref{lemma:cpt1} this implies
    \[ \norm{\nu'-\nu_0}_\TV\leq\delta_1(\delta_2(2\eps)). \]
    By the triangle inequality,
    \[ \norm{\nu-\nu_0}_\TV \leq \norm{\nu-\nu'}_\TV+\norm{\nu'-\nu_0}_\TV \leq 2\eps+\delta_1(\delta_2(2\eps)) \equiv \delta(\eps). \]
    For $\eps>r$, take $\delta(\eps)=1$.
\end{proof}
\begin{proof}[Proof of \cref{proposition:2mt_optimization}]
    By \cref{lemma:cpt2}, for sufficiently small $\eps=\eps(q,\gamma,\beta)$, every $\nu\in\widetilde T_\eps$ with $F_\beta^{(2)}(\nu)\geq F_\beta^{(2)}(\nu_0)$ must lie in an arbitrarily small neighborhood of $\nu_0$.
    So it suffices to check that $\nu_0$ is a strict local maximizer of $F_\beta^{(2)}$, i.e., there exists $\rho>0$ such that $F_\beta^{(2)}(\nu)<F_\beta^{(2)}(\nu_0)$ for all $\nu\neq\nu_0$ with $\norm{\nu-\nu_0}_\TV\leq\rho$.
 
    Consider any $\nu_1\in\cuP([q]^2)\setminus\set{\nu_0}$, and note that $\nu_1':=\nu_0+\frac{\nu_1-\nu_0}{2q^2\norm{\nu_1-\nu_0}_\TV}\in\cuP([q]^2)$ with $\norm{\nu_1'-\nu_0}_\TV=\frac{1}{2q^2}$.
    Write $\Delta\nu=\nu_1'-\nu_0$ and $\nu_s=\nu_0+s\Delta\nu$, and let $f(s)=F_\beta^{(2)}(\nu_s)$.
    It suffices to show that $f'(0)=0$ and that there exists a constant $c_0<0$ such that $f''(0)\leq c_0$ for all choices of $\nu_1$. Indeed, $F_\beta^{(2)}$ is infinitely differentiable in this $\frac{1}{2q^2}$-neighborhood of $\nu_0$, so continuity of its Hessian and compactness of the normalized directions give $f''(s)\leq c_0/2$ for all sufficiently small $s\geq0$, uniformly in $\nu_1$.
    For brevity, define
    \[ U_\beta(\nu) = 1-\paren{1-\theta}\paren{\sum_{a\in[q]}(\nu^1_a)^2+\sum_{b\in[q]}(\nu^2_b)^2}+\paren{1-\theta}^2\sum_{a,b\in[q]}(\nu_{a,b})^2. \]
    A straightforward calculation yields
    \begin{align*}
        f(s) &= -\sum_{a,b\in[q]}(\nu_s)_{a,b}\log(\nu_s)_{a,b}+\frac\gamma2\log U_\beta(\nu_s), \\
        f'(s) &= -\sum_{a,b\in[q]}(\Delta\nu_{a,b})\log(\nu_s)_{a,b}
        \\ &\qquad +\frac{\gamma}{U_\beta(\nu_s)}\sum_{a,b\in[q]}(\Delta\nu_{a,b})\paren{-\paren{1-\theta}(\nu_s)^1_a-\paren{1-\theta}(\nu_s)^2_b+\paren{1-\theta}^2(\nu_s)_{a,b}}, \\
        f''(s) &= -\sum_{a,b\in[q]}(\Delta\nu_{a,b})^2\frac1{(\nu_s)_{a,b}}
        \\ &\qquad +\frac{\gamma}{U_\beta(\nu_s)}\sum_{a,b\in[q]}(\Delta\nu_{a,b})\paren{-\paren{1-\theta}\Delta\nu^1_a-\paren{1-\theta}\Delta\nu^2_b+\paren{1-\theta}^2\Delta\nu_{a,b}}
        \\ &\qquad -\frac{2\gamma}{U_\beta(\nu_s)^2}\paren{\sum_{a,b\in[q]}(\Delta\nu_{a,b})\paren{-\paren{1-\theta}(\nu_s)^1_a-\paren{1-\theta}(\nu_s)^2_b+\paren{1-\theta}^2(\nu_s)_{a,b}}}^2.
    \end{align*}
    When we specialize to $s=0$, the value of $-\paren{1-\theta}(\nu_s)^1_a-\paren{1-\theta}(\nu_s)^2_b+\paren{1-\theta}^2(\nu_s)_{a,b}$ does not depend on $a,b$.
    Since $\sum_{a,b\in[q]}\Delta\nu_{a,b}=0$, the last term in the above formula for $f''(s)$ vanishes at $s=0$, and for the same reason $f'(0)=0$, since $\log(\nu_0)_{a,b}$ is constant.
    Thus, writing $U_{\beta,0}=U_\beta(\nu_0)=\paren{1-\frac{1-\theta}q}^2$ and using $(\nu_0)_{a,b}=q^{-2}$,
    \begin{align*}
        f''(0)
        &= -q^2\sum_{a,b\in[q]}(\Delta\nu_{a,b})^2+\frac{\gamma}{U_{\beta,0}}\sum_{a,b\in[q]}(\Delta\nu_{a,b})\paren{-\paren{1-\theta}\Delta\nu^1_a-\paren{1-\theta}\Delta\nu^2_b+\paren{1-\theta}^2\Delta\nu_{a,b}}
        \\ &= -\paren{q^2-\frac{\gamma\paren{1-\theta}^2}{U_{\beta,0}}}\sum_{a,b\in[q]}(\Delta\nu_{a,b})^2-\frac{\gamma\paren{1-\theta}}{U_{\beta,0}}\sum_{a,b\in[q]}(\Delta\nu_{a,b})\paren{\Delta\nu^1_a+\Delta\nu^2_b}
        \\ &= -\paren{q^2-\frac{\gamma\paren{1-\theta}^2}{U_{\beta,0}}}\sum_{a,b\in[q]}(\Delta\nu_{a,b})^2-\frac{\gamma\paren{1-\theta}}{U_{\beta,0}}\sum_{a\in[q]}(\Delta\nu^1_a)^2-\frac{\gamma\paren{1-\theta}}{U_{\beta,0}}\sum_{b\in[q]}(\Delta\nu^2_b)^2.
    \end{align*}
    We have $\frac{\paren{1-\theta}^2}{U_{\beta,0}}\leq\paren{1-\frac1q}^{-2}$, and for sufficiently large $q$, we have $q^2>\frac{\gamma}{(1-1/q)^2}$, so as $\norm{\nu_1'-\nu_0}_\TV=\frac{1}{2q^2}$, i.e., $\norm{\Delta\nu}_1=\frac{1}{q^2}$, we have $\norm{\Delta\nu}_2^2\geq\frac{1}{q^6}$, and thus
    \[ f''(0) \leq -\paren{q^2-\frac{\gamma}{(1-1/q)^2}} \frac{1}{q^6}, \]
    so $f''(0)$ is bounded above by a strictly negative constant for all choices of $\nu_1$, as desired.
\end{proof}
 
\subsection{Concentration and conclusion}
The following lemma supplies the lower-tail hypothesis \ref{item:transfer_lower_tail} of \cref{lemma:condition_transfer}, with quantitative bounds on the failure probability.
\begin{lemma}\label{lemma:Potts_Z_concentration}
    For all sufficiently large $q=k+1$, all $\gamma<2k\log k$, all $\beta\in(0,\infty)$, and every $\eta>0$,
    \[ \P\paren{\frac1N\log Z_\beta\geq F_\beta(\pi_0)-\eta} \geq 1-e^{-\Omega(N)}, \]
    where the constant in $\Omega(N)$ depends only on $q,\gamma,\beta,\eta$.
\end{lemma}
\begin{proof}
    Since temperature is positive, all weights are positive, so for every fixed $\eps>0$ and all sufficiently large $N$, $Z_{\beta,\mathrm{bal},\eps}>0$ deterministically.
 
    Inserting a single edge multiplies every weight $w_G(x)$, and hence $Z_{\beta,\mathrm{bal},\eps}$, by a factor in $[\theta,1]$, and similarly deleting an edge gives a factor in $[1,\theta^{-1}]$.
    Thus, replacing one edge of $G$ by another changes $\log Z_{\beta,\mathrm{bal},\eps}$ by at most $2\beta$.
    Represent $\mc G(N,m)$ by a uniformly random sequence $(E_1,\dots,E_m)$ of distinct pairs and consider the Doob martingale $Y_i=\E[\log Z_{\beta,\mathrm{bal},\eps}|E_1,\dots,E_i]$.
    For any prefix and any two admissible values $e,e'$ of $E_i$, the conditional laws of the continuation $(E_{i+1},\dots,E_m)$ can be coupled so that the two resulting edge sets either coincide or differ by replacing $e$ with $e'$: draw the continuation $R$ for the prefix ending in $e$, and if $e'\in R$, exchange the roles of $e$ and $e'$ in it.
    Hence $\abs{Y_i-Y_{i-1}}\leq2\beta$, and Azuma's inequality gives
    \begin{equation}\label{eq:Potts_azuma}
        \P\paren{\abs{\log Z_{\beta,\mathrm{bal},\eps}-\E \log Z_{\beta,\mathrm{bal},\eps}}\geq s} \leq 2\exp\paren{-\frac{s^2}{8\beta^2m}}.
    \end{equation}
 
    By \eqref{eq:Potts_RS_1mt} and \eqref{eq:Potts_RS_2mt} (at any fixed $\eps\in(0,\eps_0]$), together with the Paley--Zygmund inequality,
    \[ \P\paren{Z_{\beta,\mathrm{bal},\eps}\geq\tfrac12\E[Z_{\beta,\mathrm{bal},\eps}]} \geq \frac{\E[Z_{\beta,\mathrm{bal},\eps}]^2}{4\,\E[(Z_{\beta,\mathrm{bal},\eps})^2]} = e^{-o(N)}. \]
    Suppose
    \[ \E[\log Z_{\beta,\mathrm{bal},\eps}]\leq\log\E[Z_{\beta,\mathrm{bal},\eps}]-\frac{\eta N}2. \]
    Then the event above implies
    \[ \log Z_{\beta,\mathrm{bal},\eps}\geq\E[\log Z_{\beta,\mathrm{bal},\eps}]+\frac{\eta N}2-\log2, \]
    which by \eqref{eq:Potts_azuma} has probability at most $2\exp(-c(\eta,\beta,\gamma)N)$, contradicting the $e^{-o(N)}$ lower bound for large $N$.
    Hence
    \[ \E[\log Z_{\beta,\mathrm{bal},\eps}]\geq\log\E[Z_{\beta,\mathrm{bal},\eps}]-\frac{\eta N}2 \]
    for all sufficiently large $N$.
 
    By \eqref{eq:Potts_azuma} with $s=\frac{\eta N}4$, with probability $1-e^{-\Omega(N)}$,
    \[ \log Z_\beta \geq \log Z_{\beta,\mathrm{bal},\eps} \geq \E[\log Z_{\beta,\mathrm{bal},\eps}]-\frac{\eta N}4 \geq \log\E[Z_{\beta,\mathrm{bal},\eps}]-\frac{3\eta N}4 \geq N\paren{F_\beta(\pi_0)-\eta}, \]
    the last step by \eqref{eq:Potts_RS_1mt} for sufficiently large $N$.
\end{proof}
Given \cref{theorem:Potts_RS_moments} and \cref{lemma:Potts_Z_concentration}, we can complete the proof of \cref{lemma:second_moment_condition_holds}.
\begin{proof}[Proof of \cref{lemma:second_moment_condition_holds}]
    Write $F_0=F_\beta(\pi_0)=\log q+\frac\gamma2\log\paren{1-\frac{1-\theta}q}$, and recall that the sequence $m/N\to\gamma/2$ is arbitrary.
    By \cref{lemma:condition_transfer}, it suffices to verify its hypotheses \ref{item:transfer_balance}--\ref{item:transfer_rate} with $F=F_0$; hypothesis \ref{item:transfer_rate} is \eqref{eq:Potts_RS_1mt}.
 
    \emph{Hypothesis \ref{item:transfer_balance}.}
    Fix $\eps>0$.
    By \eqref{eq:Potts_RS_1mt_atypical} there is $c>0$ with $\E[Z_\beta-Z_{\beta,\mathrm{bal},\eps}]\leq e^{N(F_0-2c)}$ for all large $N$, while \eqref{eq:Potts_RS_1mt} gives $\E[Z_\beta]\geq e^{N(F_0-c)}$ for all large $N$; hence $\E[Z_\beta-Z_{\beta,\mathrm{bal},\eps}]\leq e^{-cN}\E[Z_\beta]$.
 
    \emph{Hypothesis \ref{item:transfer_overlap}.}
    Fix $\eps'>0$ and set $\eps=\min(\eps_0,\eps')$ with $\eps_0$ as in \cref{theorem:Potts_RS_moments}, which does not depend on the sequence $m$.
    Since the map $\nu\mapsto\nu^j$ to either marginal is a total variation contraction, $\norm{\pi_2-\nu_0}_\TV<\eps$ implies that both marginals lie in $S_{\mathrm{bal},\eps}$; consequently, pairs with both profiles in $S_{\mathrm{bal},\eps}$ decompose into those with $\pi_2\in T_{\mathrm{bal},\eps}$ and those with $\norm{\pi_2-\nu_0}_\TV\geq\eps$, i.e.,
    \[ Y_{\eps,\eps} = (Z_{\beta,\mathrm{bal},\eps})^2-Z^{(2)}_{\beta,\mathrm{bal},\eps}, \]
    and $Y_{\eps,\eps'}\leq Y_{\eps,\eps}$ because $\eps'\geq\eps$.
    By \eqref{eq:Potts_RS_2mt_atypical} (applicable since $\eps\leq\eps_0$) there is $c>0$ with $\E[Y_{\eps,\eps'}]\leq e^{2N(F_0-2c)}$ for large $N$, while $\E[Z_\beta]^2\geq e^{2N(F_0-c)}$ by \eqref{eq:Potts_RS_1mt}; hence $\E[Y_{\eps,\eps'}]\leq e^{-2cN}\E[Z_\beta]^2$.
 
    \emph{Hypothesis \ref{item:transfer_lower_tail}.}
    Fix $\eta>0$.
    By \eqref{eq:Potts_RS_1mt}, $\E[Z_\beta]\leq e^{N(F_0+\eta/2)}$ for large $N$, so
    \[ \set{Z_\beta\leq e^{-\eta N}\E[Z_\beta]} \subseteq \set{\frac1N\log Z_\beta\leq F_0-\frac\eta2}, \]
    which has probability $o(1)$ by \cref{lemma:Potts_Z_concentration}.
\end{proof}

\section{Equivalent formulations of correlation decay}\label{subsection:KL_information}
\label{sec:MatchingDefs}

In \cite{ours-corr-decay}, the correlation decay assumptions of \cref{theorem:general_algorithm,theorem:general_impossibility} 
are formulated in a slightly different way from the way we have stated them here. 
Here we recall the formulation of \cite{ours-corr-decay} and show  its equivalence to the one
in  \cref{theorem:general_algorithm,theorem:general_impossibility}.

Recall that the mutual information of two random variables $X,Y$ is defined as $I(X;Y)=H(X)-H(X|Y)$ 
and is also given by
\[ I(X;Y)=D(P_{X,Y}\Vert P_X\otimes P_Y), \]
where $P_{X_1,X_2,\ldots,X_n}$ is the joint distribution of the random variables $X_1,X_2,\ldots,X_n$.
Similarly, the conditional mutual information $I(X;Y|Z)=H(X|Z)-H(X|Y,Z)$ satisfies
\begin{equation}\label{eq:mutual_information_relative_entropy}
    I(X;Y|Z) = \E_Z[D(P_{X,Y|Z}\Vert P_{X|Z}\otimes P_{Y|Z})] = \E_{Y,Z}[D(P_{X|Y,Z}\Vert P_{X|Z})]\,.
\end{equation}
In particular, Eq.~\eqref{eq:tree_KL} can be equivalently written as 
\begin{align}
\eps_{\ell}(t) :=\E\bracket{ I(x_r;x_{\partial T_{\ell}}|x_R) }\, .
\end{align}
We can compare this with the quantity defined in \cite{ours-corr-decay} which is given by
\begin{align}
\rI_\infty(\ell,t) = \E\bracket{I\paren{x_r;x_{\partial T_\ell}\middle|x_{R_+\cap V_{\ell-1}}}}, 
\end{align}
where $V_{\ell-1}=V(T_{\ell-1})$, and $R_+=R$ with probability $(1-t)$ and $R_+=R\cup\{r\}$ with probability $t$.
Thus $\rI_\infty(\ell,t)$ differs from $\eps_\ell(t)$ in that the root may be pinned and the depth-$\ell$ vertices are not pinned.

The following lemma shows that the two definitions are closely related, and 
either of them can be used to formulate the hypothesis of \cref{theorem:general_algorithm,theorem:general_impossibility}.
\begin{lemma}\label{lemma:KL_information}
    For every $t\in[0,1]$ and $\ell\geq2$,
    \[ (1-t)\,\eps_\ell(t) \leq \rI_\infty(\ell,t) \leq (1-t)\,\eps_{\ell-1}(t). \]
\end{lemma}
\begin{proof}
    Let $R^-=R\cap V_{\ell-1}$.
    If $r\in R_+$, which occurs with probability $t$ independently of $T_\ell$ and $R$, then $x_r$ is part of the conditioning and the conditional mutual information vanishes, while otherwise $R_+\cap V_{\ell-1}=R^-$.
    Hence
    \[ \rI_\infty(\ell,t) = (1-t)\,\E\bracket{I\paren{x_r;x_{\partial T_\ell}\middle|x_{R^-}}}. \]

    For the lower bound, the chain rule for mutual information gives
    \[ I\paren{x_r;x_{\partial T_\ell}\middle|x_{R^-}} = I\paren{x_r;x_{R\cap\partial T_\ell}\middle|x_{R^-}}+I\paren{x_r;x_{\partial T_\ell}\middle|x_R} \geq I\paren{x_r;x_{\partial T_\ell}\middle|x_R}, \]
    and the expectation of the right-hand side over $T_\ell$ and $R$ is $\eps_\ell(t)$ by \eqref{eq:mutual_information_relative_entropy}.

    For the upper bound, let $T_{\ell-1}$ be the truncation of $T_\ell$ at depth $\ell-1$, with set of depth-$(\ell-1)$ vertices $\partial T_{\ell-1}$.
    Since $\ell\geq2$, we have $r\in V_{\ell-2}$, and no edge of $T_\ell$ joins $V_{\ell-2}$ to $\partial T_\ell$, so under $\mu_{T_\ell}$ the configurations $x_{V_{\ell-2}}$ and $x_{\partial T_\ell}$ are conditionally independent given $x_{\partial T_{\ell-1}}$.
    This remains true after additionally conditioning on $x_{R\cap V_{\ell-2}}$, which is a function of $x_{V_{\ell-2}}$; as $R^-\subseteq V_{\ell-2}\cup\partial T_{\ell-1}$, we obtain $I\paren{x_r;x_{\partial T_\ell}\middle|x_{R^-},x_{\partial T_{\ell-1}}}=0$.
    By the chain rule,
    \begin{align*}
        I\paren{x_r;x_{\partial T_\ell}\middle|x_{R^-}}
        &\leq I\paren{x_r;x_{\partial T_{\ell-1}},x_{\partial T_\ell}\middle|x_{R^-}}
        \\ &= I\paren{x_r;x_{\partial T_{\ell-1}}\middle|x_{R^-}}+I\paren{x_r;x_{\partial T_\ell}\middle|x_{R^-},x_{\partial T_{\ell-1}}}
        \\ &= I\paren{x_r;x_{\partial T_{\ell-1}}\middle|x_{R^-}}.
    \end{align*}
    The last quantity only involves the vertices of $V_{\ell-1}$.
    Since $\psi$ has constant row sums, summing $w_{T_\ell}$ over the colors of the depth-$\ell$ vertices, each of which is a leaf, shows that the marginal of $\mu_{T_\ell}$ on $V_{\ell-1}$ is $\mu_{T_{\ell-1}}$, so the last quantity may equivalently be computed under $\mu_{T_{\ell-1}}$.
    As $T_{\ell-1}$ is a $\Pois(\gamma)$ GW tree truncated at depth $\ell-1$, and $R^-$ contains each of its non-root vertices independently with probability $t$, its expectation is $\eps_{\ell-1}(t)$ by \eqref{eq:mutual_information_relative_entropy}.
\end{proof}

\section{Belief propagation: proof of \cref{proposition:BP_transfer}}\label{appendix:BP}

Throughout this appendix, $\psi$ is as in \cref{proposition:BP_transfer}, and we write
\[ \rho_\psi=\frac{\min_{x,y\in[q]}\psi(x,y)}{\max_{x,y\in[q]}\psi(x,y)}\in(0,1]. \]
In particular, $Z_H>0$ for every finite graph $H$, and all conditional probabilities below are well defined and positive.
For a graph $H=(V_H,E_H)$, a vertex $r\in V_H$, and $\ell\geq1$, let $H_{r,\ell}$ denote the subgraph of $H$ with vertex set $\Ball(r,\ell)$ and consisting of the edges incident to at least one vertex in $\Ball(r,\ell-1)$; for $H=G$, this is the graph $G^\leq$ of \cite[Lemma 4.1]{ours-corr-decay}.
Note that $H_{r,\ell}$ is connected, as every vertex of $\Ball(r,\ell)$ is joined to $r$ by a path of length at most $\ell$, all of whose edges meet $\Ball(r,\ell-1)$.

The connection between the BP estimate and the Gibbs measure on the ball is the following well-known exactness statement.
\begin{lemma}\label{lemma:BP_exactness}
    Fix a graph $H$, subset $S\subseteq V_H$ with configuration $x_S\in[q]^S$, vertex $r\in V_H\setminus S$, and depth $\ell\geq1$.
    \begin{enumerate}[label=(\alph*), ref=(\alph*)]
        \item\label{item:BP_locality} (Locality) $\mu_H^{\BP(\ell)}(x_r\in\,\cdot\,;x_S)$ depends only on $H_{r,\ell}$ and on $x_{S\cap\Ball(r,\ell)}$.
        \item\label{item:BP_exactness} (Exactness on trees) If $H_{r,\ell}$ is a tree, then
        \[ \mu_H^{\BP(\ell)}(x_r\in\,\cdot\,;x_S) = \mu_{H_{r,\ell}}(x_r\in\,\cdot\,|x_{S\cap\Ball(r,\ell)}). \]
        \item\label{item:BP_floor} (Lower bound) For every $a\in[q]$, both $\mu_H^{\BP(\ell)}(x_r=a;x_S)$ and $\mu_H(x_r=a|x_S)$ are at least $\rho_\psi^{\deg_H(r)}/q$.
    \end{enumerate}
\end{lemma}
\begin{proof}
    \begin{enumerate}[label=(\alph*)]
        \item This follows by induction on $s\geq0$: from \cref{definition:BP}, $\nu^s_{v\to u}$ depends only on the edges meeting $\Ball(v,s-1)$ and on $x_{S\cap\Ball(v,s)}$, and the output at $r$ is computed from the edges at $r$ and the messages $\nu^{\ell-1}_{w\to r}$ for $w\in N(r)$.
        \item This is the classical exactness of belief propagation on trees; see \cite[Theorem~14.1]{mezard_montanari} and \cite[Section 3.3]{ours-corr-decay}.
        \item Each factor $\sum_{b\in[q]}\psi(a,b)\nu^{\ell-1}_{w\to r}(b)$ lies between $\min\psi$ and $\max\psi$, so the unnormalized BP estimates of any two colors differ by a factor at most $\rho_\psi^{-\deg_H(r)}$, which gives the first bound. The same holds for the conditional law of $x_r$ under $\mu_H$ given all of $x_{V_H\setminus\set{r}}$, which is proportional to $\prod_{w\in N(r)}\psi(a,x_w)$, and the second bound follows by averaging over the conditional law of $x_{V_H\setminus(S\cup\set{r})}$ given $x_S$. \qedhere
    \end{enumerate}
\end{proof}

\begin{proof}[Proof of \cref{proposition:BP_transfer}]
    Fix a graph $G$ on the vertex set $[N]$ and $\ell\geq1$.
    For $i\in[N]$, write $S_i=[i-1]\cap\Ball(i,\ell)$ and
    \[ p_i(\,\cdot\,|x_{S_i}) = \mu_G(x_i\in\,\cdot\,|x_{S_i}), \qquad \nu_i(\,\cdot\,|x_{S_i}) = \mu_G^{\BP(\ell)}(x_i\in\,\cdot\,;x_{[i-1]}), \]
    where $\nu_i$ depends on $x_{[i-1]}$ only through $x_{S_i}$ by \cref{lemma:BP_exactness}\ref{item:BP_locality}.
    By \cref{definition:algorithm,definition:BP_algorithm}, $\hmu^{\mathrm{md}}_{G,\ell}(x)=\prod_{i=1}^Np_i(x_i|x_{S_i})$ and $\hmu_{G,\ell}(x)=\prod_{i=1}^N\nu_i(x_i|x_{S_i})$, so for every $x\in[q]^N$,
    \[ \log\frac{\mu_G(x)}{\hmu_{G,\ell}(x)} = \log\frac{\mu_G(x)}{\hmu^{\mathrm{md}}_{G,\ell}(x)}+\sum_{i=1}^N\log\frac{p_i(x_i|x_{S_i})}{\nu_i(x_i|x_{S_i})}. \]
    Taking the expectation over $x\sim\mu_G$, under which the conditional law of $x_i$ given $x_{S_i}$ is $p_i(\,\cdot\,|x_{S_i})$, we obtain
    \begin{equation}\label{eq:BP_decomposition}
        D\paren{\mu_G\middle\Vert\hmu_{G,\ell}} = D\paren{\mu_G\middle\Vert\hmu^{\mathrm{md}}_{G,\ell}}+\sum_{i=1}^N\Delta_i, \qquad \Delta_i := \E_{x\sim\mu_G}\bracket{D\paren{p_i(\,\cdot\,|x_{S_i})\middle\Vert\nu_i(\,\cdot\,|x_{S_i})}}\geq0,
    \end{equation}
    which proves \ref{item:BP_transfer_lower}.

    For \ref{item:BP_transfer_upper}, let $G\sim\cG(N,\gamma/N)$, and for $i\in[N]$ let $L_i=\log q+\deg_G(i)\log(1/\rho_\psi)$.
    By \cref{lemma:BP_exactness}\ref{item:BP_floor}, $\nu_i\geq e^{-L_i}$ pointwise, so $D\paren{p\middle\Vert\nu_i(\,\cdot\,|x_{S_i})}\leq L_i$ for every probability distribution $p$ on $[q]$, and in particular $\Delta_i\leq L_i$.
    Let $G_i^\leq=G_{i,\ell}$, let $\mc T_i$ be the event that $G_i^\leq$ is a tree, and let
    \[ \tau_i = \norm{\mu_G\paren{(x_i,x_{S_i})\in\,\cdot\,}-\mu_{G_i^\leq}\paren{(x_i,x_{S_i})\in\,\cdot\,}}_\TV. \]
    On $\mc T_i$, \cref{lemma:BP_exactness}\ref{item:BP_exactness} gives $\nu_i(\,\cdot\,|x_{S_i})=p_i'(\,\cdot\,|x_{S_i}):=\mu_{G_i^\leq}(x_i\in\,\cdot\,|x_{S_i})$.
    Let $f(x)=-\log p_i'(x_i|x_{S_i})$, which takes values in $[0,L_i]$ by \cref{lemma:BP_exactness}\ref{item:BP_floor}, as $i$ has the same degree in $G_i^\leq$ as in $G$.
    On $\mc T_i$ we have $\Delta_i=\E_{x\sim\mu_G}[f(x)]-H_{\mu_G}(x_i|x_{S_i})$, while $\E_{x\sim\mu_{G_i^\leq}}[f(x)]-H_{\mu_{G_i^\leq}}(x_i|x_{S_i})=0$, where $H_\mu$ denotes conditional entropy under $\mu$.
    Subtracting, on $\mc T_i$,
    \begin{align*}
        \Delta_i &= \paren{\E_{x\sim\mu_G}[f(x)]-\E_{x\sim\mu_{G_i^\leq}}[f(x)]}+\paren{H_{\mu_{G_i^\leq}}(x_i|x_{S_i})-H_{\mu_G}(x_i|x_{S_i})}
        \\ &\leq \tau_iL_i+\tau_i\log q+h(\tau_i),
    \end{align*}
    where $h(u)=-u\log u-(1-u)\log(1-u)$ is the binary entropy function: the first difference is bounded using $0\leq f\leq L_i$, and the second by \cite[Eq.~(4.3)]{ours-corr-decay}.
    Combining this with the bound $\Delta_i\leq L_i$ on $\mc T_i^c$,
    \begin{equation}\label{eq:BP_Delta_bound}
        \E_G[\Delta_i] \leq \E\bracket{\1{\mc T_i^c}L_i}+\E\bracket{\tau_i\paren{L_i+\log q}}+\E\bracket{h(\tau_i)}.
    \end{equation}

    We now show that the right-hand side of \eqref{eq:BP_Delta_bound} tends to zero uniformly in $i\in[N]$.
    First, since $\deg_G(i)\sim\Binom(N-1,\gamma/N)$, we have $\E\bracket{(L_i+\log q)^2}\leq C$ for a constant $C=C(q,\gamma,\psi)$.
    Second, since $(x_i,x_{S_i})$ is a function of $x_{\Ball(i,\ell)}$, $\tau_i$ is at most the total variation distance between the laws of $x_{\Ball(i,\ell)}$ under $\mu_G$ and $\mu_{G_i^\leq}$, so $\sup_{i\in[N]}\E[\tau_i]=o_N(1)$ by \cite[Proposition 4.5]{ours-corr-decay}; this is the only place where \cref{condition:second_moment} is used.
    Third, if $G[\Ball(i,\ell)]$ is a tree, then so is its connected spanning subgraph $G_i^\leq$; hence, by vertex exchangeability, \cite[Lemma 3.2]{ours-corr-decay}, and bounded convergence,
    \[ \P\paren{\mc T_i^c} \leq \E\bracket{\frac1N\sum_{r=1}^N\1{G[\Ball(r,\ell)]\text{ is not a tree}}} = o_N(1). \]
    By the Cauchy--Schwarz inequality and $\tau_i\leq1$, the first two terms of \eqref{eq:BP_Delta_bound} are at most $\sqrt{C\,\P\paren{\mc T_i^c}}+\sqrt{C\,\E[\tau_i]}$, and $\E[h(\tau_i)]\leq h(\E[\tau_i])$ by concavity of $h$.
    Therefore $\frac1N\sum_{i=1}^N\E_G[\Delta_i]\to0$, which by \eqref{eq:BP_decomposition} proves \ref{item:BP_transfer_upper}.

    Finally, the conclusion of \cref{theorem:general_impossibility} transfers to $\hmu_{G,\ell}$ by \ref{item:BP_transfer_lower}, and that of \cref{theorem:general_algorithm} by \ref{item:BP_transfer_upper}, recalling that $Z_G>0$ for every graph $G$.
\end{proof}

\end{document}